\documentclass[11pt]{article}
\usepackage{amsmath,amssymb,amsthm,mathtools,mathrsfs,enumitem}
\usepackage{fullpage}
\usepackage{amssymb}
\usepackage{mathrsfs}
\usepackage{enumitem}
\usepackage{hyperref}
\usepackage{array,longtable}
\hypersetup{bookmarksdepth=3}
\newtheorem{mainthm}{Theorem}

\newtheorem{theorem}{Theorem}[section]
\newtheorem{lemma}[theorem]{Lemma}
\newtheorem{proposition}[theorem]{Proposition}
\newtheorem{corollary}[theorem]{Corollary}
\theoremstyle{definition}\newtheorem{definition}{Definition}
\theoremstyle{remark}\newtheorem{remark}[theorem]{Remark}
\newtheorem*{remark*}{Remark}
\newcommand{\spt}{\operatorname{spt}}
\newcommand{\Z}{\mathbb Z}\newcommand{\Q}{\mathbb Q}\newcommand{\C}{\mathbb C}
\newcommand{\F}{\mathbb F}\newcommand{\HH}{\mathbf H}\newcommand{\FF}{\mathbf F}
\newcommand{\PP}{\operatorname{PP}}
\newcommand{\Res}{\operatorname{Res}}\newcommand{\Nm}{\operatorname{Nm}}
\newcommand{\Ind}{\operatorname{Ind}}\newcommand{\Span}{\operatorname{span}}
\newcommand{\ord}{\operatorname{ord}}
\newcommand{\ee}[1]{\mathrm e\!\left(#1\right)}
\newcommand{\leg}[2]{\left(\frac{#1}{#2}\right)}\newcommand{\wt}{\widetilde}
\numberwithin{equation}{section}
\title{A classification of simple congruences for modular and mock modular forms of weights $1/2$ and $3/2$}
\author{Wei Wang}
\date{}

\begin{document}

\maketitle

\begin{abstract}
A Fourier series has a simple congruence modulo a prime $\ell$ if its coefficients vanish modulo $\ell$ on some residue class modulo $\ell$. We prove that a weakly holomorphic modular form of weight $1/2$ or $3/2$ with rational Fourier coefficients admits simple congruences at infinitely many primes if and only if it is a linear combination of unary theta series. The same characterization holds for mock modular forms with rational Fourier coefficients whose shadows lie in the unary theta subspace. In both weights, we also study simple congruences for linear combinations of a fixed finite family of forms, allowing the scalars to depend on $\ell$. We apply our general results to determine all simple congruences for the third-order mock theta functions $f_{\mathrm R}$, $\omega$, and $\nu$, as well as for the smallest parts function $\spt_\omega$.
\end{abstract}



\begingroup
\small
\hypersetup{hidelinks}
\tableofcontents
\endgroup
\clearpage

\section{Introduction}\label{section_introduction}
Ramanujan discovered the following famous congruences for the partition function $p(n)$:
\begin{align*}
&p\left(5n+4\right)\equiv 0\pmod 5,\\
&p(7n+5)\equiv 0\pmod 7,\\
&p(11n+6)\equiv 0\pmod {11}.
\end{align*}
Ramanujan's congruences for the partition function $p(n)$ all have the form $p(\ell n+b)\equiv0\pmod\ell$ for every $n\ge0$. Such congruences are also referred to as \emph{simple congruences} (or Ramanujan-type congruences) in the literature. Ramanujan conjectured that the only simple congruences for the partition function are the three given above. In each of the three progressions, $24b-1\equiv0\pmod\ell$. Kiming and Olsson \cite{kiming1992congruences} proved that this condition is necessary for any simple congruence for $p(n)$ at a prime $\ell\ge5$. Ahlgren and Boylan \cite{ahlgren2003arithmetic} then showed that Ramanujan's three congruences exhaust all the possibilities, and thus proved Ramanujan's conjecture. 

The three congruences have a common interpretation in the Fourier expansion of a weakly holomorphic modular form
\[
\frac{1}{\eta(\tau)}=\sum_{n\ge0}p(n)q^{n-1/24},\quad q=e^{2\pi i\tau}.
\]
For $n\in\Q$, let $a_f(n)$ denote the coefficient of $q^n$ in the Fourier
expansion of $f$ at infinity. Fix $\alpha\in\Q$ and suppose that $f$ has exponents in $\alpha+\Z_{\ge0}$ and its coefficients are integral at a prime ideal $\mathfrak l$ above $\ell$. We say that $f$ has a \emph{simple congruence} in the class $b$, where $0\le b<\ell$, if
\[
a_f(\ell n+b+\alpha)\equiv0\pmod{\mathfrak l}\qquad(n\ge0).
\]
For a general Fourier expansion with shift $\alpha=u/v$ in lowest terms and $\ell\nmid v$, we call $b\bmod\ell$ \emph{canonical} if $vb+u\equiv0\pmod\ell$. Thus the Kiming--Olsson condition $24b-1\equiv0\pmod\ell$ is precisely the canonical condition for $p(n)$.

Since then, noncongruence problems for modular forms have been extensively studied. Sinick \cite{sinick2010ramanujan} bounded the primes giving simple congruences for a family of eta quotients. Dewar \cite{dewar2011non} gave a method for determining the simple congruences of reciprocals of positive-weight modular forms on $\Gamma_1(4)$ with no zeros in the upper half-plane. Using the $q$-expansion principle of Deligne and Rapoport, Radu \cite{radu2012proof} proved that $p(n)$ is odd for infinitely many $n$ in every arithmetic progression. Radu \cite{radu2013proof} further proved that for a prime $\ell\ge 5$, the congruence
\[
p(mn+b)\equiv 0\pmod\ell \quad \text{for all } n\ge 0
\]
holds only if $\ell\mid m$ and $\leg{1-24b}{\ell}\ne 1$. Analogous necessary conditions are known for mock theta functions and weakly holomorphic modular forms \cite{ahlgren2015mock,andersen2014classification,lobrich2017linear}. Following these arguments, Garthwaite and Jameson~\cite{garthwaite2021incongruences} showed how a single nonzero coefficient modulo $\ell$ can rule out congruences across several arithmetic progressions simultaneously.

Here, we fix the modular form and ask which primes $\ell$ can occur when the progression has modulus $\ell$. In this direction, Choi~\cite{choi2016congruences} showed that $1/2$ and $3/2$ are the only half-integral weights in which a nonzero weakly holomorphic modular form with integral coefficients can admit simple congruences for infinitely many primes. In these two weights he also obtained a density theorem for
congruences in the zero class. The remaining question is which forms in these two weights admit simple congruences at infinitely many primes. We prove that, among weakly holomorphic modular forms with rational coefficients, these are precisely the linear combinations of unary theta series. We also give effective criteria for ruling out simple congruences at a given prime, both for weakly holomorphic modular forms and for holomorphic parts of certain harmonic weak Maass forms, i.e. mock modular forms.

Ramanujan's mock theta functions are classical examples of weight-$1/2$ mock modular forms. Ahlgren and Kim \cite{ahlgren2015mock} showed that the coefficients of the third-order mock theta functions $f_{\mathrm R}$ and $\omega$ satisfy no linear congruence modulo $3$ on a progression of any step. For every prime $\ell\ge5$, however, the coefficients of $f_{\mathrm R}$ vanish modulo $\ell$ on infinitely many progressions whose steps are divisible by $\ell$ and an auxiliary prime \cite[Theorem~1]{andersen2013effective}. Andersen \cite{andersen2014classification} proved that if the coefficients of $f_{\mathrm R}$ vanish modulo a prime $\ell\ge5$ throughout a progression $mn+b$, $n\ge0$, then $\ell\mid m$ and $\leg{1-24b}{\ell}\ne1$. These results leave open whether one can take the step to be $\ell$ itself. As an application in weight $1/2$, we rule out simple congruences for $f_{\mathrm R}$ and $\nu$ at every prime and for $\omega$ at every odd prime.

The Hurwitz class numbers $H(n)$ are the Fourier coefficients of the holomorphic part of Zagier's weight-$3/2$ harmonic Maass form.  Beckwith, Raum and Richter \cite{beckwith2020nonholomorphic,beckwith2022congruences} proved that if $\ell\ge5$ is prime, $-b$ is a square modulo $m$, and $H(mn+b)\equiv0\pmod\ell$ for every $n\in\Z$, then $\ell$ divides both $m$ and $b$. Our motivating example in this weight is Andrews' smallest parts function $\spt(n)$, which counts the occurrences of the smallest part in all partitions of $n$. Its associated weight-$3/2$ harmonic Maass form has Fourier indices in $\Z-1/24$. Ahlgren and Kim \cite{ahlgren2018congruences} proved that the primes at which $\spt$ has a canonical congruence have natural density zero. They also showed that the only such primes below $10^{11}$ are $5$, $7$, and $13$. In a recent paper, Rolen \cite{rolen2026class} used the logarithmic derivative of a Borcherds product on $X_0(6)$ to prove that these are the only canonical congruence primes. He subsequently ruled out all noncanonical simple congruences for $\spt$ at primes $\ell\ge5$ \cite{rolen2026ramanujan}. For a fixed weakly holomorphic form of weight $3/2$ with rational Fourier coefficients, we determine exactly when simple congruences occur at infinitely many primes.

\pdfbookmark[2]{Notation and conventions}{intro-notation}
\subsection*{Notation and conventions}

For a Fourier expansion $f=\sum_{m\in\Z}a_f(m/D)q^{m/D}$, with $D$ a positive integer, we set $a_f(x)=0$ whenever the exponent $x$ does not occur. Throughout this paper, we use the following notation.
\begingroup
\renewcommand{\arraystretch}{1.16}
\setlength{\LTpre}{0.5\baselineskip}
\begin{longtable}[l]{@{}p{0.20\linewidth}@{\hspace{0.02\linewidth}}%
                    >{\raggedright\arraybackslash}p{0.78\linewidth}@{}}
                    
$\Re{z},\ \Im{z}$ &  the real and imaginary parts of a complex number $z$.\\                       
$\ee{x},\ q$ & $\ee{x}=e^{2\pi i x}$ and $q=\ee{\tau}$.\\
$\Theta$ & $q\,d/dq=(2\pi i)^{-1}d/d\tau$, so that  $a_{\Theta f}(x)=x\,a_f(x)$.\\
$U_j,\ V_d$ & For positive integers $j,d$ with $(j,D)=1$, we set  $U_j f=\sum_{m\in\Z}a_f(jm/D)q^{m/D}$ and $(V_d f)(\tau)=f(d\tau)$.\\
$\PP(f)$ & The principal part $\sum_{x<0}a_f(x)q^x$.\\
$\operatorname{wt}(f)$ & The weight of $f$.\\
$M_k,\ M_k^!,\ S_k,\ H_k^!$ & The spaces of holomorphic modular forms, weakly holomorphic modular forms, cusp forms, and harmonic weak Maass forms of weight $k$, respectively.\\
$F^+,\ a_F(x)$ & For a harmonic weak Maass form $F$, we write $F^+$ for its holomorphic part and set $a_F(x)=a_{F^+}(x)$. We take $F^+=F$ when $F$ is weakly holomorphic.\\
$\xi_k$ & For $\tau=x+iy$, the shadow of $F$ is $\xi_k F=2iy^k\overline{\partial F/\partial\bar\tau}$, a weakly holomorphic modular form of weight $2-k$.\\
$\leg{x}{m}$ &  The Kronecker symbol for $x,m\in\Z$. For an odd prime $p$, we extend $\leg{\cdot}{p}$ to $\Z_{(p)}$ by reduction modulo $p$.\\
$v$ & $(\ell-1)/2$ in theta cycles and Rankin--Cohen brackets for odd primes $\ell$.\\
$E_k$  & The level-one Eisenstein series with constant term $1$,  for even $k\ge2$. The series $E_2$ is quasimodular form.\\
$A$ & The Hasse invariant of weight $\ell-1$ in characteristic $\ell$  at levels prime to $\ell$. For $\ell\ge5$, it is the reduction  of $E_{\ell-1}$ and has expansion $1$ at every cusp.\\
$\operatorname{rad}(m)$ & The product of the distinct prime divisors of $m$, with $\operatorname{rad}(1)=1$.\\
\end{longtable}
\endgroup

Let $K\subset\C$ be a number field and set $R=\mathcal O_K[\Sigma^{-1}]$ for a finite set $\Sigma$ of rational primes. For a prime ideal $\mathfrak l$ above $\ell\notin\Sigma$, we reduce Fourier expansions modulo $\mathfrak l$ coefficient by coefficient. When $\ell\nmid D$, a canonical congruence for $f$ is equivalent to $U_\ell f\equiv0\pmod{\mathfrak l}$. We use the same symbols for forms and their reductions over the residue field.

We study individual forms as well as linear combinations of a fixed family $f_1,\ldots,f_s$. The coefficients of the combination may vary with $\ell$. Let $V$ be the complex span of the $f_i$ and write $\Lambda=\sum_{i=1}^s Rf_i$. We call $\Lambda$ an \emph{$R$-lattice} in $V$ if the natural map $\Lambda\otimes_R\C\to V$ is an isomorphism. Throughout, we assume that each $f_i^+$ has Fourier coefficients in $R$ at infinity. We may extend $K$ so that every cusp is $K$-rational.

In results that allow finitely many exceptional primes, we take $\Sigma$ to contain the primes dividing auxiliary levels or denominators of fixed coefficients and matrices. These primes depend only on the data fixed in the statement and enter the computation of any effective bound. We retain the notation $R$ and $\Lambda$ after extension of scalars.

For a cusp $c$, let $h_c$ be its width in $\mathrm{PSL}_2(\Z)$. Choose a metaplectic lift of $\sigma_c\in\mathrm{SL}_2(\Z)$ with $\sigma_c\infty=c$ and define $F_c=F|_k\sigma_c$. With $q_c=e^{2\pi i\tau/h_c}=q^{1/h_c}$, the expansion and order of a weakly holomorphic form at $c$ are
\[
F_c=\sum_{m\in\Q} a_{F_c}(m/h_c)q_c^m,\qquad
\ord_c F=\min\{m:a_{F_c}(m/h_c)\ne0\},\quad \ord_c 0=+\infty.
\]
The Fourier index of $q_c^m=q^x$ is $x=m/h_c$ and the order $\ord_c F$ uses the exponent in $q_c$. For a harmonic form we take the order of $F_c^+=(F|_k\sigma_c)^+$ and write $a_{F_c}(x)=a_{F_c^+}(x)$. In particular, $\PP(F_c)=\PP(F_c^+)$ and $a_{F_c}(0)$ is the holomorphic constant term at $c$. A term proportional to $y^{1-k}$ belongs to the nonholomorphic part.

For a single form $F$, we assume that its Fourier coefficients at infinity lie in $R$ and can be computed exactly to any prescribed order, and that a pole bound is given at every cusp. For a lattice we require these data for a finite set of $R$-generators, together with a $K$-basis of their span. In weight $3/2$ we also require the expansions at every cusp to have coefficients in $R$ and to be computable exactly to any prescribed order. For harmonic weak Maass forms these conventions apply to the holomorphic part at each cusp. By a computable bound we mean one that can be calculated from the level, the multiplier, and these Fourier data.

\pdfbookmark[2]{Weight 1/2}{intro-half}
\subsection*{Weight \texorpdfstring{$1/2$}{1/2}}

In weight $1/2$ we take $4\mid M$ and use the standard theta multiplier $\nu_\theta^{2w}$ on $\Gamma_1(M)$ in weight $w$, where $\theta(\tau)=\sum_{j\in\Z}q^{j^2}$.

\begin{mainthm}\label{theorem_half_canonical}
Let $\Lambda$ be an $R$-lattice of weakly holomorphic forms in $M^!_{1/2}(\Gamma_1(M))$ or of harmonic weak Maass forms in $H^!_{1/2}(\Gamma_1(M))$ with cuspidal shadows.  There is a computable $L=L(M,\Lambda)$ such that for every prime $\ell>L$, every $\mathfrak l\mid\ell$, and every $F\in\Lambda$, if
\[
U_\ell F^+\equiv0\pmod{\mathfrak l},
\]
then $F\in\mathfrak l\Lambda$.

\end{mainthm}

For a fixed nonzero form, Theorem~\ref{theorem_half_canonical} excludes
canonical congruences at all sufficiently large primes. For the other
classes we obtain the following result.

\begin{mainthm}\label{theorem_half_noncanonical}
\begin{enumerate}[label=\textup{(\roman*)}]
\item Let $0\ne F\in M^!_{1/2}(\Gamma_1(M))$. Then $F$ admits a noncanonical simple congruence modulo some $\mathfrak l\mid\ell$ for infinitely many primes $\ell$ if and only if $F$ is holomorphic at every cusp.
\item Let $F\in H^!_{1/2}(\Gamma_1(M))$. If its shadow is a nonzero linear combination of unary theta cusp forms, then $F^+$ admits a noncanonical simple congruence modulo some $\mathfrak l\mid\ell$ for only finitely many primes $\ell$.
\end{enumerate}
In each of the finite cases above, every such prime $\ell$ satisfies $\ell\le L$ for a computable bound $L=L(M,F)$.
\end{mainthm}

We apply the weight-$1/2$ results to the third-order mock theta functions
\begin{equation}\label{equation_ramanujan_series}
f_{\mathrm R}(q)=\sum_{j\ge0}\frac{q^{j^2}}{(-q;q)_j^2},\qquad
\omega(q)=\sum_{j\ge0}\frac{q^{2j(j+1)}}{(q;q^2)_{j+1}^2},\qquad
\nu(q)=\sum_{j\ge0}\frac{q^{j(j+1)}}{(-q;q^2)_{j+1}},
\end{equation}
where $(a;q)_j=\prod_{i=0}^{j-1}(1-aq^i)$.

\begin{corollary}\label{corollary_ramanujan}
Let $f\in\{f_{\mathrm R},\omega,\nu\}$, let $\ell$ be prime, and let $0\le b<\ell$. Then
\[
a_f(\ell n+b)\equiv0\pmod\ell \qquad\text{for all }n\ge0
\]
if and only if $f=\omega$, $\ell=2$ and $b=1$.
\end{corollary}

\pdfbookmark[2]{Weight 3/2}{intro-three-half}
\subsection*{Weight \texorpdfstring{$3/2$}{3/2}}
In weight $3/2$, unary theta cusp forms provide examples of canonical congruences. For example, the cusp form
\[
\eta(8\tau)^3=\sum_{m\ge1}\chi_{-4}(m)m q^{m^2}=q-3q^9+5q^{25}-7q^{49}+\cdots
\]
has a canonical congruence at every odd prime $\ell$. More precisely, by its   $q$-expansion, we have
\[
U_\ell \eta(8\tau)^3=\ell\chi_{-4}(\ell)\eta(8\ell\tau)^3\equiv0\pmod\ell,
\]
where $\chi_{-4}$ is the nontrivial character modulo four. We ask which fixed forms of weight $3/2$ have a simple congruence at infinitely many primes.

For an eta quotient $g(\tau)=\prod_{\delta\mid N}\eta(\delta\tau)^{r_\delta}$ of weight $k=\frac12\sum_{\delta\mid N}r_\delta$, write $\nu_g$ for its multiplier on $\Gamma_0(N)$, so that
\[
g(\gamma\tau)=\nu_g(\gamma)(c\tau+d)^k g(\tau)
\qquad
\left(\gamma=\begin{pmatrix}a&b\\c&d\end{pmatrix}\in\Gamma_0(N)\right).
\]
We use the same notation for its restriction to subgroups of $\Gamma_0(N)$. Working with eta-quotient multipliers allows us to retain the original level of a form. For example, the weight-$3/2$ harmonic Maass form associated with Andrews' smallest parts function $\spt$ has multiplier $\nu_\eta^{-1}$ on $\mathrm{SL}_2(\Z)$. Keeping the level and multiplier fixed lets us work in smaller spaces, which is particularly useful when deriving explicit bounds, as in Section~\ref{subsection_spt_omega}.

Fix an eta quotient $g$ of weight $1/2$ and level $N$. For a form $F$ of weight $3/2$ with multiplier $\nu_g^{-1}$, the product $gF$ has weight two and trivial character on $\Gamma_1(N)$. In the harmonic case, $\xi_{3/2}F$ has weight $1/2$ and multiplier
$\nu_g$. Write $W=S_{3/2}(\Gamma_1(N),\nu_g^{-1})$ and define
\[
\hypertarget{unary-subspace}{W_\theta}=\{h\in W:V_{24}h\in\mathcal U_1(576N)\}.
\]
Here $\mathcal U_1(L)$ is the span of the unary theta cusp forms at level $\Gamma_1(L)$ with the standard multiplier, taken over all the even Dirichlet characters modulo $L$ as in \eqref{equation_unary_basis}. Among weakly holomorphic forms of weight $3/2$ with rational Fourier coefficients, precisely those in $W_\theta$ admit simple congruences at infinitely many primes.

\begin{mainthm}\label{theorem_fixed_rational}
Let $f=\sum_{n\ge0}a_f(n+\alpha)q^{n+\alpha}$ belong to $M^!_{3/2}(\Gamma_1(N),\nu_g^{-1})$ and have rational Fourier coefficients at infinity. For every sufficiently large prime $\ell$, the following conditions are equivalent.
\begin{enumerate}[label=\textup{(\roman*)}]
\item $f\in W_\theta$.
\item $U_\ell f\equiv0\pmod\ell$.
\item For some $0\le b<\ell$ one has
$a_f(\ell n+b+\alpha)\equiv0\pmod\ell$ for every $n\ge0$.
\end{enumerate}
\end{mainthm}

By Theorem~\ref{theorem_fixed_rational}, when $f\notin W_\theta$ the set of primes at which $f$ has a simple congruence is finite, even allowing the residue class to vary with the prime. For $f\in W_\theta$, the canonical congruence holds at every sufficiently large prime.

Over a number field, we obtain a uniform restriction on the linear combinations of a fixed finite family that can satisfy a simple congruence. Take $\alpha$ in the common exponent class at or below the lowest exponent occurring at infinity in the family.

\begin{mainthm}\label{theorem_weak_main}
Let $\Lambda$ be an $R$-lattice in $V\subseteq M^!_{3/2}(\Gamma_1(N),\nu_g^{-1})$. There is a computable $L=L(N,g,\Lambda)$ such that for every prime $\ell>L$, every $\mathfrak l\mid\ell$, every $f\in\Lambda$ and every $0\le b<\ell$, if
\[
a_f(\ell n+b+\alpha)\equiv0\pmod{\mathfrak l}\quad(n\ge0)
\]
then $f\in(\Lambda\cap W)+\mathfrak l\Lambda$.

\end{mainthm}
If $V\cap W=0$, Theorem~\ref{theorem_weak_main} rules out a simple congruence for $f\notin\mathfrak l\Lambda$ in any residue class. For example, suppose the forms in $V$ have multiplier $\nu_g^{-1}$ on $\Gamma_0(N)$ and $g$ is holomorphic at the cusps. Then $g(V\cap W)\subseteq S_2(\Gamma_0(N))$, so $V\cap W=0$ whenever $X_0(N)$ has genus zero.

For harmonic weak Maass forms we require the shadow to be holomorphic at every cusp.
\begin{mainthm}\label{theorem_harmonic_main}
Let $\Lambda$ be an $R$-lattice of forms in $H^!_{3/2}(\Gamma_1(N),\nu_g^{-1})$ with holomorphic shadows. There is a computable $L=L(N,g,\Lambda)$ such that for every prime $\ell>L$, every $\mathfrak l\mid\ell$, every $F\in\Lambda$, and every $0\le b<\ell$, if
\[
a_F(\ell n+b+\alpha)\equiv0\pmod{\mathfrak l}\quad(n\ge0)
\]
then $F\in(\Lambda\cap W)+\mathfrak l\Lambda$.
\end{mainthm}

For a fixed $F\notin W$, apply Theorem~\ref{theorem_harmonic_main} to $RF$. It excludes simple congruences in every class beyond a computable bound. This applies in particular if $\xi_{3/2}F\ne0$. If the coefficients of $F^+$ at infinity are rational, then for every sufficiently large $\ell$ the three conditions of Theorem~\ref{theorem_fixed_rational} are equivalent for $F$, with
$U_\ell$ acting on $F^+$. Indeed, the only remaining case is $F\in W$, which is already covered by that theorem.

In Theorem~\ref{theorem_theta_density}, we prove that the set of rational primes $\ell$ for which the equality
\[
\ker(U_\ell\mid\Lambda/\mathfrak l\Lambda)
=\operatorname{im}(\Lambda\cap W_\theta\longrightarrow\Lambda/\mathfrak l\Lambda)
\]
holds for every $\mathfrak l\mid\ell$ has natural density one. More precisely, at most $O_\Lambda((1+\log\log(3X))^A)$ primes $\ell\le X$ are exceptional, for a constant $A$ depending only on the fixed data. Under the generalized Riemann hypothesis for Dedekind zeta functions, Theorem~\ref{theorem_theta_grh} shows that, for each fixed $\Lambda$, the same equality holds for every sufficiently large prime $\ell$ and every $\mathfrak l\mid\ell$.%
\footnote{If confirmed, the result of Cureton and Thorner \cite{cureton2026quasi}
on the quasi-Riemann hypothesis for arbitrary number fields would yield the same conclusion (see Remark~\ref{remark_theta_qrh}).}

The classification for a fixed rational form also applies to its coefficients on any fixed arithmetic progression. Fix $m\ge1$ and $r\bmod m$, and define
\[
S_{m,r}f:=\sum_{n}a_f(mn+r+\alpha)q^{mn+r+\alpha}.
\]
For $f$ as in Theorem~\ref{theorem_fixed_rational}, $S_{m,r}f$ is again a weakly holomorphic modular form with a larger level. Thus our results show that for every sufficiently large prime $\ell\nmid m$, there is a congruence
\[
a_f(m\ell n+B+\alpha)\equiv0\pmod\ell\qquad(n\in\Z)
\]
for some $B\equiv r\pmod m$ if and only if $V_{24}(S_{m,r}f)$ is a linear combination of unary theta cusp forms. These results are proved in Section \ref{section_composite}.

Let $\spt_\omega(n)$ denote the total number of occurrences of the smallest part in partitions of $n$ in which every odd part is less than twice the smallest part. Andrews, Dixit and Yee~\cite{andrews2015partitions} proved that $\spt_\omega(5n+3)\equiv0\pmod5$. In Section~\ref{subsection_spt_omega} we apply the weight-$3/2$ results to the eta quotient generating $\spt_\omega(2n+1)$ and obtain the following classification.

\begin{corollary}\label{corollary_spt_omega}
Let $\ell$ be prime and $0\le b<\ell$. Then
\[
 \spt_\omega(\ell n+b)\equiv0\pmod\ell\qquad\text{for all }n\ge0
\]
if and only if $(\ell,b)=(5,3)$. Moreover, for $\ell\ge7$, every residue class modulo $\ell$ contains an odd $N\ge1$ with $\spt_\omega(N)\not\equiv0\pmod\ell$.
\end{corollary}

\pdfbookmark[2]{Methods of proof}{intro-methods}
\subsection*{Methods of proof}

In Section \ref{subsection_half_test}, we apply filtration and the Tate cycle to construct a weight-$5/2$ companion for the canonical class. We then use Choi's theorem on ratios of Fourier coefficients and a finite coefficient test to bound the congruence primes. In the noncanonical case (Section~\ref{subsection_half_poles}), we use a Hecke transform and Katz's description of $\ker\Theta$ to construct a form $Y$ of negative weight. Since $\Theta$ annihilates the principal part of $Y$ at every cusp, we can bound $\ell$ by applying the valence formula to a determinant of derivatives of $Y$. For the harmonic Maass forms, we remove cuspidal shadows by a Hecke polynomial in the canonical case and unary theta shadows by a fixed sieve in the noncanonical case, and reduce to weakly holomorphic forms.

Fix a weakly holomorphic form $f$ of weight $3/2$. We first show that if $f$ satisfies a canonical congruence modulo $\mathfrak l$ with $\ell$ sufficiently large, then $f$ is congruent to a cusp form modulo $\mathfrak l$. In Section \ref{subsection_support}, we use a Rankin--Cohen bracket to split the reduction of $f$ into two forms, each supported at every cusp on Fourier indices of a single quadratic sign. It therefore suffices to treat forms with this support condition. In Sections \ref{subsection_borcherds} and \ref{subsection_effective},
we construct differentials from Borcherds products and compute their Fourier expansions at infinity using Hecke operators. If $f$ has a pole at some cusp modulo $\mathfrak l$, then for $\ell$ above a computable bound we can choose small auxiliary CM discriminants so that the resulting differential has a nonzero residue after reduction. Its Fourier expansion vanishes modulo $\mathfrak l$, so by the
$q$-expansion principle its reduction is zero. This contradiction rules out cusp poles modulo $\mathfrak l$ for all such $\ell$.

For noncanonical congruences, we use Katz's description of $\ker\Theta$ to reduce to the canonical case. For harmonic weak Maass forms with holomorphic shadow, we use a sieve operator to reduce to the weakly holomorphic case. Finally, we use the Blomer--Harcos bound to identify the unary theta exceptions for fixed rational cusp forms.
For lattices, we use Galois representations and the multiplicative large sieve to identify the $U_\ell$-kernel with the image of the unary theta
sublattice for a density-one set of primes $\ell$.

In Section \ref{section_composite}, we study congruences on progressions of step $m\ell$ for fixed $m$. Section \ref{section_examples} applies the results to Ramanujan's third-order mock theta functions and to $\spt_\omega(2n+1)$.

\section{Simple congruences in weight \texorpdfstring{$1/2$}{1/2}}\label{section_half}

\subsection{Canonical congruences}\label{subsection_half_test}

We first prove a version of Theorem~\ref{theorem_half_canonical} for weakly holomorphic forms in which the bound depends only on the level and the cusp pole bounds.

\begin{theorem}\label{theorem_half_standard}
Fix bounds on the cusp pole orders on $\Gamma_1(M)$, where $4\mid M$. There is a computable $L_0$, depending only on $M$ and these bounds, such that the following holds for every prime $\ell>L_0$ and every $\mathfrak l\mid\ell$. Let $f\in M^!_{1/2}(\Gamma_1(M))$ satisfy the prescribed pole bounds and have $\mathfrak l$-integral Fourier coefficients at infinity. If
\[
U_\ell f\equiv0\pmod{\mathfrak l},
\]
then $a_f(n)\equiv0\pmod{\mathfrak l}$ for all $n\in\Z$.
\end{theorem}

Let $\ell\ge5$ be prime, and let $N\ge3$ with $\ell\nmid N$. We work with integral-weight modular forms on $\Gamma(N)$ over $\overline{\F}_\ell$, with a fixed primitive $N$th root of unity. For a nonzero weakly holomorphic form $F$, let $w(F)$ be the least weight of a weakly holomorphic form of the same level with the same Fourier expansion at infinity.

\begin{theorem}[Katz {\cite[\S II]{katz1977result}}]
\label{theorem_katz_theta}
Let $F$ be a nonzero weakly holomorphic form of weight $k$.
\begin{enumerate}[label=\textup{(\roman*)}]
\item The form $\Theta F$ has weight $k+\ell+1$. If $w(F)=k$ and $\ell\nmid k$, then $\Theta F\ne0$ and $w(\Theta F)=k+\ell+1$. If $F$ is holomorphic and $1\le k\le\ell-2$, then $w(F)=k$.
\item If $\Theta F=0$, then $F=A^rH^\ell$ for a weakly holomorphic form $H$ of the same level, where $0\le r<\ell$ and $k=r(\ell-1)+\ell\,\mathrm{wt}(H)$.
\end{enumerate}
\end{theorem}

Let $\ell\ge11$ be prime and work in characteristic $\ell$. Let $B$ and $G$ be weakly holomorphic forms of weight $1/2$ with scalar multipliers and cusp expansions  over $\overline{\F}_\ell$. Assume that $B$ has no zeros away from the cusps and that $B^2$ and $BG$ have trivial multipliers on some $\Gamma(N)$ with $N\ge3$ and $\ell\nmid N$.

\begin{lemma}\label{lemma_half_companion}
If $B^\ell G$ is holomorphic and $U_\ell G=0$, then $\Theta^{v+1}G$ is represented by a weakly holomorphic form $H$ of weight $5/2$ with the multiplier of $G$. At every cusp $c$, $\ord_c H\ge\ord_c G$.
\end{lemma}
\begin{proof}
Assume $G\ne0$. On $\Gamma(N)$ the product $X:=B^\ell G=(B^2)^v(BG)$ is holomorphic of weight $k=(\ell+1)/2$ and has trivial multiplier. Its filtration is $w(X)=k$ by Theorem~\ref{theorem_katz_theta}\textup{(i)}. Since $U_\ell G=0$, Fermat's little theorem implies $\Theta^{\ell-1}G=G$ on Fourier expansions. As $\Theta(B^\ell)=0$, we also have $\Theta^{\ell-1}X=X$ and $U_\ell X=0$. The Tate-cycle calculation of Jochnowitz \cite[\S7]{jochnowitz1982study} applies on $\Gamma(N)$, since it uses only periodicity and Katz's filtration rules \cite[\S\S I--II]{katz1977result}. By $\ell-k+1=v+1$, we have
\[
w(\Theta^{v+1}X)=\ell+3-k=\frac{\ell+5}{2}.
\]

Let $Y$ be the form of weight $(\ell+5)/2$ with the same Fourier expansion as $\Theta^{v+1}X$. Then
\[
\Theta^{v+1}X=A^{v+2}Y.
\]
Since $\Theta$ commutes with the slash action and $A$ has trivial character, $Y$ has the same multiplier as $X$. At every cusp, $\Theta$ acts as $q\,d/dq$ and $A$ has expansion $1$, so $\ord_c Y\ge\ord_c X$. Thus $H:=Y/B^\ell$ has weight $5/2$ and the multiplier of $G$. It is a weakly holomorphic modular form, and at every cusp $c$,
\[
\ord_c H=\ord_c Y-\ell\ord_c B\ge\ord_c G.
\]

The expansion of $H$ at infinity is $\Theta^{v+1}G$. Writing $G=\sum_n a_G(n/D)q^{n/D}$ with $\ell\nmid D$, we obtain
\begin{equation}\label{equation_half_companion}
D^{v+1}a_H(n/D)=n\leg{n}{\ell}a_G(n/D)\qquad(n\ne0).
\end{equation}
Finally, $a_G(0)=0$ by hypothesis and $a_H(0)=0$ by differentiation.
\end{proof}

We use the scalar-multiplier case of this lemma in the level-two calculation in Section~\ref{subsection_ramanujan}. For the proof of Theorem~\ref{theorem_half_standard}, we need the following theorem of Choi.
\begin{theorem}[Choi {\cite[Theorem~3.1]{choi2016congruences}}]\label{theorem_choi_ratios}
Let $4\mid M$, and let $g$ and $h$ be nonzero weakly holomorphic forms on $\Gamma_1(M)$ of weights in $\tfrac12+\Z$. Suppose that $a_g(n)\in\Q$, $a_h(n)\in\Z$, $a_g(0)=a_h(0)=0$, and $a_g(n)=0$ if and only if $a_h(n)=0$ for every $n\in\Z$. For every integer $i\ge1$, the set
\[
\left\{\frac{a_g(n)}{n^i a_h(n)}:n\in\Z,\ a_h(n)\ne0\right\}
\]
is infinite.
\end{theorem}

\begin{proof}[Proof of Theorem~\ref{theorem_half_standard}]
Take $M'=\operatorname{lcm}(M,576)$ and $B=\eta(24\tau)$. Since $B^{24}=\Delta(24\tau)$, the reduction of $B$ modulo any prime $\ell\nmid M'$ has no zeros away from the cusps. Its cusp orders are positive and computable, and its leading cusp coefficients are units away from $M'$. Use the induced pole bounds at the cusps of $\Gamma_1(M')$ and choose an odd $r\ge5$ such that multiplication by $B^r$ clears every pole allowed by those bounds. We compare coefficients in the following two fixed spaces 
\[
\mathcal V=B^{-r}M_{(r+1)/2}(\Gamma_1(M');\Q), \qquad \mathcal W=B^{-r}M_{(r+5)/2}(\Gamma_1(M');\Q).
\]
Every element of either space has order at infinity at least $-r$.

For each integral-weight space, compute a basis with integral Fourier coefficients and choose as many Fourier indices as there are basis elements so that the resulting coefficient matrix is nonsingular. By \cite[Theorem~12.3.7]{diamond1995modular}, the dimensions in characteristics zero and $\ell$ agree for $\ell\nmid M'$. If both matrices remain nonsingular modulo $\ell$, the reductions are linearly independent and hence form bases. Since $B^{-r}\in q^{-r}\Z[[q]]$, these bases of $\mathcal V$ and $\mathcal W$ have integral Fourier coefficients at infinity.

For $(G,H)\in\mathcal V\oplus\mathcal W$, consider the rational linear equations
\[
a_G(0)=a_H(0)=0,\qquad
a_H(n)=n\epsilon_n a_G(n)\quad(-r\le n\le T,\ n\ne0),
\qquad \epsilon_n\in\{1,-1\}.
\]
The quadratic forms
\[
 Q_n(G,H)=a_H(n)^2-n^2a_G(n)^2 \qquad(n\ge-r,\ n\ne0)
\]
span a finite-dimensional space. Choose $T$ so that those with $n\le T$ span it. For each choice of signs up to $T$, a rational solution of the displayed linear equations satisfies $Q_n(G,H)=0$ for every $n\ge-r$, $n\ne0$. The constant terms vanish, so $G$ and $H$ have the same Fourier support. For a nonzero solution, take $u\in\Z_{>0}$ such that $uG$ has integral coefficients. On this support the ratios $a_H(n)/(un\,a_G(n))$ lie in $\{\pm1/u\}$, contrary to Theorem~\ref{theorem_choi_ratios} applied to $H$ and $uG$ with $i=1$. Thus every sign matrix for this $T$ has full column rank over $\Q$. For the computation, stop at the first $T\ge1$ for which every sign matrix has full column rank over $\Q$.

Select a nonzero full-rank minor for each sign matrix and choose $L_0\ge\max\{11,r,T\}$ larger than the previously excluded primes and all prime divisors of those minors. For every prime $\ell>L_0$, all the matrices still have full column rank in characteristic $\ell$. Fix such a prime and a prime ideal $\mathfrak l\mid\ell$. Suppose $U_\ell f\equiv0\pmod{\mathfrak l}$ and the reduction $G$ of $f$ is nonzero. Since $B^rf$ is holomorphic, $G$ lies in the reduction of $\mathcal V$. The product $B^\ell f$ is also holomorphic, so we can apply
Lemma~\ref{lemma_half_companion} to obtain $H$. By the bound on cusp orders in the lemma, $B^rH$ is holomorphic. Hence $H$ lies in the reduction of $\mathcal W$.

The constant terms are zero and the exponents at infinity are integral.  Taking $D=1$ in \eqref{equation_half_companion}, we obtain
\[
a_H(n)=n\leg{n}{\ell}a_G(n)\qquad(-r\le n\le T,\ n\ne0).
\]
Thus $(G,H)$ lies in the kernel of the sign matrix selected by the Legendre symbols in this formula. The kernel is zero, contrary to $G\ne0$. Each step computing $L_0$ is effective and uses only $M$ and the prescribed cusp pole bounds.
\end{proof}

\begin{proof}[Proof of Theorem~\ref{theorem_half_canonical} for weakly holomorphic forms]
Choose a maximal $K$-linearly independent subset $f_1,\ldots,f_d$ of the generators of $\Lambda$. Choose Fourier indices $n_1,\ldots,n_d$ for which $\det(a_{f_j}(n_i))_{i,j}\ne0$. At every prime where this determinant is a unit, the reduced Fourier expansion determines the class modulo $\mathfrak l\Lambda$. Theorem~\ref{theorem_half_standard} now proves the assertion. The extra exclusions are effective from the given lattice data.
\end{proof}

\begin{proof}[Proof of Theorem~\ref{theorem_half_canonical} for harmonic forms]
Choose a prime $p\equiv1\pmod{4M}$ and set $A_p=pT_{1/2}(p^2)$, with $T_{1/2}(p^2)$ normalized as in \cite[Theorem~1.7]{shimura1973modular}. On the holomorphic part we have
\begin{equation}\label{equation_half_hecke_action}
a_{A_pF}(n)=p\,a_F(p^2n)+\leg{n}{p} a_F(n)+a_F(n/p^2).
\end{equation}
By \eqref{equation_half_hecke_action}, $A_p$ preserves the canonical congruence at every prime $\ell\ne p$. With our normalization, the Hecke action on the shadow satisfies $\xi_{1/2}(A_pF)=T_{3/2}(p^2)(\xi_{1/2}F)$ (cf.~\cite[(7.2)]{bruinier2010heegner}).

Multiplication by $\theta$ identifies $S_{3/2}(\Gamma_1(M))$ with
\[
 \{u\in M_2(\Gamma_1(M)):\ord_c u>\ord_c\theta
                         \text{ at every cusp }c\},
\]
since $\theta$ has no zeros in the upper half-plane and $\nu_\theta^4=1$ on $\Gamma_1(M)$. These conditions on cusp coefficients determine a basis over a computable number field. Since $p\equiv1\pmod{4M}$, the matrix of $T_{3/2}(p^2)$ in the corresponding cusp form basis is determined by
\[
 a_{T_{3/2}(p^2)h}(n)=a_h(p^2n)+\leg{-n}{p}a_h(n)+p\,a_h(n/p^2).
\]
The product of the Galois conjugates of its characteristic polynomial has rational coefficients. After clearing denominators, we obtain a nonzero polynomial $P\in\Z[X]$
such that $P(T_{3/2}(p^2))=0$ on $S_{3/2}(\Gamma_1(M))$. By Hecke equivariance,
\[
 \xi_{1/2}(P(A_p)F)=P(T_{3/2}(p^2))\,\xi_{1/2}F=0,
\]
so $P(A_p)F$ is weakly holomorphic.

We show that every form in $\ker P(A_p)$ is holomorphic. For a form $F$, let
\[
s(F):=\max_c\max\{0,-\ord_{q_c}F_c^+/h_c\}.
\]
Suppose $s(F)>0$ and choose a scaling matrix $\gamma$ for a cusp attaining this maximum. The matrices in the slash sum for $A_p$ are
\begin{equation}\label{equation_half_hecke_representatives}
\begin{pmatrix}
1&j\\0&p^2
\end{pmatrix}\ (0\le j<p^2),\qquad
\begin{pmatrix}
p&j\\0&p
\end{pmatrix}\ (1\le j<p),\qquad
\begin{pmatrix}
p^2&0\\0&1
\end{pmatrix},
\end{equation}
each with a nonzero factor. These matrices represent the left $\mathrm{SL}_2(\Z)$-classes of
primitive integral matrices of determinant $p^2$. Since right multiplication by $\gamma$ permutes these classes, there is a unique representative $\alpha$ such that
\[
\alpha\gamma=\delta\,\begin{pmatrix}p^2&0\\0&1\end{pmatrix}, \qquad \delta\in\mathrm{SL}_2(\Z).
\]
As $p\equiv1\pmod M$, we have
\[
\delta\gamma^{-1}\equiv\alpha \equiv\begin{pmatrix}1&*\\0&1\end{pmatrix}\pmod M.
\]
Thus the expansions of $F$ at $\delta$ and $\gamma$ agree up to a nonzero scalar. At the chosen cusp the holomorphic part of the $\alpha$-summand has lowest exponent $-p^2s(F)$, while those of the other summands have exponents at least $-s(F)$. Since $s(F)>0$, this term survives. No cusp has a lower exponent, as every scaling factor is at most $p^2$. Iterating, we obtain
\[
s(A_p^jF)=p^{2j}s(F)\qquad(j\ge0).
\]
Hence the top iterate in $P(A_p)F$ has a polar term that cannot cancel.

Let $F\in\ker P(A_p)$ and $g=\xi_{1/2}F$. By the preceding argument, $F_c^+$ has no negative Fourier exponents at any cusp $c$. Applying the Bruinier--Funke pairing \cite[Proposition~3.5]{bruinier2004geometric} to $F$ and its cuspidal shadow $g$, we obtain
\[
\int_{\Gamma_1(M)\backslash\mathbb H}|g(\tau)|^2 y^{3/2}\frac{dx\,dy}{y^2}
=\sum_c h_c\,a_{F_c^+g_c}(0)
=\sum_c h_c\sum_{t>0} a_{F_c}(-t)\,a_{g_c}(t)=0,
\]
so $g=0$ and $F$ is weakly holomorphic. There are no cusp poles, so $F\in M_{1/2}(\Gamma_1(M))$.

Both lattices
\[
I=P(A_p)\Lambda,\qquad J=\Lambda\cap\ker P(A_p)
\]
consist of weakly holomorphic forms. Every form in $J$ is holomorphic at the cusps. If $s_0$ bounds $s(F)$ on $\Lambda$, then $s(P(A_p)F)\le p^{2\deg P}s_0$. We compute the image coefficients from \eqref{equation_half_hecke_action}. For sufficiently large $a$, the products $\theta\Delta^a P(A_p)F$ are holomorphic forms of integral weight. The valence formula then reduces the computation of $J$ to a finite system of Fourier coefficient equations.

Applying the weakly holomorphic case of Theorem~\ref{theorem_half_canonical} to $I$ and $J$ gives computable bounds $L(M,I)$ and $L(M,J)$, respectively. Let $\ell\ne p$ be a prime with $\ell>\max\{L(M,I),L(M,J)\}$, and suppose that $U_\ell F^+\equiv0\pmod{\mathfrak l}$. By \eqref{equation_half_hecke_action}, $U_\ell P(A_p)F\equiv0$ modulo $\mathfrak l$, so $P(A_p)F\in\mathfrak lI =P(A_p)(\mathfrak l\Lambda)$. Subtracting a preimage in $\mathfrak l\Lambda$ from $F$ gives $F_0\in J$ with $U_\ell F_0\equiv0$. Applying the theorem to $J$ shows $F_0\in\mathfrak lJ$ and hence $F\in\mathfrak l\Lambda$. Thus we may take $L(M,\Lambda)=\max\{p,L(M,I),L(M,J)\}$.
\end{proof}
\subsection{Noncanonical congruences}\label{subsection_half_poles}

Let $\ell\ge5$ be prime and work at full level as in Theorem~\ref{theorem_katz_theta}, with $N\ge3$ and $\ell\nmid N$. At every cusp use $Q:=q^{1/D}$ with the same denominator $D$ prime to $\ell$. We take residue classes of the integer exponents $m$ in $Q^m$, including negative $m$. Set $\vartheta:=D\Theta$, so that $\vartheta(Q^m)=mQ^m$.

\begin{lemma}\label{lemma_half_square_orbit}
Let $G$ be a weakly holomorphic form over $\overline{\F}_\ell$ of weight $k\in\tfrac12+\Z$ with scalar multiplier. Assume that $G^2$ has trivial multiplier on $\Gamma(N)$. If the expansion of $G$ at one cusp vanishes on a class $c\ne0\bmod\ell$, then at every cusp $\mathfrak a$ we have
\[
a_{G_{\mathfrak a}}(m/D)=0\qquad\text{whenever }\leg{m}{\ell}=\leg{c}{\ell}.
\]
If the coefficients at all $m\equiv0\pmod\ell$ vanish at one cusp, then $a_{G_{\mathfrak a}}(m/D)=0$ for every $m\equiv0\pmod\ell$ at every cusp $\mathfrak a$.
\end{lemma}
\begin{proof}
Let $Y$ be a weakly holomorphic form of integral weight on $\Gamma(N)$. Vanishing on $c\ne0\bmod\ell$ at one cusp is equivalent there to $(\vartheta-c)^{\ell-1}Y=Y$, or
\[
 \sum_{j=1}^{\ell-1}c^{\ell-1-j}\vartheta^jY=0.
\]
Only $j=1,v+1$ have weight congruent to $\mathrm{wt}(Y)+2\bmod{\ell-1}$. We separate the terms by weight as in \cite[proof of Proposition~3]{kiming1992congruences} and multiply the lower-weight term by $A^{v+1}$ to obtain
\begin{equation}\label{equation_half_orbit_derivative}
 \vartheta^{v+1}Y=-\leg{c}{\ell}A^{v+1}\vartheta Y.
\end{equation}
For the zero class the corresponding identity is $\vartheta^{\ell-1}Y=A^{\ell+1}Y$. Both identities are between forms of equal weight, so the $q$-expansion principle carries each to every cusp.

Assume $G\ne0$ and take $Y=G^{\ell+1}=(G^2)^{(\ell+1)/2}$. At each cusp $G^\ell$ is a nonzero Laurent series in $Q^\ell$, so $Y$ and $G$ vanish on the same residue classes. Since $\vartheta(G^\ell)=0$ and $A$ has expansion $1$, we may cancel $G^\ell$ in the cusp expansions. For $c\ne0$ and $\ell\nmid m$ this yields
\[
 \left(\leg{m}{\ell}+\leg{c}{\ell}\right)a_{G_{\mathfrak a}}(m/D)=0.
\]
For $c=0$, the identity $\vartheta^{\ell-1}G_{\mathfrak a}=G_{\mathfrak a}$ forces all coefficients with $\ell\mid m$ to vanish.
\end{proof}

\begin{lemma}\label{lemma_half_derivative_determinant}
Let $Z$ be a modular form of positive integral weight $w$ on $\Gamma$ over $\C$, and let $r\ge1$. Define
\[
W_r(Z):=\det_{0\le i,j<r}\left(\frac{\Theta^{i+j}Z}{(w)_{i+j}}\right),
\]
where $(w)_0=1$ and $(w)_n=w(w+1)\cdots(w+n-1)$ for $n\ge1$. Then $W_r(Z)$ is a modular form of weight $rw+2r(r-1)$ on $\Gamma$. More precisely, for every $\gamma\in\mathrm{SL}_2(\Z)$,
\[
W_r(Z)|_{rw+2r(r-1)}\gamma=W_r(Z|_w\gamma).
\]
\end{lemma}

\begin{proof}
For $\gamma=\left(\begin{smallmatrix}a&b\\c&d\end{smallmatrix}\right)$, write $X=c/(2\pi i(c\tau+d))$. By the transformation law for derivatives (\cite[Proposition~19]{zagier2008elliptic}),
\[
\frac{(\Theta^n Z)|_{w+2n}\gamma}{(w)_n}
=\sum_{t=0}^n\binom nt X^{n-t}
  \frac{\Theta^t(Z|_w\gamma)}{(w)_t}.
\]
Let $P$ be the lower triangular matrix with entries $P_{it}=\binom it X^{i-t}$ for $0\le t\le i<r$. Using the formula with $n=i+j$ and applying Vandermonde's identity, we obtain the transformed matrix by multiplying the matrix defining $W_r(Z|_w\gamma)$ by $P$ on the left and $P^{\mathsf t}$ on the right. Taking determinants proves the claim.
\end{proof}

\begin{proof}[Proof of Theorem~\ref{theorem_half_noncanonical}\textup{(i)}]
Suppose that $F$ has a cusp pole. The square $F^2$ has trivial character on $\Gamma_1(M)$, so we can apply Lemma~\ref{lemma_half_square_orbit} with $N=M$. Let $c\not\equiv0\pmod\ell$ be the class of the $q$-exponents in the given congruence, and set $s=\leg{c}{\ell}$. Since $q^n=Q^{Dn}$, the corresponding class of $Q$-exponents is $Dc\bmod\ell$.

After enlarging $K$ if necessary, write $F=\sum_{\chi\bmod M}F_\chi$, where $F_\chi\in M^!_{1/2}(\Gamma_0(M),\nu_\theta\chi)$. For $\ell\nmid\varphi(M)$ and every $m$ with $\leg{m}{\ell}=\leg{Dc}{\ell}$, we have
\[
[Q^m]F_\chi=\frac{1}{\varphi(M)}
\sum_{d\in(\Z/M\Z)^\times}\chi(d)^{-1}
[Q^m](\langle d\rangle F)
\equiv 0\pmod{\mathfrak l}.
\]
Since $F$ has a cusp pole, so does some $F_\chi$. We denote this component again by $F$, with multiplier $\nu_\theta\chi$ on $\Gamma_0(M)$.

 By Lemma~\ref{lemma_half_square_orbit},
\[
a_F(n)\equiv0\pmod{\mathfrak l}\qquad\text{whenever }\leg{n}{\ell}=s.
\]
Writing $A_\ell=\ell T_{1/2}(\ell^2)$, we have
\[
a_{A_\ell F}(n)=\ell a_F(\ell^2n)+\chi(\ell)\leg{n}{\ell}a_F(n)+\chi(\ell)^2a_F(n/\ell^2).
\]
The reduction $G$ of $A_\ell F+s\chi(\ell)F$ thus has coefficients at infinity only at multiples of $\ell$, so $\Theta(G^2)=0$. Let $-h<0$ be the least exponent among all cusp expansions of $F$ in powers of $q$, and choose a cusp $a/d$ with $d>0$ where that exponent occurs. For all sufficiently large $\ell$, the coefficient of $q^{-h}$ at $a/d$ is a unit at every $\mathfrak l\mid\ell$ and $\ell\nmid MDd$.

Recall that $A_\ell$ is defined by a slash sum over the matrix representatives in \eqref{equation_half_hecke_representatives}, with $p=\ell$. Right multiplication by a cusp matrix permutes the left $\mathrm{SL}_2(\Z)$-classes of these matrices. The upper triangular factors then scale exponents by $\ell^2$, $1$, or $\ell^{-2}$, and exactly one factor has scale $\ell^2$. At the cusp $\ell^2 a/d$, the term of scale $\ell^2$ comes from $\ell^{-1}F(\tau/\ell^2)$. Indeed, if $\gamma$ has first column $(\ell^2a,d)^t$, then
\[
\begin{pmatrix}1&0\\0&\ell^2\end{pmatrix}\gamma=\delta\begin{pmatrix}\ell^2&t\\0&1\end{pmatrix},\qquad \delta\in\mathrm{SL}_2(\Z),\quad \delta\infty=a/d.
\]
The weight-$1/2$ factor cancels $\ell^{-1}$ up to a root of unity. Since every other summand has exponents at least $-h$, the coefficient of $q^{-\ell^2h}$ at $\ell^2a/d$ is a $\mathfrak l$-unit. At any cusp, each exponent below $-h$ therefore has the form $\ell^2x$ with $x\in D^{-1}\Z$ and $x\ge-h$. After clearing cusp poles, the $q$-expansion principle ensures integrality at every cusp, so these restrictions pass to the reduction $G$.

Since $\Theta(G^2)=0$, by Theorem~\ref{theorem_katz_theta}\textup{(ii)}, there is a weakly holomorphic form $H$ of weight $2-\ell$ such that
\[
G^2=A^{\ell-1}H^\ell=(AH)^{2v}H.
\]
Thus $Y:=G/(AH)^v$ satisfies $Y^2=H$ and
\[
A^vY^\ell=(AY^2)^vY=(AH)^vY=G.
\]
Since $AH$ has weight one, $Y$ has weight $k:=\tfrac12-v=1-\tfrac{\ell}{2}$ and has no interior poles by $Y^2=H$. From $A^vY^\ell=G$, at every cusp $c$ we see that $G_c$ and $Y_c^\ell$ have the same Fourier expansion. Thus every $Q$-exponent of $G_c$ is divisible by $\ell$. For $\ell>Dh$, every negative such exponent $m$ satisfies $m\le-\ell<-Dh$, so the preceding cusp estimate gives $\ell^2\mid m$. It follows that every negative $Q$-exponent of $Y_c$ is divisible by $\ell$. Moreover, the least $q$-exponent of $G_c$ is at least $-\ell^2h$, so
\[
\ord_c Y=\frac{1}{\ell}\ord_c G\ge -\ell h h_c,\qquad\sum_c\max\{0,-\ord_c Y\}\le \ell h\sum_c h_c,
\]
where $c$ runs over the cusps of $\Gamma(N)$.

Choose a fixed even integer $r\ge2$ with $r>24h$, and suppose that $\ell>2r$. Take $B=\theta\Delta^u$ with $u\ge1$ large enough that $Z=B^\ell Y$ is holomorphic at every cusp. On $\Gamma(N)$, the form $Z$ has trivial multiplier and integral weight $w=1+12u\ell$. By Katz's base-change theorem \cite[Theorem~1.7.1]{katz1973p}, choose a characteristic-zero lift $\widetilde Z$ of the same level and weight.

Write $\rho$ for reduction modulo $\mathfrak l$. For $0\le n\le2r-2$, we have $(w)_n\equiv n!\not\equiv0\pmod\ell$, so we can define
\[
W_r(Y):=\frac{\rho\bigl(W_r(\widetilde Z)\bigr)}{B^{r\ell}}.
\]
By Lemma~\ref{lemma_half_derivative_determinant}, this quotient is a weakly holomorphic  form of weight $rk+2r(r-1)$. By the transformation law in the lemma, we have
\[
(W_r(Y))_c=\det_{0\le i,j<r}\left(\frac{\Theta^{i+j}Y_c}{(k)_{i+j}}\right),
\]
since $Z_c=B_c^\ell Y_c$, $\Theta(B_c^\ell)=0$, and $w\equiv k\pmod\ell$.

At every cusp, $\Theta$ kills the principal part and constant term of $Y_c$. Thus only the top-left entry of the determinant can have a pole, and
\[
\sum_c\max\{0,-\ord_c W_r(Y)\}\le \sum_c\max\{0,-\ord_c Y\}\le \ell h\sum_c h_c.
\]

To prove that $W_r(Y)\ne0$, choose a cusp $c$ at which $Y$ has a pole. We first check that $Y_c$ has a nonzero coefficient at some exponent coprime to $\ell$. If $Y_c$ is a series in $Q^\ell$, then $H_c=Y_c^2$ is also a series in $Q^\ell$, which implies $\Theta H=0$ by the $q$-expansion principle. Thus $H=A^{\ell-2}H_1^\ell$ with $\mathrm{wt}(H_1)=2-\ell$ by Theorem~\ref{theorem_katz_theta}\textup{(ii)}. At every cusp $\mathfrak a$ we have $\ell\ord_{\mathfrak a}H_1=2\ord_{\mathfrak a}Y$. Hence by the valence formula for $H_1$,
\[
\frac{\ell-2}{12}\sum_{\mathfrak a}h_{\mathfrak a}
\le \sum_{\mathfrak a}\max\{0,-\ord_{\mathfrak a}H_1\}
\le 2h\sum_{\mathfrak a}h_{\mathfrak a}.
\]
Thus $\ell-2\le24h<r$, contrary to $\ell>2r$ and $r\ge2$. Let $m$ be the least exponent of $Q$ occurring in $Y_c$ with $\ell\nmid m$. Since $\Theta$ kills the principal part of $Y_c$, we have $m>0$. For $n\ge1$ the leading term of $\Theta^nY_c$ is $a_m(m/D)^nQ^m$. Delete row and column $0$ to form the minor $M_c$. Since $(k)_n\equiv n!\pmod\ell$ for $n\le 2r-2$, its coefficient at $Q^{(r-1)m}$ is a nonzero multiple of
\[
\det_{1\le i,j<r}\left(\frac{1}{(i+j)!}\right).
\]
After we multiply row $i$ by the unit $(i+r-1)!$, the determinant equals, up to sign, the Vandermonde determinant at $1,\ldots,r-1$ and is therefore nonzero modulo $\ell$. Since $Y_c$ has a pole, $Y_c M_c$ has order below $(r-1)m$, whereas each term without $Y_c$ has order at least $rm$. Hence $W_r(Y)\ne0$.

Applying the valence formula to $W_r(Y)$ and using its pole bound, we obtain
\[
-\frac{r(1-\ell/2)+2r(r-1)}{12}\sum_c h_c\le \sum_c\max\{0,-\ord_c W_r(Y)\}
\le \ell h\sum_c h_c,
\]
and
\begin{equation}\label{equation_half_noncanonical_prime_bound}
 \ell\le \frac{2r(2r-1)}{r-24h}.
\end{equation}
Since $r>24h$ was fixed independently of $\ell$, this proves the required bound.
\end{proof}

For a holomorphic form, the next corollary gives the converse direction of Theorem~\ref{theorem_half_noncanonical}\textup{(i)}.

\begin{corollary}\label{corollary_half_any_density}
Let $0\ne F\in M_{1/2}(\Gamma_1(M))$. Let $D_F$ be the set of positive squarefree integers $d$ for which $a_F(dm^2)\ne0$ for some $m\ge1$. Choose $d_0\in D_F$ and let \[
K_F=\Q(\sqrt{d/d_0}:d\in D_F).
\]
Outside a finite set of rational primes, $F$ has a simple congruence modulo some $\mathfrak l\mid\ell$ if and only if $\ell$ splits completely in $K_F$. In particular, the set of such primes has natural density $1/[K_F:\Q]$.
\end{corollary}
\begin{proof}
By the Serre--Stark basis theorem \cite{serre1977modular}, $D_F$ is finite and nonempty. Theorem~\ref{theorem_half_canonical} excludes the canonical class for all sufficiently large $\ell$. For each $d\in D_F$, choose one nonzero coefficient $a_F(dm_d^2)$. Outside finitely many rational primes, these coefficients are units at every $\mathfrak l\mid\ell$ and their indices are coprime to $\ell$. By Lemma~\ref{lemma_half_square_orbit}, a congruence in a nonzero class makes all coefficients of the same quadratic sign vanish. Thus a noncanonical congruence occurs precisely when all Legendre symbols $\leg d\ell$ ($d\in D_F$) agree, so the opposite sign cannot appear. This is exactly the splitting condition in $K_F$, and the density follows from the Chebotarev density theorem.
\end{proof}

\begin{proof}[Proof of Theorem~\ref{theorem_half_noncanonical}\textup{(ii)}]
By the Bruinier--Funke pairing used in Section~\ref{subsection_half_test}, we see that $F^+$ must have a negative Fourier exponent at some cusp. By \eqref{equation_unary_basis}, the support of $\xi_{1/2}F$ is contained in finitely many sets $t_i\Z^2$ with $t_i\in\Z_{>0}$. Choose a prime $p\nmid6M\prod_i t_i$. Since no $t_i j^2$ is congruent
to $-p$ modulo $p^2$, we have $S_{p^2,-p}(\xi_{1/2}F)=0$. By Lemma~\ref{lemma_sieve}\textup{(i) and (ii)}, $S_{p^2,p}F$ is a weakly holomorphic modular form and has a pole at some cusp. Any noncanonical congruence for $F^+$ also holds for $S_{p^2,p}F$ in the same class. We can therefore apply part~\textup{(i)} to the fixed form $S_{p^2,p}F$ to bound the possible primes $\ell$.
\end{proof}

To lift forms with prescribed vanishing conditions on their Fourier coefficients at the cusps, we use the following observation. For a fixed $R$-linear map $\varphi:L\to L'$ between lattices, there is a computable finite set of rational primes such that for every $\ell$ outside this set and every $\mathfrak l\mid\ell$,
\begin{equation}\label{equation_lattice_kernel}
\{x\in L:\varphi(x)\in\mathfrak lL'\}=\ker\varphi+\mathfrak lL .
\end{equation}
The torsion subgroup of $L'/\varphi(L)$ is finite, and its order can be computed from a presentation of $\varphi$. For $\ell$ not dividing this order, the inclusion $\varphi(L)\hookrightarrow L'$ remains injective modulo $\mathfrak l$, which proves
\eqref{equation_lattice_kernel}.

\begin{remark*}
Let $\Lambda$ be an $R$-lattice of weight-$1/2$ weakly holomorphic forms, or of harmonic weak Maass forms whose shadows lie in the span of unary theta cusp forms. Write 
\[
\Lambda_{\mathrm{hol}}=\Lambda\cap M_{1/2}(\Gamma_1(M)).
\]
Take $\ell$ sufficiently large in terms of $M$ and $\Lambda$, and let $\mathfrak l$ be any prime above $\ell$. If $F\in\Lambda$ and $F^+$ has a noncanonical congruence, then
\[
F\in\Lambda_{\mathrm{hol}}+\mathfrak l\Lambda.
\]
In the weakly holomorphic case, the same cusp pole bounds apply to every element of $\Lambda$. On each character component, a sharper pole bound amounts to the vanishing of finitely many principal-part coefficients. By \eqref{equation_lattice_kernel}, for all sufficiently large $\ell$, a reduced character component with least cusp exponent $-h<0$ admits a characteristic-zero lift with no cusp exponent below $-h$. Thus \eqref{equation_half_noncanonical_prime_bound} rules out a pole of the reduction of $F$ at any cusp. In the harmonic case, choose a single prime $p$ as above for all generators of $\Lambda$. Every form in $S_{p^2,p}\Lambda$ is weakly holomorphic, and $S_{p^2,p}F$ inherits the noncanonical congruence of $F^+$. The same argument therefore rules out a pole of the reduction of $S_{p^2,p}F$ at any cusp.

For $G\in\Lambda$, let $\varphi(G)$ consist of the Fourier coefficients of negative index at all cusps of $G$ in the weakly holomorphic case and of $S_{p^2,p}G$ in the harmonic case. In both cases $\ker\varphi=\Lambda_{\mathrm{hol}}$. Indeed, in the harmonic case, if $G\notin\Lambda_{\mathrm{hol}}$, then $G^+$ has a cusp pole
by the Bruinier--Funke pairing, and a cusp pole survives the sieve by Lemma~\ref{lemma_sieve}\textup{(ii)}. Since $\varphi(F)\equiv0\pmod{\mathfrak l}$, we conclude from \eqref{equation_lattice_kernel} that $F\in\Lambda_{\mathrm{hol}}+\mathfrak l\Lambda$.
\end{remark*}

\section{Simple congruences in weight \texorpdfstring{$3/2$}{3/2}}\label{section_three}

We begin with the canonical class. For all sufficiently large $\ell$, we first show that any weakly holomorphic $f\in\Lambda$ with $U_\ell f\equiv0\pmod{\mathfrak l}$ is congruent modulo $\mathfrak l$ to a cusp form in $\Lambda$.

\subsection{Fourier support at the cusps}\label{subsection_support}

We first reduce to the case that $\nu_g$ comes from a holomorphic eta-quotient. Let $u(\tau)=\prod_{a\mid N}\eta(a\tau)^{r_a}$ have weight $1/2$, and let $d$ be the positive squarefree integer in the square class of $\prod_{a\mid N}a^{r_a}$. 

\begin{lemma}\label{lemma_eta_transfer}
Let $h(\tau)=\eta(24d\tau)$ and $N'=576N$. The quotient $u(24\tau)/h(\tau)$ is a modular unit on $X_0(N')$, and $\ord_c h>0$ at every cusp. We have the injection
\[
V_{24}:M^!_{3/2}(\Gamma_1(N),\nu_u^{-1})\hookrightarrow M^!_{3/2}(\Gamma_1(N'),\nu_h^{-1}).
\]
On $\Gamma_1(N')$ the multiplier $\nu_h^{-1}$ agrees with the standard weight-$3/2$ multiplier $\nu_\theta^3$. For every $f$ in its domain, $f\in S_{3/2}(\Gamma_1(N),\nu_u^{-1})$ if and only if $V_{24}f\in S_{3/2}(\Gamma_1(N'),\nu_h^{-1})$.
\end{lemma}
\begin{proof}
For $u(24\tau)/h(\tau)$ at level $N'$, with $d\mid N$, the two sums in Newman's criterion are
\[
24\Bigl(\sum_{a\mid N}ar_a-d\Bigr),\qquad
24\Bigl(\sum_{a\mid N}(N/a)r_a-N/d\Bigr).
\]
Since $\sum_{a\mid N}r_a=1$, the character is determined by $(\prod_{a\mid N}a^{r_a})/d$, a rational square. By Newman's criterion \cite[Theorem~1.64]{ono2004web}, $u(24\tau)/h(\tau)$ is a modular unit on $X_0(N')$. Thus $u(24\tau)$ and $h$ have the same multiplier. For $h/\theta$, using $\theta(\tau)=\eta(2\tau)^5/(\eta(\tau)^2\eta(4\tau)^2)$, the two sums in the criterion are $24d$ and $24N/d$. Hence $h/\theta$ has a Dirichlet character on $\Gamma_0(N')$ and $\nu_h^{-1}=\nu_\theta^{-1}=\nu_\theta^3$ on $\Gamma_1(N')$.

The product $(V_{24}u)(V_{24}f)=V_{24}(uf)$ has weight two and trivial character on $\Gamma_1(N')$, so $V_{24}f$ has multiplier $\nu_h^{-1}$. The form $V_{24}f$ is cuspidal if and only if $f$ is.
\end{proof}

For $\ell\nmid24$, dilation $V_{24}$ is injective on reduced $q$-expansions and commutes with $U_\ell$. By the lemma, we may therefore assume in the following proof that $g$ is holomorphic at the cusps.

\begin{lemma}\label{lemma_cartier}
Let $\ell\ge5$ be a prime with $\ell\nmid N$. If $f\in M^!_{\ell+1}(\Gamma_1(N),\overline{\F}_\ell)$ and $U_\ell f=0$, then $f/A\in M_2^!(\Gamma_1(N),\overline{\F}_\ell)$. Moreover,
\[
\ker(U_\ell\mid M_{\ell+1})=A\,\ker(U_\ell\mid S_2).
\]
\end{lemma}
\begin{proof}
To apply Theorem~\ref{theorem_katz_theta}, we regard $f$ as a form on $\Gamma(M)$, where $M\ge3$ is a multiple of $N$ prime to $\ell$. Since $U_\ell f=0$, the $q$-expansions of $\Theta^{\ell-1}f$ and $f$ agree at infinity, which implies
\[
\Theta^{\ell-1}f=A^{\ell+1}f.
\]
If $A\nmid f$, then $w(f)=\ell+1$. By Theorem~\ref{theorem_katz_theta}\textup{(i)}, we have
\[
w(\Theta^jf)=(j+1)(\ell+1)\qquad(0\le j\le\ell-1),
\]
since $\ell\nmid(j+1)(\ell+1)$ for $0\le j\le\ell-2$. Taking $j=\ell-1$ contradicts $w(\Theta^{\ell-1}f)=w(f)$. Thus $f/A$ is weakly holomorphic of weight two and transforms on $\Gamma_1(N)$.

If $f$ is holomorphic, then $f/A$ is holomorphic at every cusp, where $A$ has expansion $1$. Its expansion there agrees with that of $\Theta^{\ell-1}f$, whose constant term is zero. Hence $f/A\in S_2$, and the second assertion is proved.
\end{proof}

By the classification and theta expansions in \cite[Theorem~1 and \S3]{bhattacharya2017holomorphic}, we may write
\begin{equation}\label{equation_theta}
g(\tau)=\sum_{m\in\Z}b(m)q^{tm^2},\qquad t\in\Q_{>0},
\end{equation}
where $b$ is an even periodic function with algebraic values. We further assume that $\ell$ divides neither the numerator nor the denominator of $t$, and let $\varepsilon_\ell=\leg{-t}{\ell}$.

We use the Rankin--Cohen bracket in the normalization of \cite{wang2026explicit},
\[
[f,g]_v=\sum_{j=0}^v(-1)^j\binom{v+1/2}{v-j}\binom{v-1/2}{j}
\Theta^jf\,\Theta^{v-j}g .
\]
At a cusp $c$, its expansion is $[f_c,g_c]_v$ by covariance. In particular its order is at least $\ord_c f+\ord_c g$. Following \cite[Lemma~7 and proof of Lemma~8]{wang2026explicit}, we have
\begin{equation}\label{equation_bracket_reduction}
[f,g]_v\equiv g\Theta^vf\pmod{\mathfrak l}
\end{equation}
at every cusp.

\begin{definition}\label{definition_sign}
A reduced cusp expansion $u_c$ has \emph{sign $\delta$} at $c$, for $\delta=\pm1$, if
\[
a_{u_c}(x)=0 \qquad\text{whenever}\qquad \leg{-tx}{\ell}\ne\delta.
\]
Here $x=m/h_c$ for the term $q_c^m$. A reduced form has sign $\delta$ if all its cusp expansions have this sign.
\end{definition}

At the cusp $c$ the sign condition is equivalent to $u_c=\delta\leg{-t}{\ell}\Theta^v u_c$.

\begin{proposition}\label{proposition_support}
Fix bounds on the cusp pole orders. For all sufficiently large $\ell$, let $f$ be a $\mathfrak l$-integral form satisfying these bounds and $U_\ell f\equiv0\pmod{\mathfrak l}$. There is a unique decomposition $\bar f=f_++f_-$ such that $f_\delta$ has sign $\delta$ at every cusp. Both summands lift to characteristic-zero forms of the original level and multiplier satisfying the prescribed pole bounds. At infinity,
\begin{equation}\label{equation_signed_splitting}
f_\pm=\tfrac12\bigl(f\pm\leg{-t}{\ell}\Theta^v f\bigr).
\end{equation}
\end{proposition}
\begin{proof}
Define a form of weight $\ell+1$ by
\begin{equation}\label{equation_weak_k}
K_\ell(f):=E_{\ell-1}gf-\leg{-t}{\ell}[f,g]_v.
\end{equation}
At $c$ its order is at least $\ord_c g+\ord_c f$. By \eqref{equation_bracket_reduction}, its reduction at infinity is $g(f-\leg{-t}{\ell}\Theta^v f)$. Using the theta expansion \eqref{equation_theta} and the coefficient calculation in \cite[proof of Lemma~8]{wang2026explicit}, we obtain
\[
U_\ell K_\ell(f)\equiv(U_\ell f)\sum_{j\in\Z} b(\ell j)q^{t\ell j^2}
\equiv 0 \pmod{\mathfrak l}.
\]

By Lemma~\ref{lemma_cartier}, $K_\ell(f)/A$ is weakly holomorphic of weight two. Over the residue field define
\[
 f_-=\frac{K_\ell(f)}{2Ag},\qquad f_+=\bar f-f_-.
\]
For all sufficiently large $\ell$, the reduction of $g$ has no zeros away from the cusps, so $f_-$ is weakly holomorphic. At each cusp $c$, \eqref{equation_bracket_reduction} and the expansion $A_c=1$ imply
\[
a_{(f_\delta)_c}(x)=\tfrac12\left(1+\delta\leg{-tx}{\ell}\right)a_{f_c}(x)
\qquad(\delta=\pm1).
\]
Since $\eta^2$ has trivial character on $\Gamma(12)$, each $\eta(a\tau)^2$ with $a\mid N$ has trivial character on $\Gamma(12N)$, and so does $f^2$. By the assertion of Lemma~\ref{lemma_half_square_orbit}, $a_{f_c}(x)=0$ whenever $x\equiv0\pmod\ell$. This proves the sign condition at every cusp and \eqref{equation_signed_splitting} at infinity. The supports there are disjoint, which proves uniqueness.

It remains to lift $f_\pm$ to characteristic zero with the prescribed pole bounds. At each cusp $c$, the formula above for $a_{(f_\delta)_c}(x)$ shows that this coefficient vanishes whenever $a_{f_c}(x)$ does, so both summands satisfy these bounds. Choose $r$ so that $g\Delta^r$ clears these bounds. In $M_{2+12r}(\Gamma_1(N))$ the required cusp orders impose finitely many linear conditions on Fourier coefficients. As in Section~\ref{subsection_half_test}, outside a fixed computable set of primes a basis of the ambient space reduces to a basis. Applying \eqref{equation_lattice_kernel} to the map recording the cusp coefficients that must vanish, we obtain lifts of $g\Delta^r f_\pm$ with the required cusp orders. After division by $g\Delta^r$, these give lifts of $f_\pm$ with the prescribed pole bounds.
\end{proof}

When $gf$ is holomorphic, $2g f_-=K_\ell(f)/A\in\ker(U_\ell\mid S_2)$ by Lemma~\ref{lemma_cartier}. If $U_\ell$ is injective on $S_2$, then $f_-=0$, so a nonzero coefficient modulo $\mathfrak l$ with $\leg{-tx}{\ell}=-1$ at any cusp rules out a canonical congruence. The condition holds if the Jacobian $J_1(N)$ of $X_1(N)$ has ordinary reduction at $\ell$. Indeed, $E\mapsto E\,dq/q$ identifies the kernel of $U_\ell$ on $S_2$ with the kernel of Cartier. By Oda's comparison theorem \cite[Corollary~5.11]{oda1969first}, the dimension of the latter is the $a$-number of $J_1(N)_{\overline{\F}_\ell}$.

\subsection{Cusp poles and Borcherds differentials}\label{subsection_borcherds}

If $U_\ell f\equiv0\pmod{\mathfrak l}$ and $\ell$ is sufficiently large, we have shown that the two summands in Proposition~\ref{proposition_support} have zero constant term at every cusp. It remains to detect negative powers in the cusp expansions. As in Rolen's proof for $\spt$ on $X_0(6)$ \cite[\S\S4--5]{rolen2026class}, we use the CM residues of logarithmic derivatives of Borcherds products. We construct differentials $\Omega_{F,\lambda}$ whose CM residues are determined by $\lambda$ and the principal parts of $F$, and whose Fourier coefficients at infinity can be computed by Hecke operators.

\subsubsection{Principal parts and pairings}

Keep the holomorphic eta quotient $g$ of Section~\ref{subsection_support} and write $\rho_c=\ord_c g$. Choose a number field $K$ over which the curve, its cusps, $g$, and the spaces of forms are defined. Enlarge $K$ to include the roots of unity and the matrix entries used below, and write $V_K=\operatorname{span}_K\Lambda$. Since $gF$ has integral exponents at infinity, the positive indices of $F$ belong to
\[
\mathcal R:=(\mathbb Z-\rho_\infty)\cap\mathbb Q_{>0}.
\]

\begin{definition}\label{definition_admissible}
For a finitely supported family $\lambda=(\lambda_r)_{r\in\mathcal R}$ over $K$, set
\[
P_\lambda=\sum_r\lambda_rq^{-r},\qquad L_\lambda(F)=\sum_r\lambda_r a_F(r) .
\]
We call $P_\lambda$, or its coefficient family $\lambda$, \emph{admissible}
if $L_\lambda|_W=0$, where $W=S_{3/2}(\Gamma_1(N),\nu_g^{-1})$.
A \emph{lift} of $P_\lambda$ is a form $H_\lambda\in M^!_{1/2}(\Gamma_1(N),\nu_g)$ over $K$ satisfying
\[
\PP((H_\lambda)_\infty)=P_\lambda,\qquad \PP((H_\lambda)_c)=0\quad(c\ne\infty).
\]
A lift is \emph{integral} over a subring $R$ of $K$ if all of its Fourier coefficients at every cusp belong to $R$. We use the same definitions over $\C$.
\end{definition}

\begin{lemma}\label{lemma_duals}
A principal part $P_\lambda$ over $K$ admits a lift if and only if it is admissible. After a computable finite enlargement of $\Sigma$, the same criterion holds for integral principal parts and integral lifts over $R$ and over any localization of $R$.

Let $d=\dim W$ and choose distinct indices $r_0,\ldots,r_d\in\mathcal R$. Then there exists a nonzero admissible relation over $K$ supported on $\{r_0,\ldots,r_d\}$. Moreover, for every prime $\mathfrak l\mid\ell$ with $\ell\notin\Sigma$, the coefficients of this relation can be normalized to lie in $\mathcal O_{K,\mathfrak l}$ with at least one coefficient equal to $1$. With this normalization, the corresponding principal part admits an integral lift over $\mathcal O_{K,\mathfrak l}$.
\end{lemma}
\begin{proof}
When the constant terms are left free, prescribed principal parts $P_c$ at the cusps admit a lift over $\C$ if and only if
\[
\sum_c h_c [q_c^0](P_c G_c)=0 \qquad\text{for every }G\in W
\]
by \cite[Theorem~3.1]{borcherds1999gross}. In our case only the cusp at infinity contributes, and $h_\infty=1$, so the sum is
\[
[q^0](P_\lambda G_\infty)=\sum_r\lambda_r a_G(r)=L_\lambda(G).
\]
Thus $P_\lambda$ admits a lift over $\C$ if and only if it is admissible. Since $g$ has no zeros in the upper half-plane $\mathbb H$, dividing by $g$ reduces the lifting problem to finding a modular function on $X=X_1(N)$ with prescribed principal parts. Once a bound on the pole orders is fixed, this problem can be written as a system of linear equations over $K$. Thus a principal part over $K$ that admits a lift over $\C$ also admits one over $K$.

For the integral criterion, choose $\Sigma$ so that $X$ has a smooth proper model $\mathscr X$ over $R$ with pairwise disjoint cusp sections and $q_c^{-\rho_c}g_c\in R[[q_c]]^\times$ at every cusp $c$. Let
\[
\mathcal L=\mathcal O_{\mathscr X} \Bigl(\sum_c\lfloor\rho_c\rfloor[c]\Bigr).
\]
If $P_\lambda$ is integral and admissible, then for sufficiently large $m$, the quotient $P_\lambda/g$ defines a section of $\mathcal L(m[\infty])/\mathcal L$. The obstruction to lifting this section lies in $H^1(\mathscr X,\mathcal L)$ and vanishes over $K$ by the criterion just proved. Since this module is independent of $m$,
it suffices to show that it is torsion-free.

Choose $m_0$ so that $\deg\mathcal L+m_0>2g(X)-2$ and let $\mathcal L_{m_0}=\mathcal L(m_0[\infty])$. By cohomology and base change, $H^1(\mathscr X,\mathcal L_{m_0})=0$, so the obstruction module is the cokernel of the principal-part map
\[
H^0(\mathscr X,\mathcal L_{m_0})
\longrightarrow H^0(\mathscr X,\mathcal L_{m_0}/\mathcal L).
\]
The torsion subgroup of this cokernel is finite. Its order is computable from a presentation of the map and is independent of $P_\lambda$. Once its prime divisors are included in $\Sigma$, the obstruction vanishes because $H^1(\mathscr X,\mathcal L)$ is torsion-free. The product of $g$ with the resulting section is an integral lift of $P_\lambda$. The same argument applies over any localization of $R$.

For the second assertion , note that every cusp form $G\in W$ with coefficients in $K$ satisfies a common nontrivial relation
\[
\sum_{i=0}^{d}\lambda_i a_G(r_i)=0,
\]
with $\lambda_0,\ldots,\lambda_d\in K$. Divide all the coefficients by one of least $\mathfrak l$-adic valuation. The normalized coefficients are integral at $\mathfrak l$, and one of them is $1$. The relation is still admissible, so the integral criterion gives a lift of the corresponding principal part over $\mathcal O_{K,\mathfrak l}$.
\end{proof}

Let $G_N=\{\pm I\}\Gamma_1(N)$ and let $\widetilde G_N$ be its metaplectic preimage. On $\Gamma_1(N)$, the lift $H_\lambda$ transforms with multiplier $\nu_g$, and $F$ with multiplier $\nu_g^{-1}$. Both transformation laws extend to $G_N$, since the multipliers agree with the slash action of $(-I,i)$. Define
\[
\rho:=\Ind_{\widetilde G_N}^{\operatorname{Mp}_2(\Z)}\nu_g.
\]
For a vector-valued form $\mathbf f$ of weight $k$ and type $\sigma$, we use the convention $\mathbf f|_k\gamma=\sigma(\gamma)\mathbf f$ for $\gamma\in\operatorname{Mp}_2(\Z)$. Let $\FF$ and $\HH_\lambda$ be the vector-valued forms induced from $F$ and a chosen lift $H_\lambda$, of types $\rho^\vee$ and $\rho$, respectively. For each chosen representative $\gamma$ of $\widetilde G_N\backslash\operatorname{Mp}_2(\Z)$, the components are $F|_{3/2}\gamma$ and $H_\lambda|_{1/2}\gamma$.

Let $\mathcal S$ be the finite set of $s>0$ for which $q^{-s}$ occurs in a cusp expansion of some $F\in V$, with $q=q_c^{h_c}$. For each $s\in\mathcal S$, define the linear functional $\alpha_s\in\rho^\vee$ by $\alpha_s=a_{\FF}(-s)$, the coefficient
of $q^{-s}$ in $\FF$. In the coset basis of $\rho$, its value on
$v=(v_\gamma)_\gamma$ is
\[
\alpha_s(v)=\sum_\gamma v_\gamma\,a_{F|_{3/2}\gamma}(-s),
\]
where $\gamma$ runs over the chosen representatives. With this notation,
\begin{equation}\label{equation_source_pp}
\PP\FF=\sum_{s\in\mathcal S}\alpha_s q^{-s},
\qquad
\alpha_s\rho(T)=\ee{s}\alpha_s.
\end{equation}
The second identity follows by comparing the coefficients of $q^{-s}$ in the transformation law for $\FF$ under $T$.

Let $\beta$ be the basis vector of $\rho$ for the identity coset. The cusp $\infty$ has width one, and $H_\lambda$ is holomorphic at every other cusp, so only the identity component contributes to the principal part of $\HH_\lambda$. Thus, for any scalar form $f$ and its induced form $\mathbf f$,
\begin{equation}\label{equation_beta}
\PP\HH_\lambda=P_\lambda\beta,\qquad
\langle a_{\mathbf f}(r),\beta\rangle=a_f(r)
\quad(r\in\mathcal R).
\end{equation}
The equality $a_{\FF}(0)=0$ holds exactly when the constant terms of $F$ vanish at all cusps.

\begin{lemma}\label{lemma_cusp_residue_pairing}
Let $\mathbf f,\mathbf h$ be weakly holomorphic forms of dual types and weights $3/2$ and $1/2$ on $\operatorname{Mp}_2(\Z)$. With $\langle\, ,\,\rangle$ the evaluation pairing, define
\[
\mathcal P_-(\mathbf f,\mathbf h):=\sum_{x<0}\langle a_{\mathbf f}(x),a_{\mathbf h}(-x)\rangle.
\]
Then
\begin{equation}\label{equation_residue_pairing}
\mathcal P_-(\mathbf f,\mathbf h)+\langle a_{\mathbf f}(0),a_{\mathbf h}(0)\rangle+\sum_{x>0}\langle a_{\mathbf f}(x),a_{\mathbf h}(-x)\rangle=0 .
\end{equation}
For weakly holomorphic scalar forms $f,H$ of these weights and dual multipliers on the same finite-index subgroup, the corresponding identity is 
\[
\sum_c h_c[q^0](f_cH_c)=0.
\]
\end{lemma}
\begin{proof}
The pairing $\langle\mathbf f,\mathbf h\rangle$ is a weight-two modular form on $\mathrm{SL}_2(\mathbb Z)$. The associated differential can have a pole only at infinity, so its residue there is zero, proving \eqref{equation_residue_pairing}. For scalar forms, apply the residue theorem on the modular curve and use $dq/q=h_c\,dq_c/q_c$ at $c$.
\end{proof}

We remark that for $\mathbf h=\HH_\lambda$ and $\mathbf f$ induced from $f$, the last sum in \eqref{equation_residue_pairing} equals $L_\lambda(f)$ by \eqref{equation_beta}.

\subsubsection{Borcherds differentials}

To realize the multiplier of $g$ in a Weil representation, we express \eqref{equation_theta} in terms of the theta series of a rank-one
lattice. For an even lattice $L$, denote its dual by $L'$ and its discriminant group by $A_L=L'/L$, with quadratic form induced by $Q(y)=(y,y)/2$. In the standard basis $(e_\mu)$ of $\C[A_L]$, we use the convention $\rho_L(T)e_\mu=\ee{Q(\mu)}e_\mu$. The theta series of the rank-one lattice $\langle2m\rangle$ is
\[
\boldsymbol{\vartheta}_{\langle2m\rangle}(\tau) =\sum_{j\bmod 2m}\vartheta_{m,j}(\tau)e_j, \qquad \vartheta_{m,j}(\tau) =\sum_{r\equiv j\pmod{2m}}q^{r^2/(4m)}.
\]
Choose a multiple $B$ of the period of $b$ such that $2tB\in\Z$ and $m_g=tB^2\in\Z$, and set $K_g=\langle2m_g\rangle$. Grouping the terms of \eqref{equation_theta} by their residue classes modulo $B$, we obtain
\[
g(\tau)=\sum_{a\bmod B}b(a)\vartheta_{m_g,2tBa}(\tau) =\lambda_g\bigl(\boldsymbol{\vartheta}_{K_g}(\tau)\bigr),
\]
where $\lambda_g(e_{2tBa})=b(a)$ for $a\bmod B$ and $\lambda_g$ vanishes on the remaining basis vectors. Since $b$ is even, $\lambda_g(e_{-j})=\lambda_g(e_j)$ for all $j$.

By the theta transformation law (cf.~\cite[Theorem~4.1]{borcherds1998automorphic}), $\boldsymbol{\vartheta}_{K_g}$ has weight $1/2$ and type $\rho_{K_g}$. A linear functional $\varphi\colon\C[A_{K_g}]\to\C$ is called even if $\varphi(e_{-j})=\varphi(e_j)$ for every $j$. Since $\vartheta_{m_g,j}=\vartheta_{m_g,-j}$ and the components indexed by
distinct pairs $\{\pm j\}$ have disjoint Fourier supports, every such $\varphi$ is uniquely determined by the Fourier expansion of $\varphi(\boldsymbol{\vartheta}_{K_g})$. The transformation laws of $g$ and $\boldsymbol{\vartheta}_{K_g}$ imply
\[
\lambda_g\rho_{K_g}(\gamma)=\nu_g(\gamma)\lambda_g \qquad\bigl(\gamma\in\wt\Gamma_0(N)\bigr).
\]
Let $v_g$ be a nonzero scalar multiple of the Hermitian adjoint of $\lambda_g$ with respect to the standard Hermitian inner products, chosen over $K$ after enlarging $K$ if necessary. Then  on the same subgroup,
\[
\rho_{K_g}(\gamma)v_g=\nu_g(\gamma)v_g.
\]

Following \cite[Lemma~2.6]{borcherds1998automorphic}, we realize the coset basis of $\rho$ by tensoring $v_g$ with a vector $b_N$ in the Weil representation of $U(N)$. For $m\ge1$, take the hyperbolic plane $U(m)$ with isotropic basis $e,f$ and $(e,f)=m$. Its discriminant group is $(\Z/m\Z)^2$, with quadratic form $Q(A,B)=AB/m\bmod\Z$. In the basis $F_{A,u}:=\sum_{B\bmod m}\ee{-Bu/m}e_{A,B}$, the generators act by
\[
\rho_{U(m)}(T)F_{A,u}=F_{A,u-A},\qquad \rho_{U(m)}(S)F_{A,u}=F_{-u,A}.
\]
In particular, the action on $(A,u)^t$ is by $\gamma^{-t}$. For $m=N$, take
\[
b_N=\sum_{u\in\{\pm1\bmod N\}} F_{0,u},
\]
counting each residue once. For $\gamma=\left(\begin{smallmatrix}a&b\\c&d\end{smallmatrix}\right)$ the image of $(0,1)^t$ is $(-c,a)^t$, so $\gamma$ stabilizes $b_N$ exactly when $\gamma\in G_N$. Distinct translates of $b_N$ have disjoint supports in this basis. The translates of $v_g\otimes b_N$ by coset representatives are therefore linearly independent and give the embedding
\begin{equation}\label{equation_source_weil}
\rho\hookrightarrow\rho_{L_g}, \quad \text{ by }\quad \beta\longmapsto v_g\otimes b_N,
\end{equation}
where $L_g:=K_g\oplus U(N)$

For $s\in\mathcal S$, write $s=a_s/b_s$ in lowest terms and set $K_s=\langle2a_sb_s\rangle$. If $k_s$ generates $K_s$, then $k_s/b_s$ has norm $s$ and represents the class $r_s=2a_s\bmod 2a_sb_s$. Set
\[
M=\operatorname{lcm}\bigl(\{8,N,4m_g\}\cup
   \{4a_sb_s:s\in\mathcal S\}\bigr).
\]
Then each quadratic character $\leg{m_ga_sb_s}{\,\cdot\,}$ has
conductor dividing $M$. For each $s\in\mathcal S$, the orthogonal direct sum
\[
L_s:=K_s\oplus U(M)=\langle 2a_sb_s\rangle\oplus U(M)
\]
has signature $(2,1)$. We shall construct the Borcherds products on the modular curve associated with the discriminant kernel of $L_s$. Since the levels of $L_g$ and $L_s$ divide $M$, both Weil representations factor through
\[
G=\operatorname{Mp}_2(\Z)/s_\theta(\Gamma(M)),
\]
where $s_\theta$ is the theta splitting on $\Gamma(4)$ \cite[\S2, (2.8)]{bruinier2010weil}. Let $U\subset G$ be the inverse image of the stabilizer of $(0,1)^t$ for the inverse-transpose action modulo $M$, and define $w_s=e_{r_s}\otimes F_{0,1}$. The image of $U$ modulo $M$ consists of the powers of $T$. Since $Q(r_s)\equiv s\pmod{\Z}$ and $T$ fixes $F_{0,1}$, we have $\rho_{L_s}(T)w_s=\ee{s}w_s$.

\begin{lemma}\label{lemma_j}
Let $v$ be in the representation space of $\rho$ and take $\alpha_s$ from \eqref{equation_source_pp}. Define
\[
J_{\alpha_s}(v):=\sum_{\gamma\in G/U}\alpha_s\bigl(\rho(\gamma^{-1})v\bigr)\rho_{L_s}(\gamma)w_s.
\]
This sum is independent of the coset representatives and defines an equivariant map to the Weil representation of $L_s$. We recover $\alpha_s(v)$ from its image by
\[
\frac1M\sum_{B\bmod M}\ee{B/M}\bigl(J_{\alpha_s}(v)\bigr)_{(r_s,0,B)}=\alpha_s(v).
\]
Moreover, the $(J,0,B)$-component of $J_{\alpha_s}(v)$ vanishes unless $J\in2a_s\Z$.
\end{lemma}
\begin{proof}
Write $\chi_s$ for the character by which $U$ acts on $w_s$. By \eqref{equation_source_pp}, $\alpha_s\circ\rho(T)=\ee{s}\alpha_s$. And the kernel of $G\to\mathrm{SL}_2(\Z/M\Z)$ is generated by the image of $(I,-1)$, which acts as $-1$ in both $\rho$ and $\rho_{L_s}$. Thus
\[
\rho_{L_s}(h)w_s=\chi_s(h)w_s,\qquad\alpha_s\circ\rho(h)=\chi_s(h)\alpha_s\qquad(h\in U).
\]
The sum defining $J_{\alpha_s}$ is the composite of the Frobenius reciprocity maps attached to $\alpha_s$ and $w_s$.  Replacing $\gamma$ by $\gamma h$ leaves a summand unchanged, since the two character factors cancel. Left translation reindexes the cosets and proves equivariance.

In the hyperbolic factor, $\rho_{L_s}(\gamma)w_s$ has basis vector $F_{A,u}$ with $(A,u)^t=\gamma^{-t}(0,1)^t$ modulo $M$. Taking the $(r_s,0,B)$-components, we retain only terms with $A=0$. For each such term, we multiply by $\ee{B/M}$ and average over $B$ to obtain the factor
\[
\frac{1}{M}\sum_{B\bmod M}\ee{(1-u)B/M}
=\begin{cases}
1, & u\equiv 1\pmod M,\\
0, & \text{otherwise}.
\end{cases}
\]
Thus we need only consider $(A,u)^t=(0,1)^t$ modulo $M$, which corresponds to the identity coset $U$. Taking $\gamma=1$ as its representative, we recover $\alpha_s(v)$.

More generally, $A=0$ means that $\gamma$ is upper triangular modulo $M$. Its unipotent part acts diagonally on $e_{r_s}$, and the diagonal part takes $e_{r_s}$ to a scalar multiple of $e_{d r_s}$ for a unit $d$ modulo $M$ \cite[Lemma~4.6]{mcgraw2003rationality}. Thus every index $J$ that occurs in the rank-one factor is divisible by $2a_s$.
\end{proof}

For $s\in\mathcal S$ and admissible $\lambda$, define $h_{s,\lambda}:=J_{\alpha_s}(\HH_\lambda)$. By Lemma~\ref{lemma_j}, this is a weakly holomorphic modular form of weight $1/2$ and type $\rho_{L_s}$. By \eqref{equation_beta}, its principal part is
\[
\PP h_{s,\lambda}=\sum_r\lambda_r q^{-r}J_{\alpha_s}(\beta).
\]
The vector $J_{\alpha_s}(\beta)$ is independent of $\lambda$. The central element $(-I,i)$ acts by $-i$ on $\beta$ and takes $e_\mu$ to $-i e_{-\mu}$ in $\rho_{L_s}$, so $J_{\alpha_s}(\beta)$ has equal components at $\mu$ and $-\mu$.

We recall Borcherds' product theorem in signature $(2,1)$.

\begin{theorem}[Borcherds {\cite[Theorem~13.3]{borcherds1998automorphic}}]\label{theorem_borcherds_product}
Let $L$ be an even lattice of signature $(2,1)$ and let $h=\sum_{\mu,n}a_{h,\mu}(n)q^n e_\mu$ be a weakly holomorphic form of weight $1/2$ and type $\rho_L$, where $a_{h,\mu}(n)$ is the $\mu$-component of $a_h(n)$. Suppose $a_{h,\mu}(n)\in\Z$ for every $\mu$ and every $n\le0$. Its lift $\Psi(w,h)$ is a meromorphic automorphic form of weight $a_{h,0}(0)/2$ with a unitary multiplier on the subgroup of $\mathrm O^+(L)$ acting trivially on $L'/L$. All its interior zeros and poles lie at CM points. On the chosen component of the domain, let $z_X$ be the point cut out by $X^\perp$ for a negative vector $X\in L\otimes\Q$. Then
\[
\ord_{z_X}\Psi(w,h)=\sum_{x\in L'\cap\mathbb R_{>0}X}a_{h,\,x\bmod L}(Q(x)).
\]
For $L=\langle2m\rangle\oplus U(M)$, let $k$ generate the first summand and let $e,f$ be an isotropic basis of the second with $(e,f)=M$. At the cusp defined by $f$, use the coordinate $w$ in which the period line is spanned by $e/M+wk-mw^2f$. For $\Im w$ sufficiently large,
\[
\Psi(w,h)=C\,\ee{\varrho w}\prod_{j\ge1}\prod_{B\bmod M}\bigl(1-\ee{jw+B/M}\bigr)^{a_{h,(j,0,B)}(j^2/(4m))},
\]
where the first index in $(j,0,B)$ is read modulo $2m$, $C\ne0$, and $\varrho$ is the Weyl exponent.
\end{theorem}
When the Fourier coefficients of $h$ at nonpositive indices are integers, we may form the Borcherds product $\Psi(w,h)$ and take its logarithmic differential $d\log\Psi(w,h)$. Since the forms $h_{s,\lambda}$ need not satisfy this integrality condition, we extend the definition of the logarithmic differential by linearity as follows.

For a weakly holomorphic form $h$ of weight $1/2$ and type $\rho_{L_s}$, choose $b\ge0$ so that $\Delta^b h$ is holomorphic. By \cite[Theorem~5.6]{mcgraw2003rationality}, the space of holomorphic forms of weight $1/2+12b$ and type $\rho_{L_s}$ has a basis $G_1,\ldots,G_t$ with integral Fourier coefficients. As in the proof of \cite[Lemma~1.5.19]{ehlen2013cm}, the forms $h_i=G_i/\Delta^b$ also have integral Fourier coefficients, since $q^b\Delta^{-b}\in\Z[[q]]$. Writing $h=\sum_i c_i h_i$, we set
\[
d\log\Psi(w,h):=\sum_i c_i\,d\log\Psi(w,h_i).
\]
When $h$ has coefficients in $K$, comparison of Fourier coefficients shows that $c_i\in K$. By additivity of $d\log\Psi$, this definition is independent of the chosen basis and of $b$.

\begin{definition}\label{definition_differential}
Take a sufficiently divisible full level $N_0\ge3$ so that for every $s\in\mathcal S$ and $0\le h<M$, the substitution
\[
w=\frac{\tau+h/M}{2a_s}
\]
induces a map from $X(N_0)$ to the compactified modular curve for the discriminant kernel of $L_s$. For a meromorphic differential $\omega=G(\tau)\,dq/q$ on $\mathbb H$,
define
\begin{equation}\label{equation_p1}
\Pi\omega:=\frac1M\sum_{h=0}^{M-1}\ee{-h/M}G(\tau+h/M)\,\frac{dq}{q}.
\end{equation}
For $F\in V$ and an admissible $\lambda$ with chosen lift $H_\lambda$, define the differential on $X(N_0)$ by
\[
\Omega_{F,\lambda}:=\sum_{s\in\mathcal S}\Pi\!\left(d\log\Psi\!\left(\frac{\tau}{2a_s},h_{s,\lambda}\right)\right).
\]
\end{definition}

For each lattice above, take $x$ in a basis of its dual. In a basis of the lattice, the coordinates of $\gamma x-x$ under the corresponding action are polynomials over $\Q$ in the entries of $\gamma$ and vanish at $I$. We take $N_0$ divisible by the denominators of their coefficients.

\begin{proposition}\label{proposition_borcherds_differential}
The differential $\Omega_{F,\lambda}$ is meromorphic on $X(N_0)$ with at most simple poles. All its interior poles are CM points, and its interior residues depend only on $F$ and $\lambda$.
\end{proposition}
\begin{proof}
Fix $s\in\mathcal S$. By linearity, it suffices to consider the case in which $h_{s,\lambda}$ has integral Fourier coefficients.  Write $a_h=\left(\begin{smallmatrix}1&h/M\\0&2a_s\end{smallmatrix}\right)$. If $(c,d)$ is the lower row of $\gamma\in\Gamma(N_0)$, the factor for $a_h\gamma a_h^{-1}$ at $a_h\tau$ is $c\tau+d$ for every $h$. Writing $k$ for the weight of the Borcherds product, we obtain the
same term $k\,d\log(c\tau+d)$ for every $h$, while the constant multiplier contributes nothing. Since $\sum_{h\bmod M}\ee{-h/M}=0$, this term cancels in \eqref{equation_p1}.

To study the poles at the cusps, we may divide each translated product by the product for $h=0$ before taking logarithmic derivatives. At each cusp the quotient has the form $q_c^\alpha u(q_c)$, with $u$ holomorphic and $u(0)\ne0$, so its logarithmic differential has at most a simple pole there.

By Theorem~\ref{theorem_borcherds_product}, the interior zeros and poles of the products occur only at CM points. At each such point, the logarithmic differential has a simple pole with residue equal to the order of the product. These orders depend only on the Fourier coefficients $\lambda_r J_{\alpha_s}(\beta)$ of $h_{s,\lambda}$ at negative indices $-r$. Thus the interior residues of $\Omega_{F,\lambda}$ are independent of the choice of lift.
\end{proof}

Enlarge $K$ to define the chosen component of $X(N_0)$, its cusp at infinity and the Fourier parameter there. For $F\in\Lambda$, the coordinates of $\alpha_s$ in \eqref{equation_source_pp} belong to $R$. Thus $J_{\alpha_s}$ has entries in $R$, and \eqref{equation_p1} preserves integrality for expansions in integral powers of $q$.

\subsubsection{Fourier coefficients}

Write $L=\langle2m\rangle\oplus U(d')$ for either $L_g$ or $L_s$, and let $A_n^L=nT_{1/2}^L(n^2)$ be the normalized Hecke operator for $n\ge1$ with $(n,M)=1$. For a weakly holomorphic form $u$ of weight $1/2$ and type $\rho_L$ and a prime $p\nmid M$, 
\begin{equation}\label{equation_weil_prime}
a_{A_p^L u,\mu}(x)=p\,a_{u,p\mu}(p^2x)+\leg{mx}{p}a_{u,\mu}(x)+a_{u,p^{-1}\mu}(x/p^2).
\end{equation}
This is the specialization of \cite[Theorem~4.10]{bruinier2010weil} to $L$. The finite double-coset calculation applies to negative Fourier indices as well. Omitting the superscript when the representation is clear, we use $A_1=1$ and define
\begin{equation}\label{equation_hecke_recurrence}
A_{p^e}=A_pA_{p^{e-1}}-pA_{p^{e-2}}\qquad(e\ge2),
\end{equation}
extending multiplicatively at coprime indices. For Hecke equivariance of the generalized Borcherds lift on $X_0(N)$, see \cite{jeon2023hecke}.

\begin{lemma}\label{lemma_square_chain}
Let $h$ be weakly holomorphic of weight $1/2$ and type $\rho_{L_s}$. For $\mu=(r_s,0,B)$ and $(n,M)=1$, we have
\begin{equation}\label{equation_square_chain}
a_{A_n^{L_s}h,\mu}(s)=\sum_{m\mid n}m\,a_{h,m\mu}(sm^2).
\end{equation}
The operator $A_n^{L_g}$ preserves the copy of $\rho$ in \eqref{equation_source_weil}. Denote its restriction by $A_n^\rho=nT_{1/2}^\rho(n^2)$. If $n\equiv1\pmod M$, then
\begin{equation}\label{equation_intertwine}
T_{1/2}^{L_s}(n^2)J_{\alpha_s}=J_{\alpha_s}T_{1/2}^{\rho}(n^2).
\end{equation}
For every $\mathfrak l\mid\ell$ with $\ell\notin\Sigma$, the operator $A_n^\rho$ preserves $\mathfrak l$-integral Fourier expansions in the coset basis, even when $\ell\mid n$.
\end{lemma}
\begin{proof}
Fix $p\mid n$ and write $c_j=a_{h,p^j\mu}(p^{2j}s)$. The Fourier indices of $h$ lie in $M^{-1}\Z$. Since $p\nmid M$ and $s=a_s/b_s$ is a $p$-adic unit, $s/p^2\notin M^{-1}\Z$, so
$a_{h,p^{-1}\mu}(s/p^2)=0$. Also, $\leg{a_s b_s s}{p}=\leg{a_s^2}{p}=1$. Passing from $h$ to $A_p h$ therefore changes $c_0$ to $c_0+pc_1$ and $c_j$ to
$c_{j-1}+pc_{j+1}$ for $j\ge1$. This is \eqref{equation_square_chain} for $n=p$. For $n=1$ the identity is immediate.

Applying \eqref{equation_hecke_recurrence} and the induction hypothesis at $p^e$ and $p^{e-1}$, we obtain
\[
\begin{aligned}
a_{A_{p^{e+1}}h,\mu}(s)
&=c_0+pc_1+\sum_{j=1}^e p^j(c_{j-1}+pc_{j+1})-p\sum_{j=0}^{e-1}p^jc_j \\
&=\sum_{j=0}^{e+1}p^jc_j .
\end{aligned}
\]
This proves the prime-power case. The same calculation applies at $(m\mu,m^2s)$ whenever $p\nmid m$, so \eqref{equation_square_chain} follows by multiplicativity for every $n$ coprime to $M$.

For the second identity, fix $p\nmid M$ and write $D_{p,L}e_\mu=e_{p\mu}$. Choose $b$ with $bp\equiv1\pmod M$ and set $R_p=ST^pS^{-1}T^bST^p$ as in \cite[(2.9)]{bruinier2010weil}. By McGraw's diagonal action formula \cite[Lemma~4.6]{mcgraw2003rationality},
\[
\rho_L(R_p)=\frac{\sum_{\nu\in A_L}\ee{pQ(\nu)}}{\sum_{\nu\in A_L}\ee{Q(\nu)}}D_{p,L}
=\frac{1+i^p}{1+i}\leg{m}{p}D_{p,L}.
\]
For the last equality, we cancel the common factor $d'$ from $U(d')$ and apply the classical quadratic Gauss sum formula modulo $4m$ to the rank-one factor.

Since $D_{p,L_g}$ is a scalar multiple of $\rho_{L_g}(R_p)$, it preserves the copy of $\rho$ in \eqref{equation_source_weil}, so \eqref{equation_weil_prime} restricts to $\rho$. Applying the equivariance of $J_{\alpha_s}$ to $R_p$ and cancelling the common factor $(1+i^p)/(1+i)$, we obtain
\[
D_{p,L_s}J_{\alpha_s}=\varepsilon_s(p)J_{\alpha_s}D_{p,L_g},\qquad \varepsilon_s(p)=\leg{m_ga_sb_s}{p}.
\]
The same identity holds for the inverse permutations because $\varepsilon_s(p)^2=1$. In \eqref{equation_weil_prime}, the terms at $p^2x$ and $x/p^2$ involve $D_{p,L}^{-1}$ and $D_{p,L}$, respectively. The middle term acquires the same sign, since $\leg{a_sb_sx}{p}=\varepsilon_s(p)\leg{m_gx}{p}$. Thus
\[
A_p^{L_s}J_{\alpha_s}=\varepsilon_s(p)J_{\alpha_s}A_p^\rho.
\]
By \eqref{equation_hecke_recurrence}, the factor for $A_{p^e}$ is $\varepsilon_s(p)^e$. By multiplicativity the factor for $A_n$ is $\leg{m_ga_sb_s}{n}$, which is $1$ for $n\equiv1\pmod M$ by the choice of $M$. This proves \eqref{equation_intertwine}.

In the coset and discriminant bases, the matrices of the embedding \eqref{equation_source_weil} and of a $K$-linear left inverse have entries in $R$. The three scalar factors in \eqref{equation_weil_prime} are $p$, $\leg{m_gx}{p}$ and $1$, all integral even at $p$. Thus $A_p^{L_g}$ preserves integrality in the discriminant basis and its restriction does so in the coset basis. The recurrence \eqref{equation_hecke_recurrence} uses only the additional factor $-p$. By multiplicativity, $A_n^\rho$ preserves integrality also at primes dividing $n$.
\end{proof}

At the chosen cusp, let $a_{\Omega_{F,\lambda}}(n)$ denote the coefficient of $q^n$ in $\Omega_{F,\lambda}/(dq/q)$.

\begin{proposition}\label{proposition_coefficient_realization}
Let $F\in V$ and let $\lambda$ be admissible. At infinity the Fourier expansion of $\Omega_{F,\lambda}/(dq/q)$ is supported on positive integers $n\equiv1\pmod M$. For these $n$,
\begin{equation}\label{equation_omegaq}
a_{\Omega_{F,\lambda}}(n)=-M\mathcal P_-(\FF,nT_{1/2}^{\rho}(n^2)\HH_\lambda).
\end{equation}
Let $\mathfrak l\mid\ell$ with $\ell\notin\Sigma$. If $F\in\Lambda\otimes_R\mathcal O_{K,\mathfrak l}$ and $H_\lambda$ is $\mathfrak l$-integral, then so is $a_{\Omega_{F,\lambda}}(n)$, including when $\ell\mid n$.
\end{proposition}
\begin{proof}
Fix $s=a/b$ in lowest terms and write $\omega_s=d\log\Psi(\tau/(2a),h_{s,\lambda})$.
For a form $h$ with integral Fourier coefficients, logarithmic differentiation of the product in Theorem~\ref{theorem_borcherds_product} expresses each coefficient of a positive power of $q^{1/(2a)}$ as a linear combination of the Fourier coefficients of $h$. By the linear extension of $d\log\Psi$, the same formula holds for $h_{s,\lambda}$. By Lemma~\ref{lemma_j}, only the factors indexed by $j=2am$ with $m\ge1$ contribute to $\omega_s$. By
\[
d\log(1-\ee{B/M}q^m)=-m\sum_{k\ge1}\ee{Bk/M}q^{mk}\,\frac{dq}{q},
\]
the coefficient of $\omega_s/(dq/q)$ at $n\ge1$ is
\begin{equation}\label{equation_product}
a_{\omega_s}(n)=-\sum_{mk=n}m\sum_{B\bmod M}
a_{h_{s,\lambda},(mr_s,0,B)}(sm^2)\ee{Bk/M}.
\end{equation}
The expansion has integral exponents, so $\Pi$ retains exactly the terms with $n\equiv1\pmod M$ and kills the constant contribution from the Weyl factor.

Suppose $n\equiv1\pmod M$ and let $\mu_B=(r_s,0,B)$. For each factorization $n=mk$, multiplication by $m$ permutes the residue classes modulo $M$. Replacing $B$ by $mB$ in \eqref{equation_product} changes the phase to $\ee{mkB/M}=\ee{B/M}$ and the component to $m\mu_B$. Hence
\[
\begin{aligned}
a_{\omega_s}(n)&=-\sum_{B\bmod M}\ee{B/M}\sum_{m\mid n}m\,a_{h_{s,\lambda},\,m\mu_B}(sm^2)\\
&=-\sum_{B\bmod M}\ee{B/M}\bigl(a_{A_n^{L_s}h_{s,\lambda}}(s)\bigr)_{\mu_B}\\
&=-\sum_{B\bmod M}\ee{B/M}\bigl(J_{\alpha_s}(a_{A_n^\rho\HH_\lambda}(s))\bigr)_{\mu_B}\\
&=-M\alpha_s\bigl(a_{A_n^\rho\HH_\lambda}(s)\bigr).
\end{aligned}
\]
Here the second equality follows from \eqref{equation_square_chain} for each $B$. In the third we used $h_{s,\lambda}=J_{\alpha_s}(\HH_\lambda)$ and \eqref{equation_intertwine}, and in the last we used the recovery formula in Lemma~\ref{lemma_j}. Summing over $s$ and using $\alpha_s=a_{\FF}(-s)$ proves \eqref{equation_omegaq}. For integral $F$ and $H_\lambda$, the pairing is integral by Lemma~\ref{lemma_square_chain}, also when $\ell\mid n$.
\end{proof}

\subsubsection{CM residues and cusp poles}

Fix $s=a/b\in\mathcal S$ in lowest terms. The term $\lambda_r q^{-r}\beta$ in \eqref{equation_beta} contributes to the Borcherds divisor at vectors $X_s\in L_s'$ with $Q(X_s)=-r$ \cite[\S4]{borcherds1999gross}. With the basis of Theorem~\ref{theorem_borcherds_product}, write
\[
X_s=\frac{A}{M}e+\frac{B}{M}f+\frac{J}{2ab}k_s,\qquad A,B,J\in\Z.
\]
Its class in $L_s'/L_s$ is $(J\bmod 2ab,A\bmod M,B\bmod M)$, and its pairing with the period vector $e/M+wk_s-abw^2f$ is $-abAw^2+Jw+B/M$. If 
\[
Q(X_s)=AB/M+J^2/(4ab)=-r<0,
\]
then $AB<0$ and we may choose the sign with $A>0$. In the coordinate $\tau=2aw$, the root in the upper half-plane is $(J+\sqrt{-4abr})/(bA)$, where the square root has positive imaginary part.

Choose one positive representative $t_j$ of each rational square class in $\mathcal S$ and write $s=t_ju_s^2$ with $u_s\in\Q_{>0}$. In the coordinates $X=(A',B',\zeta)=(A/u_s,u_sB,J/(bu_s))$ we have
\begin{equation}\label{equation_output_coordinate}
 Q_j(X)=\frac{A'B'}M+\frac{\zeta^2}{4t_j}=Q(X_s),\qquad
 \tau_X=\frac{\zeta+\sqrt{-4t_jr}}{A'}.
\end{equation}
Now define
\[
P_X(z)=\frac{B'}{M}+\frac{\zeta}{2t_j}z-\frac{A'}{4t_j}z^2.
\]
For $Q_j(X)<0$ and $A'>0$, the root of $P_X$ in $\mathbb H$ is the CM point in \eqref{equation_output_coordinate}.

For $s=t_j u_s^2$ we have
\[
u_s^{-1}P_X(2a_sw)
=-a_sb_s(u_sA')w^2+(b_su_s\zeta)w+\frac{B'}{Mu_s}.
\]
In the $h$th pullback of \eqref{equation_p1}, $2a_sw-h/M=\tau$. Let $\iota_{s,h}X$ denote the vector of $L_s\otimes\Q$ whose pairing with the period vector is $u_s^{-1}P_X(2a_sw-h/M)$. The substitution is invertible over $\Q$, and the polynomial has discriminant $4a_sb_sQ_j(X)$. Thus $\iota_{s,h}$ is a rational isometry onto $L_s\otimes\Q$. In the $j$th quadratic space take the common lattice
\[
L_{*,j}=\bigcap_{\substack{s\in\mathcal S,\ s=t_j u_s^2\\0\le h<M}}\iota_{s,h}^{-1}L_s.
\]
In particular, if $\iota_{s,h}X\in L_s'$, then $X\in L_{*,j}'$.

\begin{definition}\label{definition_residue_map}
For $\mu\in L_{*,j}'/L_{*,j}$, choose a representative $X\in\mu$ and define
\[
\phi_{j,F}(\mu)=\frac1M\sum_{h=0}^{M-1}\ee{-h/M}
   \sum_{\substack{s\in\mathcal S,\ s=t_j u_s^2\\ \iota_{s,h}X\in L_s'}}
   \bigl(J_{\alpha_s}(\beta)\bigr)_{\iota_{s,h}X\bmod L_s}.
\]
Adding an element of $L_{*,j}$ to $X$ preserves both the condition $\iota_{s,h}X\in L_s'$ and the class of $\iota_{s,h}X$ modulo $L_s$. Since $J_{\alpha_s}(\beta)$ depends linearly on $F$, these functions define the \emph{residue map}
\[
\Phi\colon V_K\longrightarrow
\bigoplus_j\operatorname{Map}(L_{*,j}'/L_{*,j},K),
\qquad F\longmapsto(\phi_{j,F})_j .
\]
We also write $\Phi$ for the $\C$-linear extension to $V$.
If $\mathcal S$ is empty, we take $\Phi=0$ and $\Omega_{F,\lambda}=0$.
\end{definition}

Each $\phi_{j,F}$ is even since $J_{\alpha_s}(\beta)$ is even. We shall also use the support condition
\[
\phi_{j,F}(X)=0 \qquad\text{unless}\qquad Q_j(X)\equiv\rho_\infty\pmod{\Z}.
\]
Indeed, $\rho(T)\beta=\ee{\rho_\infty}\beta$ and $\rho_{L_s}(T)e_\nu=\ee{Q(\nu)}e_\nu$. Every nonzero component of $J_{\alpha_s}(\beta)$ therefore has norm $\rho_\infty\bmod\Z$, and $\iota_{s,h}$ preserves the norm.

On the common curve $X(N_0)$ of Definition~\ref{definition_differential}, we say that $\{\pm X\}$ lies above $P$ if $X\in L_{*,j}'$ has negative norm and the upper half-plane root of $P_X$ maps to $P$. We count such pairs modulo $\Gamma(N_0)$.

\begin{lemma}\label{lemma_phi_cm}
Let $F\in V$ and let $\lambda$ be admissible.
\begin{enumerate}[label=\textup{(\roman*)}]
\item At an interior point $P$ of $X(N_0)$ we have
\begin{equation}\label{equation_actual_packet_res}
\Res_P\Omega_{F,\lambda}=\sum_r\lambda_r\sum_{\substack{j,\,\{\pm X\}\text{ above }P\\ Q_j(X)=-r}}\phi_{j,F}(X\bmod L_{*,j}).
\end{equation}
For fixed $P$ and $r$ there is at most one pair $(j,\{\pm X\})$ in the inner sum.
\item For each $j$ and each coset $\mu$ in the support of $\phi_{j,F}$, there is an arithmetic progression $r_0+b\Z$, with $r_0\in\mathcal R$ and $b\in\Z_{>0}$, such that every positive $r$ in this progression is of the form $-Q_j(X)$ for some $X\in\mu$. The progression can be chosen independently of $F$.
\end{enumerate}
\end{lemma}

\begin{proof}
Fix a lift $\tau\in\mathbb H$ of $P$ and suppose that $P_X(\tau)=0$ and $Q_j(X)=-r$. The vector in the $(s,h)$ pullback is $\iota_{s,h}X$. If it belongs to $L_s'$, its contribution is $\lambda_r$ times the component of $J_{\alpha_s}(\beta)$ at $\iota_{s,h}X\bmod L_s$. Conversely, every vector occurring in the divisor of this pullback comes from an $X\in L_{*,j}'$. The change of coordinate $w=(\tau+h/M)/(2a_s)$ preserves orders in $\mathbb H$, and $\Gamma(N_0)$ acts freely there. Since $J_{\alpha_s}(\beta)$ is even and Theorem~\ref{theorem_borcherds_product} counts one ray of each negative line, summing with the projection weights proves \eqref{equation_actual_packet_res}.

For this lift $\tau$ and fixed $r$, \eqref{equation_output_coordinate} implies $\Q(\tau)=\Q(\sqrt{-t_jr})$. The field determines the square class of $t_j$, hence $j$. With $A'>0$ the same formula reads $A'\Im\tau=\sqrt{4t_jr}$ and $\zeta=A'\Re\tau$. This fixes $A'$ and $\zeta$, and the norm equation $Q_j(X)=-r$ fixes $B'$. Thus there is at most one pair $\{\pm X\}$ up to $\Gamma(N_0)$.

For \textup{(ii)}, let $\mu$ be in the support of $\phi_{j,F}$. The full lattice $L_{*,j}$ contains a nonzero vector on each of the $A'$- and $B'$-axes. By translating along the first axis, choose $X_0=(A_0,B_0,\zeta_0)\in\mu$ with $A_0>0$. On the second axis choose $v_B=(0,B_1,0)\in L_{*,j}$ with $B_1<0$. Then
\begin{equation}\label{equation_affine_ray}
r(k)=-Q_j(X_0+kv_B)=-Q_j(X_0)+bk,\qquad b=-A_0B_1/M,\qquad k\in\Z.
\end{equation}
The step $b=-(X_0,v_B)$ is a positive integer since $X_0\in L_{*,j}'$ and $v_B\in L_{*,j}$. All $r(k)$ lie in $\Z-\rho_\infty$ by the support condition. Taking any positive term as $r_0$ proves the claim. The choices of $X_0$ and $v_B$ depend only on $j$ and $\mu$.
\end{proof}

\begin{theorem}\label{theorem_cusp_pole_detection}
For $F\in V$, the residue map $\Phi(F)$ in Definition~\ref{definition_residue_map} is zero if and only if $F$ is holomorphic at every cusp. In particular, $F$ is a cusp form if and only if $\Phi(F)=0$ and $a_{F_c}(0)=0$ at every cusp $c$.
\end{theorem}
\begin{proof}
If $F$ is holomorphic at every cusp, then every $\alpha_s$ vanishes and hence $\Phi(F)=0$. Conversely, suppose $\Phi(F)=0$. For $v\in\rho$ let $\phi_{j,F}^{\,v}$ be the function of Definition~\ref{definition_residue_map} with $J_{\alpha_s}(v)$ in place of $J_{\alpha_s}(\beta)$. For each $(s,h)$ set $D=\iota_{s,h}^{-1}L_s$ and identify $L_s'/L_s$ with $D'/D$. The corresponding summand takes the coefficient of $J_{\alpha_s}(v)$ at $X\bmod D$ for $X\in D'$ and zero otherwise, with weight $M^{-1}\ee{-h/M}$. The map on coefficient functions is the equivariant pullback for the isotropic subgroup $D/L_{*,j}$ \cite[Proposition~3.1]{bruinier2014converse}. Since each $J_{\alpha_s}$ is equivariant, so is $v\mapsto\phi_{j,F}^{\,v}$. Since the translates of $\beta$ span $\rho$, the vanishing of $\phi_{j,F}^{\,\beta}$ implies $\phi_{j,F}^{\,v}=0$ for every $v$.

Suppose $F$ has a cusp pole. Let $s_0$ be the least index with $\alpha_{s_0}\ne0$ and write $s_0=t_j u_{s_0}^2$. Consider the vector $X_0=(0,0,2t_j u_{s_0})$ of positive norm $s_0$. We have $P_{X_0}(z)=u_{s_0}z$, so the polynomial for $\iota_{s,h}X_0$ is
\[
u_s^{-1}P_{X_0}(2a_sw-h/M)=\frac{u_{s_0}}{u_s}(2a_sw-h/M).
\]
For $s=s_0$, we find that $\iota_{s_0,h}X_0$ belongs to $L_{s_0}'$ and represents the class $(r_{s_0},0,-h)$ modulo $L_{s_0}$. Hence $X_0\in L_{*,j}'$. For $s<s_0$, we have $\alpha_s=0$ by the choice of $s_0$. Now take $s>s_0$ in the same square class. Comparing coefficients in the preceding identity, we find $A=0$ and $J=2a_su_{s_0}/u_s$. Since $0<u_{s_0}/u_s<1$, we have $0<J<2a_s$. By Lemma~\ref{lemma_j}, a nonzero contribution with $A=0$ requires $J\in 2a_s\Z$, so only the terms with $s=s_0$ can contribute. At $s=s_0$, by the recovery formula in Lemma \ref{lemma_j}, we obtain
\[
0=\phi_{j,F}^{\,v}(X_0\bmod L_{*,j})=\frac1M\sum_{h\bmod M}\ee{-h/M}
\bigl(J_{\alpha_{s_0}}(v)\bigr)_{(r_{s_0},0,-h)}=\alpha_{s_0}(v)
\]
for every $v$, contrary to the choice of $s_0$. 
\end{proof}

\begin{corollary}\label{corollary_residue_principal_parts}
If $\ell\notin\Sigma$ and $\mathfrak l\mid\ell$, then for every $F\in\Lambda\otimes_R\mathcal O_{K,\mathfrak l}$,
\[
\Phi(F)\equiv0\pmod{\mathfrak l}
\]
if and only if  $\PP(F_c)\equiv0\pmod{\mathfrak l}$ at every cusp $c$.
\end{corollary}
\begin{proof}
On $V_K$, the entries of $\Phi(F)$ and the coefficients of the cusp principal parts have the same common kernel by Theorem~\ref{theorem_cusp_pole_detection}. The two families of coordinate functionals therefore span the same subspace of $V_K^*$. Express each family in terms of the other over $K$. The coefficients of these relations and the values of the functionals on the generators of $\Lambda$ are computable and belong to $R$ by our choice of $\Sigma$. The relations therefore hold modulo $\mathfrak l$.
\end{proof}

\subsection{Reduction of CM residues}\label{subsection_effective}

Let $F\in\Lambda\otimes_R\mathcal O_{K,\mathfrak l}$, and suppose that its reduction has the same sign $\delta\in\{\pm1\}$ at every cusp in the sense of Definition~\ref{definition_sign}. In this subsection, we prove that, for all sufficiently large $\ell$, such an $F$ is congruent modulo $\mathfrak l$ to a cusp form in $\Lambda\cap W$. Since $\leg{0}{\ell}=0$, the constant term of $F$ vanishes modulo $\mathfrak l$ at every cusp. By Corollary~\ref{corollary_residue_principal_parts}, it suffices to show that $\Phi(F)\equiv0\pmod{\mathfrak l}$.

Let $t$ be as in \eqref{equation_theta}, and write $d=\dim W$. For $\ell\notin\Sigma$ and $\mathfrak l\mid\ell$, write $\mathcal O=\mathcal O_{K,\mathfrak l}$.

\begin{lemma}\label{lemma_integral}
Let $Y/K$ be a geometrically connected compactified modular curve of
level prime to $\ell$. Assume that the cusp at infinity and its Fourier
parameter are defined over $K$. Let $\omega$ be a meromorphic
differential on $Y_{\C}$ with at most simple poles, all at cusps or
CM points. At infinity write
\[
\omega=G(\tau)\,\frac{dq}{q},\qquad
G(\tau)=\sum_{x\ge0}a_G(x)q^x.
\]
\begin{enumerate}[label=\textup{(\roman*)}]
\item If all $a_G(x)$ lie in $K$, then $\omega$ is defined over $K$.
\item If all $a_G(x)$ lie in $\mathcal O$, then $\omega$ is regular
at the generic point of the special fibre and has a meromorphic
reduction $\bar\omega$ on that fibre.
\item If all $a_G(x)$ lie in $\mathfrak l\mathcal O$, then $\bar\omega=0$.
\end{enumerate}
\end{lemma}

\begin{proof}
Since $\omega$ has at most simple poles at the cusps, $G$ is
holomorphic there. Since the $j$-invariants of its interior poles are algebraic integers, we may choose a monic $P\in\Z[X]$ of degree $e$ vanishing at all of them. The modular form
\[
B=\Delta^e P(j)\in M_{12e}(\mathrm{SL}_2(\Z)),\qquad B=1+O(q)
\]
has integral Fourier coefficients, and $BG$ is holomorphic. By the $q$-expansion principle on a connected component of full level prime to $\ell$, $BG$ and hence $\omega$ are defined over $K$ when the coefficients of $G$ lie in $K$
\cite[Theorem~1.6.1 and Corollary~1.6.2]{katz1973p}. If these coefficients lie in $\mathcal O$, the same principle shows that $BG$ extends to a modular form over $\mathcal O$. Since $\bar B$ has constant term $1$, it is nonzero at the generic point of the special fibre. Thus the weight-two form $\overline{BG}/\bar B$ defines the meromorphic reduction of $\omega$. If the coefficients of $G$ lie in $\mathfrak l\mathcal O$, then $\overline{BG}=0$ by the $q$-expansion principle.
\end{proof}

Let $F\in\Lambda\otimes_R\mathcal O$ and let $\lambda$ be admissible over $\mathcal O$. Choose an integral lift by Lemma~\ref{lemma_duals}. By Proposition~\ref{proposition_coefficient_realization}, the Fourier coefficients of $\Omega_{F,\lambda}$ at infinity lie in $\mathcal O$. Since its interior poles are CM points, we may apply Lemma~\ref{lemma_integral}\textup{(i) and (ii)} with the same exceptional set $\Sigma$ for every $\lambda$.

The components of $\FF$ in the coset basis are the cusp expansions of $F$ and their translates. Consequently the reduction of $F$ has sign $\delta$ at every cusp precisely when
\begin{equation}\label{equation_strong_support}
a_{\FF}(x)\equiv0\pmod{\mathfrak l}
\qquad\text{whenever}\qquad \leg{-tx}{\ell}\ne\delta.
\end{equation}
\begin{proposition}\label{proposition_scalar_zero}
Suppose $F$ satisfies \eqref{equation_strong_support}. If an admissible integral $\lambda$ is supported on indices $r$ with
\begin{equation}\label{equation_forbidden}
\leg{-tr}{\ell}=-\delta ,
\end{equation}
then $\Omega_{F,\lambda}$ reduces to zero on the special fibre.
\end{proposition}
\begin{proof}
For $n\equiv1\pmod M$, combine the residue pairing \eqref{equation_residue_pairing} with \eqref{equation_omegaq}. The coefficient $a_{\Omega_{F,\lambda}}(n)$ is congruent modulo $\mathfrak l$ to
\[
M\sum_{x>0}\left\langle a_{\FF}(x),a_{nT^\rho_{1/2}(n^2)\HH_\lambda}(-x)\right\rangle .
\]
The constant pairing vanishes by \eqref{equation_strong_support} at $x=0$. At weight $1/2$, the formula \eqref{equation_weil_prime} for $pT^\rho_{1/2}(p^2)$ is integral even at $p=\ell$. The normalized prime-power recurrence \eqref{equation_hecke_recurrence} has last coefficient $-p$. Thus the displayed pairing is integral also when $\ell\mid n$.

The Hecke operators change nonzero indices by rational square factors. Thus a polar index $-x$ in the second factor has $x=ru^2$ for some $r$ in the support of $\lambda$ and $u\in\Q^\times$. The condition \eqref{equation_forbidden} makes $r$ an $\ell$-adic unit. Since $x$ has denominator prime to $\ell$, we have $v_\ell(u)\ge0$ and
\[
\leg{-tx}{\ell}=\leg{-tr}{\ell}\leg{u^2}{\ell}\in\{-\delta,0\}.
\]
The first factor in the pairing then vanishes modulo $\mathfrak l$ by \eqref{equation_strong_support}. It follows that $a_{\Omega_{F,\lambda}}(n)\equiv0\pmod{\mathfrak l}$ for every positive $n\equiv1\pmod M$. Hence $\bar\Omega_{F,\lambda}=0$ by Proposition~\ref{proposition_coefficient_realization} and 
Lemma~\ref{lemma_integral}\textup{(iii)}.
\end{proof}

\subsubsection{Choice of auxiliary indices}
Suppose that $F$ satisfies \eqref{equation_strong_support} and that $\phi_{j,F}(\mu)\not\equiv0\pmod{\mathfrak l}$ for some $\mu$. Then $\alpha_s\not\equiv0\pmod{\mathfrak l}$ for at least one contributing $s=t_ju_s^2$, since each contribution is $\mathcal O$-linear in $\alpha_s$. By \eqref{equation_strong_support} at $x=-s$, we have $\leg{ts}{\ell}=\delta$, while $\leg{-tr}{\ell}=-\delta$ for every $r$ satisfying \eqref{equation_forbidden}. For all sufficiently large $\ell$, the numbers $t,t_j,u_s$ are $\ell$-adic units, so
\begin{equation}\label{equation_inert_sign}
\leg{-t_jr}{\ell}=\leg{ts}{\ell}\leg{-tr}{\ell}=-1.
\end{equation}
In particular, $\ell$ is inert in each of the fields $\Q(\sqrt{-t_jr})$ for these $r$.

We need indices $r$ small compared with $\sqrt\ell$ in the progressions of Lemma~\ref{lemma_phi_cm}. For this we use Trevi\~no's bound for a character that is constant on an interval. Its explicit form also underlies the choice of discriminant in Section~\ref{subsection_spt_omega}.

\begin{theorem}[Trevi\~no {\cite[Theorem~1]{trevino2017corrigendum}}]\label{theorem_trevino}
Let $\chi$ be a nonprincipal character modulo an odd prime $\ell$, and let $a\ge0$ and $H\ge1$ be integers.
If $\chi$ is constant on the integers in $(a,a+H]$, then $H\le3.38\,\ell^{1/4}\log\ell$.
\end{theorem}

Fix $\mu$ in the support of $\phi_{j_0,F}$ and its progression $r_0+b\Z$ from \eqref{equation_affine_ray}. For any $d+1$ distinct positive indices $r_i$ in this progression, the functionals $G\mapsto a_G(r_i)$ on $W$ are linearly dependent, since $\dim W=d$. We choose the $r_i$ so that the fields $\Q(\sqrt{-t_jr_i})$ are pairwise distinct as $(i,j)$ varies. Then at a CM point represented by $X\in\mu$ of norm $-r_i$, only $\lambda_{r_i}\phi_{j_0,F}(\mu)$ contributes to \eqref{equation_actual_packet_res}.

\begin{lemma}\label{lemma_separate_parameters}
For either sign $\delta$ and every sufficiently large prime $\ell$, there are $d+1$ positive indices $r_i\in r_0+b\Z$ such that
\[
\leg{-tr_i}{\ell}=-\delta,\qquad r_i\ll\ell^{1/4}\log\ell.
\]
Distinct pairs $(i,j)$ give distinct fields $\Q(\sqrt{-t_jr_i})$. Fixing one progression for each $(j_0,\mu)$ makes the implied constant and the lower bound for $\ell$ effective, with the same choices valid for all $(j_0,\mu)$.
\end{lemma}

\begin{proof}
Choose distinct odd primes $q_1,\ldots,q_{d+1}$ at which $r_0$ is integral and $b,t,t_j$ are units for every $j$. For the $i$th index, restrict $r_0+b\Z$ by
\[
r\equiv q_i\pmod{q_i^2},\qquad
r\equiv1\pmod{q_h}\quad(h\ne i).
\]
These conditions define a nonempty subprogression by the Chinese remainder theorem. Write its positive terms as $a+cn$ for $n\ge0$, with fixed $a,c\in\Q_{>0}$, and let
\[
H=\lfloor3.38\,\ell^{1/4}\log\ell\rfloor+1.
\]
For all sufficiently large $\ell$, the terms with $0\le n<H$ are $\ell$-adic units. Choose an integer $u\ge1$ with $u\equiv a/c\pmod\ell$. Then
\[
\leg{-t(a+cn)}{\ell}=\leg{-tc}{\ell}\leg{u+n}{\ell}.
\]
If none of these $H$ terms has sign $-\delta$, the quadratic character is constant on the $H$ consecutive integers $u,\ldots,u+H-1$, contrary to Theorem~\ref{theorem_trevino}.  We can therefore take $r_i$ among these terms, with $r_i\le a+c(H-1)\ll\ell^{1/4}\log\ell$.

For a fixed $i$, the fields $\Q(\sqrt{-t_jr_i})$ are pairwise distinct
because the $t_j$ lie in distinct rational square classes. If $i\ne h$, the congruences at $q_i$ give $v_{q_i}(-t_jr_i)=1$ and $v_{q_i}(-t_{j'}r_h)=0$ for all $j,j'$, again distinguishing the fields. The bounds can be chosen uniformly over the finitely many
fixed progressions, one for each $(j_0,\mu)$.
\end{proof}

\subsubsection{Nonvanishing after specialization}

Two CM points may have the same supersingular reduction. To compare their residues, we first determine when their CM endomorphisms commute after reduction.

\begin{lemma}[Goren--Lauter {\cite[\S2.1, (2.1)]{goren2007class}}]\label{lemma_goren_lauter}
Let $x,y$ be noncommuting elements of a maximal order in the quaternion algebra over $\Q$ ramified at $\ell$ and $\infty$. In the inner product $\langle u,v\rangle=\operatorname{Trd}(u\bar v)$, the lattice $T=\Z\cdot1+\Z x+\Z y+\Z xy$ has rank four and satisfies
\[
 \ell\le\operatorname{covol}(T)\le4\Nm(x)\Nm(y).
\]
\end{lemma}

We now choose a full-level cover $X(m)\to X(N_0)$ on which, for each fixed type $(i,j)$, the action of a CM endomorphism on torsion determines the class of $X$ in $L_{*,j}'/L_{*,j}$ up to sign, and hence determines $\phi_{j,F}(X\bmod L_{*,j})$. By \eqref{equation_output_coordinate}, the CM point of a vector $X=(A,B,\zeta)$ of norm $-r_i$ in the $j$th quadratic space satisfies
\begin{equation}\label{equation_cm_polynomial}
                   A\tau^2-2\zeta\tau-4t_jB/M=0.
\end{equation}
Choose a fixed integer $h>0$ such that $hA$, $h\zeta$, and $4ht_jB/M$ are integral for every $X\in L_{*,j}'$ and every $j$. Take the representative with $A>0$. By \eqref{equation_cm_polynomial}, multiplication by
\[
\gamma_X=h(A\tau-\zeta)
\]
preserves $\Z\tau+\Z$. In the basis $(\tau,1)$ its matrix is
\[
G_X=h
\begin{pmatrix}
\zeta & A\\
4t_jB/M & -\zeta
\end{pmatrix}\in M_2(\Z)
\]
 Thus $\gamma_X$ is an endomorphism of the corresponding elliptic curve $E$, with trace zero and norm $4h^2t_jr_i$. For fixed $j$, we recover $A,B,\zeta$ as rational linear combinations of the entries of $G_X$. By clearing their denominators in a basis of $L_{*,j}$ for each $j$,
we can choose a multiple $m\ge3$ of $N_0$ such that $X'-X\in L_{*,j}$ for every $j$ and every pair $X,X'\in L_{*,j}'$ with $G_{X'}\equiv G_X\pmod m$. The matrix of the conjugate endomorphism $-\gamma_X$ recovers $-X$. As $\phi_{j,F}$ is even, the action on the chosen basis of $E[m]$ determines $\phi_{j,F}(X)$ for that type from either conjugate. Both $h$ and $m$ depend only on the fixed data.

Extend $K$ once and work on a geometrically connected component of this cover, excluding primes dividing $m$. The cover is unramified in the interior and preserves residues at CM points. Choose an admissible integral $\lambda$ supported on the $r_i$ of Lemma~\ref{lemma_separate_parameters}. Over a finite extension where all poles of $\Omega_{F,\lambda}$ are rational, write $P_0$ for the reduction of $P$ at a chosen prime above $\mathfrak l$.

\begin{proposition}\label{proposition_cm_nonvanishing}
Write $\lambda_i=\lambda_{r_i}$ and $r_{\max}=\max_i r_i$. Assume that for every pair $(i,j)$ for which $\lambda_i\phi_{j,F}(\mu)\not\equiv0\pmod{\mathfrak l}$ for some $\mu\in L_{*,j}'/L_{*,j}$, we have
\[
\leg{-t_jr_i}{\ell}=-1.
\]
In other words, $\ell$ is inert in every quadratic field that contributes a unit residue. There is a computable constant $C_1$ depending only on the fixed data. If $\ell>C_1(r_{\max}+1)^2$, then for every pole $P$ with $\Res_P\Omega_{F,\lambda}\not\equiv0\pmod{\mathfrak l}$, we have
\[
\Res_{P_0}\bar\Omega_{F,\lambda}\ne0.
\]
\end{proposition}

\begin{proof}
First suppose that $P$ is a cusp. Since the cusp sections are pairwise disjoint, no other cusp reduces to $P_0$. Since a CM point has integral $j$-invariant and $j$ has a pole
at every cusp, no CM point reduces to $P_0$. It follows that
\[
\Res_{P_0}\bar\Omega_{F,\lambda}
=\overline{\Res_P\Omega_{F,\lambda}}.
\] 
Now let $P$ be a CM point with unit residue, and let $E$ be its elliptic curve. Since $\ell$ is inert in the CM field of $E$, the reduction $\bar E$ is supersingular. For $\ell\nmid m$, reduction identifies $E[m]$ with $\bar E[m]$ over the respective algebraic closures. A CM endomorphism and its reduction therefore have the same matrix modulo $m$ in the corresponding bases. The geometric endomorphism ring of $\bar E$ is a maximal order in the quaternion algebra over $\Q$ ramified precisely at $\ell$ and $\infty$ \cite[Theorem~42.1.9]{voight2021quaternion}.

Suppose that two CM points with unit residues reduce to the same point on the full-level curve. If the induced endomorphisms $\gamma_1,\gamma_2$ of $\bar E$ did not commute, Lemma~\ref{lemma_goren_lauter} would give
\[
\ell\le4\Nm(\gamma_1)\Nm(\gamma_2)\le64h^4(\max_j t_j)^2r_{\max}^2 .
\]
For $C_1\ge64h^4(\max_j t_j)^2$, the above bound contradicts $\ell>C_1(r_{\max}+1)^2$. Thus $\gamma_1$ and $\gamma_2$ commute and generate the same quadratic field, since the centralizer of $\gamma_1$ is $\Q(\gamma_1)$. Lemma~\ref{lemma_separate_parameters} identifies their common type $(i,j)$. In this field both endomorphisms have trace zero and norm $4h^2t_jr_i$, so $\gamma_2=\pm\gamma_1$. On the common marked $m$-torsion basis their matrices agree up to sign, and the choice of $m$ implies the same for the vector classes modulo $L_{*,j}$. The residues agree by the evenness of $\phi_{j,F}$ and Lemma~\ref{lemma_phi_cm}.

For this type $(i,j)$ the underlying CM $j$-invariants are represented by the positive definite integral forms $[hA,-2h\zeta,-4ht_jB/M]$ of discriminant $D=-16h^2t_jr_i$. A reduced form $[a,b,c]$, possibly imprimitive, satisfies $|b|\le a\le\sqrt{|D|/3}$ and $4ac=b^2-D$. The number of such forms is at most
\[
\sum_{1\le a\le\sqrt{|D|/3}}(2a+1)\ll r_i+1.
\]
Since the cover has fixed degree over $X(1)$, the number of points with unit residue that reduce to $P_0$ is at most a computable multiple of $r_i+1$. This is less than $\ell$ for $\ell>C_1(r_{\max}+1)^2$ after increasing $C_1$.

Take a relative parameter $z$ at $P_0$. Write the CM sections through $P_0$ as $z=a_i$ and their residues as $b_i$, which are integral by \eqref{equation_actual_packet_res}. Since the poles are simple, the differential
\[
\Omega_{F,\lambda}-\sum_i b_i\,\frac{dz}{z-a_i}
\]
has no horizontal pole at $P_0$. It has no vertical pole by Lemma~\ref{lemma_integral}\textup{(ii)} and the integrality of the $b_i$, so it is regular at $P_0$. Let $n$ be the number of these sections with unit residue. They include the section of $P$, and all have the same residue as $P$. Thus, in the residue field,
\[
\Res_{P_0}\bar\Omega_{F,\lambda}=\sum_i\overline{b_i}=n\,\overline{\Res_P\Omega_{F,\lambda}}\ne 0,
\]
since $1\le n<\ell$ by the preceding bound.
\end{proof}

\begin{theorem}\label{theorem_strong}
There is a computable bound $L$ such that if $\ell>L$, $\mathfrak l\mid\ell$ and $F\in\Lambda\otimes_R\mathcal O$ has reduction of either sign in \eqref{equation_strong_support}, then there is an $H\in\Lambda\cap W$ such that
\[
F-H\in\mathfrak l(\Lambda\otimes_R\mathcal O).
\]
\end{theorem}

\begin{proof}
Suppose $\phi_{j_0,F}(\mu)$ is a unit. Use Lemma~\ref{lemma_separate_parameters} to take $d+1$ indices $r_i$ from the progression for $\mu$. By Lemma~\ref{lemma_duals}, we may choose an admissible $\lambda$ supported on these indices with $\lambda_i=\lambda_{r_i}\in\mathcal O$ for each $i$ and $\lambda_{i_0}=1$ for some $i_0$.

By \eqref{equation_affine_ray},  choose $X\in\mu$ with $Q_{j_0}(X)=-r_{i_0}$, and 	let $P$ be its CM point. The CM fields attached to distinct pairs $(i,j)$ are distinct,
so only $(i_0,j_0)$ contributes at $P$. Since $\lambda_{i_0}=1$,
\eqref{equation_actual_packet_res} simplifies to
\[
\Res_P\Omega_{F,\lambda}=\phi_{j_0,F}(\mu),
\]
which is a unit at $\mathfrak l$.

The prime $\ell$ is inert in every CM field contributing a unit residue by \eqref{equation_inert_sign}. We also have 
\[
r_{\max}=\max_i r_i\ll\ell^{1/4}\log\ell=o(\sqrt\ell).
\]
Thus for all $\ell$ beyond a computable bound, Proposition~\ref{proposition_cm_nonvanishing} shows that $\Res_{P_0}\bar\Omega_{F,\lambda}\ne0$, where $P_0$ is the reduction of $P$. Every index in the support of $\lambda$ satisfies \eqref{equation_forbidden}, so
$\bar\Omega_{F,\lambda}=0$ by Proposition~\ref{proposition_scalar_zero}. This contradiction proves that $\Phi(F)\equiv0\pmod{\mathfrak l}$.

At every cusp, the principal part of $F$ vanishes modulo $\mathfrak l$ by Corollary \ref{corollary_residue_principal_parts}, and the constant term vanishes modulo $\mathfrak l$ by \eqref{equation_strong_support} with $x=0$. The fixed pole bounds leave only finitely many nonpositive cusp coefficients to consider. Their common kernel on $\Lambda$ is $\Lambda\cap W$, so \eqref{equation_lattice_kernel} yields $H\in\Lambda\cap W$ with
\[
F-H\in\mathfrak l(\Lambda\otimes_R\mathcal O).
\]
The nonpositive cusp coefficients of the generators of $\Lambda$ determine a computable set of exceptional primes for this step. The auxiliary levels, lattices, and progressions depend only on the fixed data, so the bounds are uniform in $F$.
\end{proof}

\begin{proof}[Proof of Theorem~\ref{theorem_weak_main} in the canonical class]
First assume that $g$ is holomorphic at all cusps. By Proposition~\ref{proposition_support}, the reduction of $f$ is the sum of two forms of opposite signs, each of which lifts at level $N$ with the prescribed cusp pole bounds. Apply Theorem~\ref{theorem_strong} to an $R$-lattice in the full space of forms with these pole bounds. Both summands lie in the reduced cusp space. By \eqref{equation_lattice_kernel}, applied to the map from $\Lambda$ to the quotient of the ambient lattice by its cuspidal sublattice, we obtain
\[
 f\in(\Lambda\cap W)+\mathfrak l\Lambda.
\]

For arbitrary $g$, pass to level $576N$, where Lemma~\ref{lemma_eta_transfer} supplies a holomorphic eta factor. For $\ell\nmid24$, the operators $V_{24}$ and $U_\ell$ commute. We can therefore apply the preceding case to $V_{24}f$ in $V_{24}\Lambda$. It gives $H\in\Lambda\cap W$ such that $V_{24}H$ is cuspidal and $V_{24}(f-H)\in\mathfrak l V_{24}\Lambda$.  Since $V_{24}$ is injective, we have $f-H\in\mathfrak l\Lambda$.
\end{proof}

\subsection{Congruences in the other residue classes}\label{subsection_noncanonical}

To complete the proof of Theorem~\ref{theorem_weak_main}, we show that a simple congruence in a noncanonical class implies $U_\ell f\equiv0\pmod{\mathfrak l}$. Recall that $v=(\ell-1)/2$.

\begin{lemma}\label{lemma_half_cycle}
Let $\ell\ge7$ be prime and let $M\ge3$ satisfy $\ell\nmid M$. Let $F=\sum a_F(n)q^n$ be a holomorphic form of weight $\kappa=(\ell+3)/2$ on $\Gamma_1(M)$ over $\overline{\F}_\ell$. Suppose that $a_F(n)=0$ for every $n\equiv c\pmod\ell$, where $c\in\F_\ell^\times$. Then
\[
\Theta^v F=-\leg{c}{\ell}F,\qquad U_\ell F=0.
\]
\end{lemma}

\begin{proof}
On $\Gamma(M)$ the form
\[
 Z=\Theta^v F+\leg{c}{\ell}A^{v+1}F
\]
is holomorphic of weight $k=\kappa+v(\ell+1)=(\ell^2+\ell+2)/2$. Applying \eqref{equation_half_orbit_derivative} at infinity, with indices measured in powers of $q$, we have $\Theta Z=0$. If $Z\ne0$, Theorem~\ref{theorem_katz_theta}\textup{(ii)} implies $Z=A^rH^\ell$ with $0\le r<\ell$. Since $k\equiv1\pmod\ell$, we have $r=\ell-1$ and
\[
 \mathrm{wt}(H)=\frac{k-(\ell-1)^2}{\ell}=\frac{5-\ell}{2}<0.
\]
The form $H$ is holomorphic at every cusp because $Z$ is holomorphic and $A$ has expansion $1$ there. The valence formula forces $H=0$, a contradiction. Thus $Z=0$. At infinity this reads $\Theta^vF=-\leg{c}{\ell}F$, and applying $U_\ell$ yields $U_\ell F=0$.
\end{proof}

Let $u$ be as in Lemma~\ref{lemma_eta_transfer}. Choose $\alpha\in\tfrac1{24}\Z$ so that every $f\in\Lambda\subset M^!_{3/2}(\Gamma_1(N),\nu_u^{-1})$ has Fourier support at infinity in $\alpha+\Z_{\ge0}$.

\begin{proposition}\label{proposition_noncanonical}
There is a computable $L=L(N,u,\Lambda)$ such that for every prime $\ell>L$, every $\mathfrak l\mid\ell$, and every $f\in\Lambda$, a simple congruence in a class $b$ with $c=\alpha+b\ne0$ in $\F_\ell$ implies
\[
\Theta^v f\equiv-\leg{c}{\ell}f\pmod{\mathfrak l},
\qquad U_\ell f\equiv0\pmod{\mathfrak l}.
\]
\end{proposition}

\begin{proof}
Take $h=\eta(24d\tau)$ as in Lemma~\ref{lemma_eta_transfer}. The product $hV_{24}f$ has weight two on $\Gamma_1(576N)$, and $h^2$ has weight one and trivial character there by the criterion in \cite[Theorem~1.64]{ono2004web}. Thus $H_\ell:=h^\ell V_{24}f=(h^2)^v(hV_{24}f)$ has weight $(\ell+3)/2$ on this group. Since $h$ vanishes at every cusp, the given pole bounds determine a computable bound on $\ell$ beyond which $H_\ell$ is holomorphic.

Modulo $\mathfrak l$, the exponents of $h^\ell$ are divisible by $\ell$. Hence $H_\ell$ has zero coefficients in the class $24c$, and $\Theta h^\ell=0$. Lemma~\ref{lemma_half_cycle} now implies, after cancellation of $h^\ell$ in the Fourier expansions, that
\[
24^v V_{24}\Theta^v f\equiv-\leg{24c}{\ell}V_{24}f
\pmod{\mathfrak l}.
\]
Since $24^v\equiv\leg{24}{\ell}\pmod\ell$, this proves the first assertion. At indices divisible by $\ell$ the left side of that assertion vanishes, so $U_\ell f\equiv0$.
\end{proof}

\begin{proof}[Completion of the proof of Theorem~\ref{theorem_weak_main}]
Proposition~\ref{proposition_noncanonical} reduces every noncanonical congruence to the canonical case proved in Section~\ref{subsection_effective}.
\end{proof}

\subsection{Harmonic forms with holomorphic shadows}\label{subsection_conclusion}

To apply Theorem~\ref{theorem_weak_main} after removing the nonholomorphic parts with a single sieve for $\Lambda$, we need to recover cuspidality from the sieved form.

\begin{lemma}\label{lemma_harmonic_sieve_cusp}
Let $G$ be a harmonic weak Maass form of weight $3/2$ on $\Gamma_1(M)$,
$4\mid M$, with the standard multiplier and holomorphic shadow. Let $p\nmid 2M$ be prime and let $r\bmod p$ satisfy $S_{p,r}G^-=0$. Then $S_{p,r}G$ is weakly holomorphic on $\Gamma_1(Mp^2)$ with the standard multiplier.
Moreover, $S_{p,r}G$ is cuspidal if and only if $G$ is cuspidal.
\end{lemma}

\begin{proof}
The first assertion follows directly from Lemma~\ref{lemma_sieve}\textup{(i)}. We proceed to prove the second assertion.

Suppose that $S_{p,r}G$ is cuspidal. Let $C$ be the largest absolute value of a coefficient of nonpositive exponent in the holomorphic parts of $G$ at the cusps, with exponents measured in $q=e^{2\pi i\tau}$ after slashing. If $C>0$, choose a cusp and an exponent $x\le0$ attaining $C$. Choose a scaling matrix $\gamma$ as in Lemma~\ref{lemma_sieve}\textup{(ii)} with $m=p$. In the coefficient of $q^x$ in the holomorphic part of $(pS_{p,r}G)|_{3/2}\gamma$, the untranslated term has absolute value $C$. Each of the other $p-1$ terms has absolute value at most $p^{-3/2}C$, since it comes from exponent $p^2x\le0$. Cuspidality would then imply
$C\le(p-1)p^{-3/2}C<C$. Hence all coefficients of nonpositive exponent vanish.

The Petersson integral of $H:=\xi_{3/2}G$ converges since $H$ is holomorphic of weight $1/2$. As $G_c^+$ has no terms of nonpositive index at any cusp, we obtain from the pairing formula \cite[Theorem~4.1]{bringmann2017regularized}
\[
\int_{\Gamma_1(M)\backslash\mathbb H}|H(\tau)|^2 y^{1/2}
 \,\frac{dx\,dy}{y^2}=\sum_c h_c\,a_{H_c}(0)a_{G_c}(0)=0.
\]
Thus $H=0$, and $G$ is a cusp form since its constant term vanishes at every cusp. Conversely, if $G$ is a cusp form, each of its rational translates vanishes at every cusp, and so does $S_{p,r}G$.
\end{proof}

\begin{proof}[Proof of Theorem~\ref{theorem_harmonic_main}]
Let $M=576N$ and $G=V_{24}F$. The multiplier calculation in Lemma~\ref{lemma_eta_transfer} shows that $G$ has the standard multiplier on $\Gamma_1(M)$. Its shadow is holomorphic since
\[
\xi_{3/2}G=24^{-1/2}V_{24}(\xi_{3/2}F).
\]
By the Serre--Stark basis theorem, there are computable positive integers $t_1,\ldots,t_s$, depending only on $M$, such that at infinity
\[
\operatorname{supp}(G^-) \subseteq \{0\}\cup\bigcup_{i=1}^s(-t_i\Z^2) \qquad(F\in\Lambda).
\]
Choose a prime $p\equiv-1\pmod{8Mt_1\cdots t_s}$. Then $\leg{-t_i}{p}=-1$ for every $i$, so $S_{p,1}G^-=0$ for every $F\in\Lambda$.

By Lemma~\ref{lemma_harmonic_sieve_cusp}, $F':=S_{p,1}G$ is a weakly holomorphic modular form on $\Gamma_1(Mp^2)$ with the standard multiplier. At infinity, 
\[
a_{F'}(m)=\begin{cases}
a_F(m/24),&m\equiv1\pmod p,\\
0,&m\not\equiv1\pmod p.
\end{cases}
\]
Note that the cusp expansions of $F'$ also have computable pole bounds. For a fixed finite extension $E/K$, the coefficients of these expansions lie in $R_E=\mathcal O_E[\Sigma^{-1}]$, the integral closure of $R$ in $E$. To compute relations among the image generators, first multiply them by $\theta\Delta^a$ for sufficiently large $a$, then apply the valence formula.

Taking the coefficients of $F'$ at the nonpositive exponents allowed by the fixed cusp pole bounds defines an $R$-linear map $B\colon\Lambda\to R_E^d$. By construction, $B(F)=0$ precisely when $F'$ is cuspidal. Since $V_{24}F$ is cuspidal precisely when $F$ is, Lemma~\ref{lemma_harmonic_sieve_cusp} shows
\[
\ker B=\Lambda\cap W.
\]

Suppose $F^+$ has a simple congruence in class $b$. For $\ell\nmid24p$, the coefficients of $F'$ then satisfy
\[
a_{F'}(m)\equiv0\pmod{\mathfrak l}\qquad\bigl(m\equiv24(b+\alpha)\pmod\ell\bigr).
\]
Apply Theorem~\ref{theorem_weak_main} to the $R_E$-lattice generated by $S_{p,1}V_{24}\Lambda$. For each sufficiently large $\ell$ and each $\mathfrak L\mid\mathfrak l$ in $E$, $F'$ is congruent modulo $\mathfrak L$ to a cusp form in this lattice. Hence
\[
B(F)\in\bigcap_{\mathfrak L\mid\mathfrak l}\mathfrak L R_E^d=\mathfrak l R_E^d,
\]
where we have excluded the primes ramified in $E/K$. By \eqref{equation_lattice_kernel} for $B\colon\Lambda\to R_E^d$, the class of $F$ in $\Lambda/\mathfrak l\Lambda$ comes from $\ker B=\Lambda\cap W$. Hence
\[
F\in(\Lambda\cap W)+\mathfrak l\Lambda.
\]
The lattices, maps, and auxiliary levels are independent of $\ell$, and the bound is computable from the original data.
\end{proof}
In particular, $a_{F_c}(x)\equiv0\pmod{\mathfrak l}$ at every cusp $c$ for all $x\le0$. A noncanonical congruence passes to the representative in $\Lambda\cap W$. Proposition~\ref{proposition_noncanonical} applied to this fixed cusp lattice then yields $U_\ell F^+\equiv0\pmod{\mathfrak l}$ for all sufficiently large $\ell$.

\subsection{Fixed rational forms}\label{subsection_rational_fixed}

Theorems~\ref{theorem_weak_main} and~\ref{theorem_harmonic_main} reduce the canonical kernel at every sufficiently large prime to the cusp space. We first treat a fixed cusp form with rational Fourier coefficients. Let $4\mid L$ and use the standard multiplier $\nu_\theta^3$ on $\Gamma_1(L)$. For an even Dirichlet character
$\chi$ modulo $L$, let $S_{3/2}(L,\chi)$ denote the subspace with multiplier $\nu_\theta^3\chi$ on $\Gamma_0(L)$, and let $\mathcal U(L,\chi)$ denote its unary theta subspace. The space has the orthogonal decompositions
\[
S_{3/2}(\Gamma_1(L))=\bigoplus_{\chi(-1)=1} S_{3/2}(L,\chi),
\qquad\mathcal U_1(L)=\bigoplus_{\chi(-1)=1}\mathcal U(L,\chi).
\]
A basis of $\mathcal U(L,\chi)$ consists of the forms (see~\cite[Theorem~1]{purkait2013shimura})
\begin{equation}\label{equation_unary_basis}
h_{\psi,t}(\tau)=\sum_{m\ge1}\psi(m)m q^{tm^2},\qquad
4t r_\psi^2\mid L,\qquad
\chi(d)=\psi(d)\leg{-4t}{d}\quad ((d,L)=1),
\end{equation}
where $t\ge1$ is an integer and $\psi$ is a primitive odd character of conductor $r_\psi$. For $\ell\nmid L$, the exponents divisible by $\ell$ are precisely those with $m=\ell j$, whence
\begin{equation}\label{equation_unary_extraction}
U_\ell h_{\psi,t}=\ell\psi(\ell)V_\ell h_{\psi,t}.
\end{equation}

\begin{theorem}\label{theorem_rational_cusp}
Let $F\in S_{3/2}(\Gamma_1(L))$ have rational Fourier coefficients. For all sufficiently large primes $\ell$,
\[
U_\ell F\equiv0\pmod\ell \qquad\text{if and only if}\qquad F\in\mathcal U_1(L).
\]
\end{theorem}

For the converse, we scale $F$ to have integral coefficients and seek a multiple $n$ of $\ell$ such that $0<|a_F(n)|<\ell$. We first bound the index at which a nonzero coefficient occurs. For $F=\sum a_F(n)q^n\in S_{3/2}(L,\chi)$ and a prime $p\nmid L$, the coefficient formula for $T(p^2)$ reads
\begin{equation}\label{equation_rational_hecke}
a_{T(p^2)F}(n)=a_F(p^2n)+\chi(p)\leg{-n}{p}a_F(n)+p\chi(p)^2a_F(n/p^2).
\end{equation}

\begin{lemma}\label{lemma_rational_extraction}
Let $4\mid L_0$ and let $0\ne H=\sum a_H(n)q^n\in S_{3/2}(\Gamma_1(L_0))$. For every prime $\ell\nmid L_0$ some $a_H(\ell d)$ is nonzero with
\[
1\le d\le\tfrac18[\mathrm{SL}_2(\Z):\Gamma_1(L_0)](\ell+1).
\]
\end{lemma}
\begin{proof}
Write $V=S_{3/2}(\Gamma_1(L_0))$. Evaluating \eqref{equation_rational_hecke} at $\ell^2 n$ on each character component, we obtain
\[
U_{\ell^2}T(\ell^2)=U_{\ell^4}+\ell\langle\ell^2\rangle
\qquad\text{on }V,
\]
where $\langle\ell^2\rangle$ acts by $\chi(\ell)^2$ on the $\chi$-component. Since $T(\ell^2)V\subseteq V$ and $\ell\langle\ell^2\rangle$ is invertible on $V$, we have
\[
U_{\ell^2}(V+U_{\ell^2}V) =U_{\ell^2}V+U_{\ell^4}V =V+U_{\ell^2}V.
\]
Thus $U_{\ell^2}$ is an automorphism of the finite-dimensional space $V+U_{\ell^2}V$. Since $H\ne0$ lies in $V$, we have $U_\ell(U_\ell H)=U_{\ell^2}H\ne0$, so $U_\ell H\ne0$.

By \cite[Proposition~3.7]{ono2004web}, the transforms $U_\ell H_\chi$ of the character components of $H$ all have multiplier $\nu_\theta^3\leg{4\ell}{\cdot}$ on $\Gamma_1(L_0)\cap\Gamma_0(\ell)$. Hence $(U_\ell H)^4$ is a nonzero cusp form of weight six and trivial character on this group. Its cusp at infinity has width one, and $[\Gamma_1(L_0):\Gamma_1(L_0)\cap\Gamma_0(\ell)]\le\ell+1$. The valence formula yields the bound
\[
\ord_\infty(U_\ell H)\le\tfrac18[\mathrm{SL}_2(\Z):\Gamma_1(L_0)](\ell+1),
\]
as required.
\end{proof}

\begin{theorem}[Blomer--Harcos {\cite[Corollary~2]{blomer2008hybrid}}]\label{theorem_blomer_harcos}
Let $4\mid L$, let $\chi$ be an even Dirichlet character modulo $L$, and suppose $G=\sum_{n\ge1}a_G(n)q^n\in S_{3/2}(L,\chi)$ is Petersson orthogonal to $\mathcal U(L,\chi)$. For $n\ge1$ write $n_L=\prod_{p\mid L,\ p\text{ prime}}p^{v_p(n)}$. Then for every $\varepsilon>0$,
\begin{equation}\label{equation_rational_bh}
 |a_G(n)|\ll_{G,\varepsilon} n^{7/16+\varepsilon}n_L^{5/8}.
\end{equation}
\end{theorem}

\begin{proof}[Proof of Theorem~\ref{theorem_rational_cusp}]
The Fourier coefficients of $F$ have bounded denominators. Since they are rational, we may scale $F$ to have integral coefficients. If $F\in\mathcal U_1(L)$, its coordinates in the basis \eqref{equation_unary_basis} lie in a cyclotomic field. Outside the primes dividing their denominators, \eqref{equation_unary_extraction} implies $U_\ell F\equiv0\pmod\ell$ for $\ell\nmid L$.

Suppose $F\notin\mathcal U_1(L)$ and write $F=F_\theta+F^\perp$ with $F_\theta\in\mathcal U_1(L)$ and $F^\perp\in\mathcal U_1(L)^\perp$. Fix a prime $r\equiv1\pmod{8L}$. Each $t$ in \eqref{equation_unary_basis} divides $L$, so $\leg{t}{r}=1$ by quadratic reciprocity. Thus $a_{F_\theta}(n)=0$ whenever $\leg{n}{r}=-1$. Since $F^\perp\ne0$, we may choose $n_0\ge1$ by \cite[Theorem~1(i)]{bruinier1998theorem} so that
\[
 \leg{n_0}{r}=-1,\qquad a_{F^\perp}(n_0)\ne0.
\]
Let $m=rLn_0$ and $H=S_{m,n_0}F$. By Lemma~\ref{lemma_sieve}\textup{(i)}, $H$ has the standard multiplier on $\Gamma_1(L_0)$ with $L_0=Lm^2$. It is cuspidal since every rational translate of $F$ is cuspidal. Each positive $n\equiv n_0\pmod m$ has the form $n=n_0(1+jrL)$, whence $\leg{n}{r}=-1$ and $n_L=(n_0)_L$. On this progression,
\[
 a_H(n)=a_F(n)=a_{F^\perp}(n).
\]
In particular $H\ne0$.

For $\ell\nmid L_0$, Lemma~\ref{lemma_rational_extraction} supplies $d\ll_{L_0}\ell$ with $a_H(\ell d)\ne0$. Thus $\ell d$ lies in the chosen progression. Applying \eqref{equation_rational_bh} to the character components of $F^\perp$ and using $(\ell d)_L=(n_0)_L$, we obtain, for fixed $0<\varepsilon<1/16$,
\[
 0<|a_F(\ell d)|=|a_{F^\perp}(\ell d)|
   \ll_{F,n_0,L_0,\varepsilon}\ell^{7/8+2\varepsilon}=o(\ell).
\]
For all sufficiently large $\ell$, the nonzero integer $a_F(\ell d)$ has absolute value less than $\ell$. Hence $U_\ell F\not\equiv0\pmod\ell$.
\end{proof}

\begin{proof}[Proof of Theorem~\ref{theorem_fixed_rational}]
If $f\notin W$, then $Rf\cap W=0$ and $f\notin\mathfrak l(Rf)$. Theorem~\ref{theorem_weak_main} applied to this rank-one lattice excludes a simple congruence in every class for all sufficiently large primes.

Suppose now that $f\in W$. By Lemma~\ref{lemma_eta_transfer} and Theorem~\ref{theorem_rational_cusp}, $U_\ell f\equiv0\pmod\ell$ for a sufficiently large $\ell$ if and only if $V_{24}f\in\mathcal U_1(576N)$, which is the defining
condition for $\hyperlink{unary-subspace}{W_\theta}$. This proves the equivalence of \textup{(i)} and \textup{(ii)}. From Proposition~\ref{proposition_noncanonical}, we deduce the equivalence between conditions \textup{(ii)} and \textup{(iii)}.
\end{proof}

\subsection{The kernel of \texorpdfstring{$U_\ell$}{U-ell} on lattices}\label{subsection_lattice_kernel_count}
\begin{theorem}\label{theorem_theta_density}
Let $\Lambda$ be an $R$-lattice as in Theorem~\ref{theorem_weak_main} or Theorem~\ref{theorem_harmonic_main}. For a set of rational primes of natural density one, the equality
\begin{equation}\label{equation_theta_kernel}
\ker(U_\ell\mid\Lambda/\mathfrak l\Lambda)=\operatorname{im}(\Lambda\cap W_\theta\longrightarrow\Lambda/\mathfrak l\Lambda)
\end{equation}
holds for every $\mathfrak l\mid\ell$. In the harmonic case $U_\ell$ acts on the holomorphic part. There are constants $\ell_0$ and $A>0$, both depending only on the fixed data, for which the number of primes $\ell_0<\ell\le X$ at which \eqref{equation_theta_kernel} fails for at least one $\mathfrak l\mid\ell$ is
\[
O_\Lambda\bigl((1+\log\log(3X))^{A}\bigr)\qquad(X\ge2).
\]
\end{theorem}

We first reduce \eqref{equation_theta_kernel} to a spanning condition on Fourier
coefficients of each quadratic sign. We may enlarge $K$ to contain the character values and the Fourier coefficients of a basis of each character summand of $S_{3/2}(\Gamma_1(L))$, where $L=576N$. Write
\[
M=S_{3/2}(\Gamma_1(L))\cap R[[q]],\qquad P=M/(M\cap\mathcal U_1(L)).
\]
For some $B\ge1$, the first $B$ Fourier coefficients embed $M$ in $R^B$, and $M$ is a full lattice in the cusp space over $K$. Since $P$ embeds in $S_{3/2}(\Gamma_1(L))/\mathcal U_1(L)$, it is torsion-free. After enlarging $\Sigma$, we may assume that $P$ is free, $M$ is stable under the diamond operators, and the forms in \eqref{equation_unary_basis} form an $R$-basis of $M\cap\mathcal U_1(L)$. By \eqref{equation_unary_extraction},
\[
U_\ell h\equiv0\pmod{\mathfrak l}\qquad\bigl(h\in M\cap\mathcal U_1(L),\ \mathfrak l\mid\ell\bigr)
\]
for every prime $\ell\notin\Sigma$ with $\ell\nmid L$. 

Let $D$ be the subgroup of $\Q_{>0}^{\times}/(\Q_{>0}^{\times})^2$ generated by the primes dividing $2L$, and write $[n]$ for the square class of $n>0$. Each unary theta series in \eqref{equation_unary_basis} is supported on indices of the form $tm^2$, with $t\mid L$ and hence $[t]\in D$. Thus, if $[n]\notin D$, the functional $h\mapsto a_h(n)$ vanishes on $M\cap\mathcal U_1(L)$ and induces an $R$-linear functional on $P$. Fix a sufficiently large prime $\ell$ and a prime $\mathfrak l\mid\ell$. To prove \eqref{equation_theta_kernel}, it suffices to show that
\begin{equation}\label{equation_kernel_signed_span}
\Span_{R/\mathfrak l}
\left\{h\mapsto a_h(n)\bmod\mathfrak l:[n]\notin D,\ \leg n\ell=s\right\}=(P/\mathfrak lP)^*\qquad(s=\pm1).
\end{equation}
Indeed, if $h\in M$ and $U_\ell h\equiv0\pmod{\mathfrak l}$, then we have
\[
a_{T(\ell^2)h}(n)\equiv\leg{-1}{\ell}\leg n\ell\,a_{\langle\ell\rangle h}(n)
\pmod{\mathfrak l},
\]
where $\langle\ell\rangle$ acts by $\chi(\ell)$ on the $\chi$-summand.
Thus \eqref{equation_kernel_signed_span} implies
\[
T(\ell^2)h=s\leg{-1}{\ell}\langle\ell\rangle h\quad\text{in }P/\mathfrak lP
\qquad(s=\pm1).
\]
Subtracting the two identities, we obtain $2\leg{-1}{\ell}\langle\ell\rangle h=0$ in $P/\mathfrak lP$. Since $\ell$ is odd and $\langle\ell\rangle$ is invertible, $h$ has zero image in this quotient.

Let $F\in\Lambda$ satisfy $U_\ell F^+\equiv0\pmod{\mathfrak l}$.  By Theorems~\ref{theorem_weak_main} and~\ref{theorem_harmonic_main}, for all sufficiently large $\ell$, there is an $H\in\Lambda\cap W$ such that
\[
F-H\in\mathfrak l\Lambda.
\]
Then $U_\ell(V_{24}H)\equiv0\pmod{\mathfrak l}$, so under \eqref{equation_kernel_signed_span} the image of $V_{24}H$ in $P/\mathfrak lP$ is zero. The map $\Lambda\cap W\to P$ induced by $V_{24}$ has kernel $\Lambda\cap W_\theta$. Applying \eqref{equation_lattice_kernel} to this map for all sufficiently large $\ell$, we obtain
\[
H\in(\Lambda\cap W_\theta)+\mathfrak l(\Lambda\cap W),
\]
and hence  $F\in(\Lambda\cap W_\theta)+\mathfrak l\Lambda$. Conversely, if $H\in\Lambda\cap W_\theta$, by \eqref{equation_unary_extraction}, we have $U_\ell H\equiv0\pmod{\mathfrak l}$.

\begin{lemma}\label{lemma_frobenius_coefficients}
Suppose $d=\operatorname{rank}_R P>0$. There are a finite Galois extension $E/\Q$, positive integers $u_1,\ldots,u_d$, and conjugacy classes $C_1,\ldots,C_d$ in $\operatorname{Gal}(E/\Q)$ with the following property. For any choice of unramified primes $t_i$ with $\operatorname{Frob}_{t_i}\in C_i$, one has $[u_it_i]\notin D$, and the functionals
\[
h\longmapsto a_h(u_it_i),\qquad 1\le i\le d,
\]
form a basis of $(P\otimes_R K)^*$.
\end{lemma}
\begin{proof}
Let $r\equiv1\pmod{8L}$ be a prime and $\chi_r=\leg{\cdot}{r}$. Consider the projection onto the quadratic nonresidues modulo $r$
\[
S_r h=\tfrac12(h\otimes\chi_r^2-h\otimes\chi_r)
   =\sum_{\chi_r(n)=-1}a_h(n)q^n,
\]
which maps $S_{3/2}(\Gamma_1(L))$ into $S_{3/2}(\Gamma_1(Lr^2))$. As in the proof of Theorem~\ref{theorem_rational_cusp}, \eqref{equation_unary_basis} and \cite[Theorem~1(i)]{bruinier1998theorem} imply that $\ker S_r=\mathcal U_1(L)$. Thus $S_r$ induces an isomorphism
\[
P\otimes_R K \xrightarrow{\;\sim\;} S_r(M\otimes_R K).
\]
Every index $n$ retained by $S_r$ satisfies $\chi_r(n)=-1$. Since $\chi_r(p)=1$ for every prime $p\mid 2L$ and $r\nmid n$, some prime $p\nmid 2Lr$ occurs in $n$ to an odd power.

Let $S_{\Q}=S_{3/2}(\Gamma_1(L))\cap\Q[[q]]$. By \cite[\S5.1]{serre1977modular}, the space $M_{3/2}(\Gamma_1(L))$ has a basis of forms with Fourier coefficients in $\Z$. For $h$ in this space, cuspidality is equivalent to $h^4\in S_6(\Gamma_1(L))$. Since the latter space is defined over $\Q$, the cusp subspace is stable under coefficientwise conjugation by $\operatorname{Aut}(\C/\Q)$. Hence $S_{\Q}$ spans $S_{3/2}(\Gamma_1(L))$ over $\C$. Set
\[
M'=S_r(S_{\Q})\cap\Z[[q]].
\]
A finite list of Fourier coefficients embeds $M'$ in a finite free $\Z$-module, and $M'$ spans $S_r(S_{\Q})$ over $\Q$. It is therefore free of rank $d$. The two full lattices $S_r(M)$ and $M'\otimes_{\Z}R$ lie in the same $K$-space. After enlarging $\Sigma$, the map $S_r$ identifies $P$ with $M'\otimes_{\Z}R$. Fix a $\Z$-basis $g_1,\ldots,g_d$ of $M'$.

By definition, $M'\cap 2\Z[[q]]=2M'$, so every nonzero class in $M'/2M'$ has an odd Fourier coefficient. By the support of $S_r$, any such coefficient has an index of odd valuation at some prime outside $2Lr$. Since $\theta h\equiv h\pmod 2$, we can use the nonvanishing criterion of \cite[Lemma~5]{bellaiche2018nonzero} on the weight-two form $\theta h$. It gives an integer $u\ge1$ for which $a_h(ut)$ is odd at a positive-density set of primes $t$. For each nonzero class represented by $h$, choose $u\ge1$ and a prime $t\nmid 2Lru$ such that $a_h(ut)$ is odd. The functionals $h\mapsto a_h(ut)\bmod 2$ obtained in this way detect every nonzero class in $M'/2M'$ and hence span its dual. Choose $d$ pairs $(u_i,t_i^0)$ for which the rows $\bigl(a_{g_j}(u_it_i^0)\bigr)_{1\le j\le d}$ are independent modulo $2$.

By \cite[Lemma~1]{bellaiche2018nonzero}, the Hecke operators $T_t$ in weight two on $\Gamma_1(Lr^2)$ are the values of a continuous class function at $\operatorname{Frob}_t$ for $t\nmid 2Lr$. Modulo $2$, the function takes values in a finite endomorphism ring and factors through a finite Galois quotient. Let $E$ be the compositum of the corresponding field and a cyclotomic field ramified at every prime dividing $2Lr\prod_i u_i$. For each $i$, take $C_i$ to be a conjugacy class above the class of $t_i^0$ in the original quotient. For $t\nmid 2Lru_i$ we have
\[
a_{T_t(\theta g_j)}(u_i)=a_{\theta g_j}(u_it)\equiv a_{g_j}(u_it)\pmod 2.
\]
Thus for $\operatorname{Frob}_{t_i}\in C_i$ the row at $u_it_i$ agrees modulo $2$ with the row at $u_it_i^0$. Each row is nonzero modulo $2$, so $\chi_r(u_it_i)=-1$ and $[u_it_i]\notin D$. At these indices $a_h(u_it_i)=a_{S_rh}(u_it_i)$ for every $h\in M$. The indicated functionals form a basis over $K$, since their determinant in the basis $g_1,\ldots,g_d$ satisfies
\[
\Delta=\det\bigl(a_{g_j}(u_it_i)\bigr)_{1\le i,j\le d}
\equiv 1\pmod 2 .
\]
\end{proof}

\begin{lemma}\label{lemma_kernel_prime_tests}
For a lattice $\Lambda$ as in Theorem~\ref{theorem_theta_density}, there are a finite Galois extension $E/\Q$, finitely many conjugacy classes $C_i$ in $\operatorname{Gal}(E/\Q)$, and $0<\kappa<1$ with the following property. Let $\ell$ be a sufficiently large prime. Suppose that for each $C_i$ there are unramified primes $t_+,t_-\le\ell^\kappa$ with
\[
\operatorname{Frob}_{t_\pm}\in C_i,\qquad \leg{t_\pm}{\ell}=\pm1.
\]
Then \eqref{equation_theta_kernel} holds at every $\mathfrak l\mid\ell$.
\end{lemma}
\begin{proof}
It suffices to prove \eqref{equation_kernel_signed_span}. If $P=0$, take the list of classes to be empty. Otherwise, let $d=\operatorname{rank}_R P$ and use the basis $g_1,\ldots,g_d$ and $E,u_i,C_i$ from the proof of Lemma~\ref{lemma_frobenius_coefficients}.

Choose $0<\kappa<\min\{1,4/(3d)\}$ and fix $s\in\{\pm1\}$. For $\ell\nmid\prod_i u_i$, the hypothesis supplies primes $t_i\le\ell^\kappa$ with $\operatorname{Frob}_{t_i}\in C_i$ and
\[
\leg{t_i}{\ell}=s\leg{u_i}{\ell},\qquad\leg{u_it_i}{\ell}=s.
\]
The preceding proof shows that $\Delta$ is odd. For the fixed cusp forms $g_j$ we have $|a_{g_j}(n)|\ll n^{3/4}$. Since $u_it_i\ll\ell^\kappa$, it follows that
\[
1\le|\Delta|\ll\ell^{3\kappa d/4}=o(\ell).
\]
For sufficiently large $\ell$, the determinant is a unit at every $\mathfrak l\mid\ell$. Thus for each sign the chosen coefficient functionals form a basis of $(P/\mathfrak lP)^*$, as required by \eqref{equation_kernel_signed_span}.
\end{proof}

\begin{lemma}\label{lemma_kernel_constant_primes}
Let $\mathcal P$ be a set of primes of positive natural density relative to the primes. Fix $0<\delta<1/2$. For $X\ge3$ the number of primes $\sqrt X<\ell\le X$ for which $\leg{t}{\ell}$ is constant on $t\in\mathcal P$, $t\le X^\delta$, is
$O_{\mathcal P,\delta}((1+\log\log X)^a)$ for some $a>0$.
\end{lemma}
\begin{proof}
Let $m$ denote the number of primes counted in the lemma. For $1\le J\le m$, the products of $J$ distinct primes counted by $m$ have $\binom mJ$ primitive quadratic characters of conductor at most $X^J$. Let $k=\lceil4J/\delta\rceil$ and consider products $n=t_1\cdots t_k$ of primes $t_i\in\mathcal P$ with $X^{\delta/2}<t_i\le X^\delta$, allowing repetitions. These products lie in $(X^{2J},X^{4J+\delta}]$. Each product has at most $k!$ ordered representations. Using
\[
\sum_{\substack{X^{\delta/2}<t\le X^\delta\\ t\in\mathcal P}}1/t\gg_{\mathcal P}1,\]
we obtain
\[
\sum_n\frac1n \ge \frac1{k!}\left(
\sum_{\substack{X^{\delta/2}<t\le X^\delta\\ t\in\mathcal P}}\frac1t\right)^k
\ge (2J)^{-O_{\mathcal P,\delta}(J)},
\]
where the sum on the left runs over the distinct products.

Covering $(X^{2J},X^{4J+\delta}]$ by $O(J\log X)$ dyadic intervals, we find one interval $(Y,2Y]$, with $Y\ge X^{2J}$, in which the set $\mathcal A$ of these products satisfies
\[
\frac{Y}{|\mathcal A|}
\le (2J)^{O_{\mathcal P,\delta}(J)}\log X.
\]
Each of the $\binom mJ$ characters takes a constant sign on $\mathcal A$, since every element of $\mathcal A$ has the same number of prime factors, counted with multiplicity. Applying the multiplicative large sieve \cite[Theorem~7.13]{iwaniec2004analytic} to these characters, we obtain
\[
\binom mJ|\mathcal A|^2
\ll (X^{2J}+Y)|\mathcal A|
\ll Y|\mathcal A|.
\]
Combining the two estimates and using $(m/J)^J\le\binom mJ$, we get
\[
m\le (2J)^{O_{\mathcal P,\delta}(1)}(\log X)^{1/J}.
\]
If $m\ge\lceil\log\log X\rceil$, take $J=\lceil\log\log X\rceil$ for $X$ sufficiently large. Then $(\log X)^{1/J}\le e$. For smaller $m$ the asserted bound is immediate.
\end{proof}

\begin{proof}[Proof of Theorem~\ref{theorem_theta_density}]
Fix $\ell_0$ large enough in Lemma~\ref{lemma_kernel_prime_tests}, and let $B(X)$ count the primes $\ell_0<\ell\le X$ for which \eqref{equation_theta_kernel} fails at some $\mathfrak l\mid\ell$. Let $\mathcal P_i$ be the set of unramified primes with Frobenius in $C_i$. It has relative density $|C_i|/[E:\Q]>0$ by the Chebotarev density theorem. If $\sqrt X<\ell\le X$ is exceptional, then for some $i$ the symbol $\leg{t}{\ell}$ has constant sign on the primes $t\in\mathcal P_i$ with $t\le\ell^\kappa$, hence also on those with $t\le X^{\kappa/2}$. Applying Lemma~\ref{lemma_kernel_constant_primes} to each $\mathcal P_i$ with $\delta=\kappa/2$, we obtain
\[
 B(X)-B(\sqrt X)\ll_\Lambda (1+\log\log X)^a
\]
for some fixed $a>0$. Iterating this estimate, we obtain
\[
 B(X)\ll_\Lambda (1+\log\log(3X))^{a+1}\qquad(X\ge2).
\]
\end{proof}

\begin{theorem}\label{theorem_theta_grh}
For a lattice $\Lambda$ as in Theorem~\ref{theorem_theta_density}, let $E/\Q$ be as in Lemma~\ref{lemma_kernel_prime_tests}. For a sufficiently large prime $\ell$ write $\ell^*=(-1)^{(\ell-1)/2}\ell$. If the Dedekind zeta function of $E(\sqrt{\ell^*})$ satisfies the Riemann hypothesis, then \eqref{equation_theta_kernel} holds at every
$\mathfrak l\mid\ell$.
\end{theorem}

\begin{proof}
For sufficiently large $\ell$, the prime $\ell$ is unramified in $E$ and ramified in $\Q(\sqrt{\ell^*})$. The two fields are therefore linearly disjoint. Their compositum $E_\ell:=E(\sqrt{\ell^*})$ satisfies
\[
\operatorname{Gal}(E(\sqrt{\ell^*})/\Q)\simeq\operatorname{Gal}(E/\Q)\times\{\pm1\},\qquad
|\operatorname{disc}(E(\sqrt{\ell^*}))|\le|\operatorname{disc}(E)|^2\ell^{[E:\Q]} .
\]
For each $C_i$ and $s=\pm1$, apply the effective Chebotarev density theorem \cite[Corollary~1.2]{lagarias1977effective} to $C_i\times\{s\}$. Under the stated Riemann hypothesis, we deduce that there is an unramified prime $t$ with
\[
\operatorname{Frob}_t(E_\ell/\Q)\in C_i\times\{s\},\qquad
t\ll_E(\log\ell)^2(1+\log\log\ell)^4=o(\ell^\kappa).
\]
By quadratic reciprocity the Artin character of $\Q(\sqrt{\ell^*})$ at $t$ is $\leg t\ell$. Thus $t$ has the prescribed sign and Frobenius class in Lemma~\ref{lemma_kernel_prime_tests}.
\end{proof}

\begin{remark}\label{remark_theta_qrh}
Let $E$ be as in Lemma~\ref{lemma_kernel_prime_tests} and fix $0<\delta\le1/2$. Suppose the Dedekind zeta function of $E_\ell=E(\sqrt{\ell^*})$ is zero-free in $\operatorname{Re}(s)>1-\delta$. By \cite[Corollary~1.2]{frei2026applications} and the preceding discriminant bound, every class $C_i\times\{\varepsilon\}$, $\varepsilon=\pm1$, contains the Frobenius of an unramified prime $t$ satisfying
\[
t\ll_{E,\delta}(\log\ell)^{1/\delta}(\log\log\ell)^{2/\delta}=o(\ell^\kappa).
\]
Lemma~\ref{lemma_kernel_prime_tests} therefore implies \eqref{equation_theta_kernel} for every sufficiently large such $\ell$ and every $\mathfrak l\mid\ell$. Cureton and Thorner \cite[Theorem~1.1]{cureton2026quasi} announce the zero-free half-plane
with $\delta=1/32$ for every number field.
\end{remark}

\section{Progressions of step \texorpdfstring{$m\ell$}{m ell}}\label{section_composite}
\subsection{Congruences within a fixed progression}
Let $m\ge1$ and $r\bmod m$ be fixed. For a weakly holomorphic form $f$ with Fourier indices in $\alpha+\Z$, the sieve introduced in Section~\ref{section_introduction} is given by
\[
(S_{m,r}f)(\tau)=\sum_{j\equiv r\pmod m}a_f(j+\alpha)q^{j+\alpha}
=\frac1m\sum_{t=0}^{m-1}\ee{-(r+\alpha)t/m}\,f(\tau+t/m).
\]
For a harmonic weak Maass form, the translation sum defines $S_{m,r}$ on the completion and acts separately on its holomorphic and nonholomorphic parts.

\begin{lemma}\label{lemma_sieve}
Let $4\mid M$, and let $F$ be a harmonic weak Maass form of weight $w\in\tfrac12+\Z$ with the standard multiplier on $\Gamma_1(M)$. Use the integral Fourier indices at infinity, so that $\alpha=0$.
\begin{enumerate}[label=\textup{(\roman*)}]
\item The sieve $S_{m,r}F$ is a harmonic weak Maass form of weight $w$ with the standard multiplier on $\Gamma_1(Mm^2)$, and
\[
(S_{m,r}F)^+=S_{m,r}(F^+),\qquad \xi_w(S_{m,r}F)=S_{m,-r}(\xi_wF).
\]
In particular, $S_{m,r}F$ is weakly holomorphic if $S_{m,-r}(\xi_wF)=0$.
\item If $(m,M)=1$ and the holomorphic part of $F$ has a negative Fourier exponent at some cusp, then the same holds for $S_{m,r}F$ for every $r\bmod m$.
\end{enumerate}
\end{lemma}

\begin{proof}
For \textup{(i)}, the transformation law follows from \cite[Lemma~2.3(2)]{bringmann2022class}. Rational translations commute with the weight-$w$ Laplacian and preserve the allowed growth at the cusps. Taking holomorphic parts in the translation sum proves the first identity. The second follows since $\xi_w$ commutes with translation and conjugates $\ee{-rj/m}$ to $\ee{rj/m}$.

For \textup{(ii)}, let $-h<0$ be the least exponent of the holomorphic part of $F$ over all cusps, measured in powers of $q$. Choose a scaling matrix $\gamma\in\mathrm{SL}_2(\Z)$ with first column $(a,c)^t$ for a cusp attaining $-h$. Left multiplication by $\left(\begin{smallmatrix}1&0\\Mt&1\end{smallmatrix}\right)\in\Gamma_1(M)$ replaces $c$ by $c+Mta$. Since $(a,c)=(m,M)=1$, we may choose $t$ so that the new $c$ is coprime to $m$. With this choice, $d_j:=\gcd(ma+jc,mc)=\gcd(j,m)$ for $0\le j<m$, and hence
\[
m\begin{pmatrix}1&j/m\\0&1\end{pmatrix}\gamma=\gamma_j\begin{pmatrix}d_j&u_j\\0&m^2/d_j\end{pmatrix}\qquad(\gamma_j\in\mathrm{SL}_2(\Z),\ u_j\in\Z).
\]
The upper triangular matrix substitutes $\tau\mapsto(d_j^2\tau+d_j u_j)/m^2$ in $F|_w\gamma_j$ and contributes the weight factor $(d_j/m)^w$ up to a root of unity. We have $d_0=m$, while for $0<j<m$ we have $d_j<m$ and the exponents are at least $-h d_j^2/m^2>-h$.
Thus only the untranslated summand contributes at $q^{-h}$. For a weakly holomorphic form with $\mathfrak l$-integral cusp expansions and $\ell\nmid Mm$, the same comparison applies to the least negative exponent of the reduced expansions, since the phases and weight factors are $\mathfrak l$-units.
\end{proof}

By a congruence on $B\bmod h$ we mean that $a_f(j+\alpha)\equiv0\pmod{\mathfrak l}$ for every $j\in\Z$ with $j\equiv B\pmod h$, including the indices in the principal part. In the next two corollaries we use the standard theta multiplier $\nu_\theta^{2w}$ on $\Gamma_1(M)$, where $4\mid M$ and $w\in\{1/2,3/2\}$, and take $\alpha=0$. Fix $m\ge1$ and $r\bmod m$. If $\ell\nmid m$ and $B\equiv r\pmod m$, then
\[
a_F(m\ell n+B)\equiv0\pmod{\mathfrak l}\quad(n\in\Z)
\]
if and only if 
\[
a_{S_{m,r}F}(\ell n+B)\equiv0\pmod{\mathfrak l}\quad(n\in\Z).
\]

By Lemma~\ref{lemma_sieve}\textup{(i)}, the shadow of $S_{m,r}F$ is $S_{m,-r}(\xi_{1/2}F)$. This sieve preserves the span of unary theta cusp forms, since in \eqref{equation_unary_basis} it retains precisely the terms with $tj^2\equiv-r\pmod m$. If $S_{m,r}F=0$, all coefficients in the progression vanish. Otherwise, applying
Theorems~\ref{theorem_half_canonical} and~\ref{theorem_half_noncanonical}
to $S_{m,r}F$ gives the following corollary.

\begin{corollary}\label{corollary_half_fixed_sieve}
Let $F\in M^!_{1/2}(\Gamma_1(M))$, or let $F\in H^!_{1/2}(\Gamma_1(M))$ have shadow in the span of the unary theta cusp forms. Fix $m\ge1$ and $r\bmod m$. There are infinitely many primes $\ell\nmid m$ for which
\[
a_F(m\ell n+B)\equiv0\pmod{\mathfrak l}\qquad(n\in\Z)
\]
holds for some $B\equiv r\pmod m$ and some $\mathfrak l\mid\ell$ if and only if $S_{m,r}F\in M_{1/2}(\Gamma_1(Mm^2))$. 
\end{corollary}

For $\Lambda$ as in Theorem~\ref{theorem_half_canonical}, the shadow of each $S_{m,r}F$ with $F\in\Lambda$ is cuspidal, since it is a linear combination of translates of the shadow of $F$. Apply that theorem to $S_{m,r}\Lambda$ and take the maximum of the bounds over $r\bmod m$. Let $\ell\nmid m$ be a prime above this computable bound, which depends only on $M$, $\Lambda$, and $m$, and let $\mathfrak l\mid\ell$. If $F\in\Lambda$ satisfies
\[
a_F(n)\equiv0\pmod{\mathfrak l}\qquad(n\equiv r\pmod m,\ \ell\mid n),
\]
then $S_{m,r}F\in\mathfrak l S_{m,r}\Lambda$.

In weight $3/2$, the same sieve argument gives the following corollary.

\begin{corollary}\label{corollary_fixed_sieve}
Let $F\in M^!_{3/2}(\Gamma_1(M))$ have rational Fourier coefficients. Fix $m\ge1$ and $r\bmod m$. For every sufficiently large prime $\ell$, the following are equivalent.
\begin{enumerate}[label=\textup{(\roman*)}]
\item For some $B\equiv r\pmod m$, one has
\[
a_F(m\ell n+B)\equiv0\pmod\ell\qquad(n\in\Z).
\]
\item $S_{m,r}F\in\mathcal U_1(Mm^2)$.
\end{enumerate}
\end{corollary}

For a form $f$ with an eta-quotient multiplier and Fourier indices in $\alpha+\Z$, the two corollaries apply after the dilation $V_{24}$, using
\[
V_{24}(S_{m,r}f^+)=S_{24m,\,24(r+\alpha)}(V_{24}f^+).
\]
In particular, let $f$ be as in Theorem~\ref{theorem_fixed_rational}. By Lemma~\ref{lemma_eta_transfer}, $V_{24}f$ has the standard multiplier on $\Gamma_1(576N)$. Applying Corollary~\ref{corollary_fixed_sieve} with modulus $24m$, we find that, for every sufficiently large prime $\ell$, the congruence
\[
a_f(m\ell n+B+\alpha)\equiv0\pmod\ell\qquad(n\in\Z)
\]
holds for some $B\equiv r\pmod m$ if and only if $V_{24}(S_{m,r}f)\in\mathcal U_1(576N(24m)^2)$.

For certain weakly holomorphic forms with a pole at infinity, Andersen obtained a divisibility condition on the step and a quadratic condition on the shift \cite[Theorem~5.1]{andersen2014classification}. The following criterion for $\ell$ to divide the step uses a pole of the reduction at any cusp.

\begin{proposition}\label{proposition_step_divisibility}
Let $F$ be a weakly holomorphic form of weight $w\in\tfrac12\Z$ with scalar multiplier, and suppose that $F^2$ has trivial multiplier on $\Gamma(N)$ for some $N\ge3$. At infinity write $F=\sum_n a_F(n/D)q^{n/D}$, where $D$ is a positive integer. Let $\mathfrak l$ lie above a prime $\ell\ge5$ with $\ell\nmid ND$.

Suppose that the cusp expansions of $F$ are $\mathfrak l$-integral and that its reduction has a pole at some cusp. Then for every $m\ge1$ prime to $ND\ell$ and every $0\le r<m$, we have
\[
a_F\!\left(\frac{mn+r}{D}\right)\not\equiv0\pmod{\mathfrak l}\qquad\text{for infinitely many } n\ge0.
\]
\end{proposition}

\begin{proof}
Fix $m$ prime to $ND\ell$ and set $X_j(\tau)=\ee{-rj/m}F(\tau+Dj/m)$ for $0\le j<m$,
so that $\sum_jX_j(\tau)=m(S_{m,r}V_DF)(\tau/D)$. Choose a cusp where the least exponent $-h<0$ among all reduced cusp expansions occurs. As in the proof of Lemma~\ref{lemma_sieve}\textup{(ii)}, we may choose its scaling matrix with first column $(a,c)^t$ and $(c,m)=1$, since the required change by an element of $\Gamma(N)$ affects the expansion at most by a sign. For the $j$th translate the upper triangular factor scales exponents by $d_j^2/m^2$, where $d_j=\gcd(ma+Djc,mc)=\gcd(j,m)$. The phase and weight factors are units at every prime above $\mathfrak l$, so for $j>0$ the exponents of the reduced $X_j$ at this cusp are at least $-hd_j^2/m^2>-h$.

Consider the product
\[
P=\prod_{\varepsilon\in\{\pm1\}^m}\left(\sum_{j=0}^{m-1}\varepsilon_jX_j\right).
\]
Every factor in $P$ has leading exponent $-h$ at this cusp after reduction. Sign changes permute the factors, so $P$ is a homogeneous polynomial in the $X_j^2$. Translation by $Dj/m$ conjugates $\Gamma(Nm^2)$ into $\Gamma(N)$, so each $X_j^2$ has weight $2w$ and trivial multiplier on $\Gamma(Nm^2)$. Thus $P$ has integral weight $2^m w$ on this group. If all coefficients in $r\bmod m$ vanished modulo $\mathfrak l$, then $\sum_jX_j$, and hence $P$, would have zero expansion modulo $\mathfrak l$ at infinity. At the chosen cusp the coefficient of $q^{-2^m h}$ in $P$ is a unit. Choose $b$ so that $\Delta^bP$ is holomorphic. Since $\ell\nmid Nm$, its expansions at these two cusps contradict the $q$-expansion principle on the connected full-level component \cite[Theorem~1.6.1 and Corollary~1.6.2]{katz1973p}.

For every prime $p\nmid NDm\ell$, the same argument yields a nonzero coefficient modulo $\mathfrak l$ in each of the $p$ classes modulo $pm$ above $r$. Taking $p$ arbitrarily large proves the assertion, since only finitely many nonpositive indices occur in $F$.
\end{proof}

\subsection{Descent of the step}

The Fourier coefficients of weakly holomorphic modular forms may satisfy congruences along numerous arithmetic progressions. For each prime $\ell\ge5$, Ono \cite{ono2000distribution} found infinitely many arithmetic progressions on which the partition function vanishes modulo $\ell$. Treneer \cite{treneer2006congruences} extended this result to weakly holomorphic modular forms.
See also \cite{andersen2013effective} for analogous results on Ramanujan's mock theta functions. Given a congruence on $b\bmod m\ell$ with $(m,\ell)=1$, we ask which powers of the primes dividing $m$ can be removed from the step.

\begin{theorem}\label{theorem_composite_descent}
Let $4\mid M$, let $w\in\{1/2,3/2\}$, and let $F\in M_w^!(\Gamma_1(M))$ have Fourier coefficients integral at $\mathfrak l\mid\ell$, where $\ell\ge5$ is prime. Let $m\ge1$ satisfy $(m,\ell)=1$ and $(m\ell,6M)=1$.
\begin{enumerate}[label=\textup{(\roman*)}]
\item A congruence on $b\bmod m\ell$ implies a congruence on every class
$u^2b\bmod m\ell$ with $(u,m\ell)=1$.
\item Let $m_0=\gcd(m,b\operatorname{rad}(m))$. A congruence on $b\bmod m\ell$ is equivalent to a congruence on $b\bmod m_0\ell$.
\item If $p^a\parallel m$ and $p^a\mid b$, the whole factor $p^a$ can be removed from $m$. Together with \textup{(ii)}, this shows that a congruence on $b\bmod m\ell$ is equivalent to a congruence on $b\bmod d\ell$, where
\begin{equation}\label{equation_composite_reduced_step}
d=\prod_{\substack{p^a\parallel m\\p^a\nmid b}}p^{1+v_p(b)}.
\end{equation}
In particular, $d=m/\gcd(m,b)$ if $m$ is squarefree, and $d=1$ whenever $m\mid b$.
\end{enumerate}
\end{theorem}

For the partition function, Ahlgren, Beckwith and Raum proved squarefree descent \cite[Proposition~3.2]{ahlgren2023scarcity}. For cusp forms, Raum showed that a full prime-power factor of the step can be removed if it divides the shift, provided the step is coprime to both the level and the congruence prime \cite[Proposition~3.5]{raum2023relations}.

Parts \textup{(i)} and \textup{(ii)} follow from \cite[Proposition~3.5]{raum2022relations} after multiplication by a theta factor. In part \textup{(iii)}, we extend Raum's prime-power descent argument to weakly holomorphic forms while keeping the residue class modulo $\ell$ fixed.

\begin{lemma}\label{lemma_composite_multiples}
Let $4\mid M$, $\ell\ge5$, $\ell\nmid M$, and let $H$ be a weakly holomorphic form of weight $k+1/2$ with standard multiplier on $\Gamma_1(M)$, $k\in\Z_{\ge0}$. Suppose its Fourier coefficients are integral at $\mathfrak l\mid\ell$. For every positive integer $m$ with $(m,6M\ell)=1$, the congruence
\[
S_{m,0}H\equiv0\pmod{\mathfrak l}
\]
holds if and only if $H\equiv0\pmod{\mathfrak l}$. If the reduction of $H$ has a pole at a cusp, every sieve $S_{m,r}H$ has a pole after reduction.
\end{lemma}

\begin{proof}
Since $\ell\nmid Mm$, we may check $\mathfrak l$-integrality and congruences at $\infty$ by applying the $q$-expansion principle at level $Mm^2$ after clearing cusp poles with a power of $\Delta$ \cite[Theorem~4.2]{ramsey2006geometric}.

If the reduction of $H$ has a cusp pole, the calculation in Lemma~\ref{lemma_sieve}\textup{(ii)} shows that every $S_{m,r}H$ still has a pole after reduction. In particular $S_{m,0}H$ is nonzero modulo $\mathfrak l$.

Suppose now that $\bar H$ is holomorphic, and let $V$ be the space of holomorphic forms of weight $k+1/2$ on $\Gamma_1(M)$ over a finite residue field of definition of $\bar H$. For $p\mid m$, $T(p^2)$ preserves $V$ \cite[\S6]{ramsey2006geometric} and $p^{2k-1}\langle p^2\rangle$ is invertible on $V$. The Hecke coefficient formula at $p^2n$ reads
\[
 U_{p^2}T(p^2)=U_{p^2}^2+p^{2k-1}\langle p^2\rangle.
\]
As in the proof of Lemma~\ref{lemma_rational_extraction}, $U_{p^2}$ is an automorphism of $V+U_{p^2}V$. This space is finite. Taking a common multiple $R\ge1$ of the orders of these automorphisms for $p\mid m$, we obtain $U_{m^{2R}}f=f$ for every $f\in V$.

If $S_{m,0}H\equiv0\pmod{\mathfrak l}$, then $U_{m^{2R}}H\equiv0\pmod{\mathfrak l}$. Applying the identity above to the reduction of $H$ gives $H\equiv0\pmod{\mathfrak l}$. The converse follows directly from the definition of $S_{m,0}$.
\end{proof}

\begin{lemma}\label{lemma_composite_sign_lifts}
Suppose $\ell\ge5$ and $\ell\nmid M$. For a form $F$ as in Theorem~\ref{theorem_composite_descent} and $\delta\in\{0,1,-1\}$ there is a weakly holomorphic form $H_\delta$ of weight $w+\ell^2-1$ on the same $\Gamma_1(M)$ with
\[
H_\delta\equiv\sum_{\leg n\ell=\delta}a_F(n)q^n\pmod{\mathfrak l}.
\]
If $F$ is cuspidal, $H_\delta$ can be taken cuspidal.
\end{lemma}
\begin{proof}
Note that
\[
\sum_{\leg n\ell=\delta}a_F(n)q^n
\equiv
\begin{cases}
F-\Theta^{\ell-1}F, & \delta=0,\\[2pt]
\tfrac12\bigl(\Theta^{\ell-1}F+\delta\Theta^vF\bigr),
& \delta=\pm1
\end{cases}
\pmod{\mathfrak l}.
\]
For a form $f$ of weight $k$, the expression
\[
E_{\ell-1}\bigl(\Theta f-\tfrac{k}{12}E_2f\bigr)
+\tfrac{k}{12}E_{\ell+1}f
\]
has weight $k+\ell+1$ on the same group and reduces to $\Theta f$. The lift preserves cuspidality because the Serre derivative does. Iterate the lift and multiply by suitable powers of $E_{\ell-1}\equiv1\pmod{\mathfrak l}$ to represent $F$, $\Theta^vF$, and $\Theta^{\ell-1}F$ in the common weight $w+(\ell-1)(\ell+1)=w+\ell^2-1$. Take their linear combinations as in the displayed projection formula to obtain $H_\delta$.
\end{proof}

\begin{proof}[Proof of Theorem~\ref{theorem_composite_descent}]
Let $D=m\ell$ and $G(\tau)=F(\tau)\theta(D^2\tau)$. Then $G$ has integral weight and trivial multiplier on $\Gamma_0(4D^2)\cap\Gamma(M)$. For every $s\mid D$ and every $r\bmod s$, we have
\[
S_{s,r}G=\theta(D^2\tau)S_{s,r}F.
\]
Since $\theta(D^2\tau)$ is a unit in $\Z[[q^{D^2}]]$, $S_{s,r}G$ vanishes modulo $\mathfrak l$ if and only if $S_{s,r}F$ does.

Suppose $S_{D,b}F\equiv0\pmod{\mathfrak l}$. Then $S_{D,b}G\equiv0\pmod{\mathfrak l}$. Since $(D,M)=1$, each unit modulo $D$ has a representative $u\equiv1\pmod M$, for which $u^2b\equiv b\pmod M$. Applying \cite[Proposition~3.5]{raum2022relations} to $G$, we obtain
\[
S_{D,u^2b}G\equiv0\pmod{\mathfrak l}\quad((u,D)=1),\qquad S_{\ell m_0,b}G\equiv0\pmod{\mathfrak l}.
\]
Here the reduced step is
\[
\gcd(D,b\operatorname{rad}(D)M)=\ell\gcd(m,b\operatorname{rad}(m))=\ell m_0,
\]
since $D=m\ell$ and $(m,\ell M)=1$. The sieve equivalence above transfers both congruences to $F$, proving \textup{(i)} and the forward implication of \textup{(ii)}. The converse follows from $m_0\mid m$.

For \textup{(iii)}, let $a=m_0/d$, with $d$ as in \eqref{equation_composite_reduced_step}. By the definitions, $a$ is the product of those prime powers $p^j\parallel m$ which divide $b$. Thus $a\mid b$ and $(a,d)=1$. By \textup{(ii)} the congruence holds on $b\bmod m_0\ell$.

Write $\delta=\leg{b}{\ell}$. For each $v\mid m$, as $u$ ranges over the integers congruent to $1\bmod v$ and prime to $\ell$, the classes $u^2b\bmod v\ell$ run through all $x\equiv b\bmod v$ with $\leg{x}{\ell}=\delta$, by the Chinese remainder theorem. By \textup{(i)} with $v=m_0$,
\[
 a_F(n)\equiv0\pmod{\mathfrak l}
 \qquad(n\equiv b\bmod m_0,\ \leg{n}{\ell}=\delta).
\]
Let $H_\delta$ be as in Lemma~\ref{lemma_composite_sign_lifts} and let $J=S_{d,b}H_\delta$. Since $m_0=ad$, $a\mid b$ and $(a,d)=1$, the sieve $S_{a,0}J$ retains modulo $\mathfrak l$ precisely the terms just shown to vanish. The form $J$ is modular on $\Gamma_1(Md^2)$ and $(a,6Md^2\ell)=1$, so $J\equiv0\pmod{\mathfrak l}$ by Lemma~\ref{lemma_composite_multiples}. For $n\equiv b\bmod d\ell$ we have $a_F(n)\equiv a_J(n)\pmod{\mathfrak l}$. This proves the forward implication in \textup{(iii)}, and the converse follows from $d\mid m$. In particular, $d\mid m/p^j$ for each $p^j\parallel a$, so any such factor can also be removed individually.
\end{proof}

The following result shows that a pole at a cusp can rule out congruences of step $m\ell$ for every $m$ prime to $6M\ell$. We apply this criterion to $\spt_\omega$ in Section~\ref{subsection_spt_omega}.
\begin{proposition}\label{proposition_composite_pole}
Keep the notation and conventions in Theorem~\ref{theorem_composite_descent}, and fix $\delta\in\{0,1,-1\}$. Suppose that at some cusp $c$ there is an index $x<0$ with
$\leg{x}{\ell}=\delta$ and $a_{F_c}(x)\not\equiv0\pmod{\mathfrak l}$. Then for every $b\in\Z$ with $\leg b\ell=\delta$ there is an $n\equiv b\pmod{m\ell}$ with $a_F(n)\not\equiv0\pmod{\mathfrak l}$. 
\end{proposition}

\begin{proof}
Since the Serre derivative commutes with the slash operator, the formula  in Lemma~\ref{lemma_composite_sign_lifts} for $H_\delta$ holds at $c$. Thus $a_{(H_\delta)_c}(x)\equiv a_{F_c}(x)\not\equiv0\pmod{\mathfrak l}$, so the reduction of $H_\delta$ has a pole at $c$. Fix $b$ with $\leg b\ell=\delta$, and suppose for contradiction that $F$ has a congruence on $b\bmod m\ell$. By Theorem~\ref{theorem_composite_descent}\textup{(i)} and the description of the orbit in the proof of part~\textup{(iii)}, we have
\[
S_{m,b}H_\delta\equiv0\pmod{\mathfrak l}.
\]
Since the reduction of $H_\delta$ has a pole at a cusp, Lemma~\ref{lemma_composite_multiples} implies that the reduction of $S_{m,b}H_\delta$ also has a pole, a contradiction.
\end{proof}

\subsection{Mock modular forms}

In weight $1/2$, we begin with congruences in the canonical class. For harmonic weak Maass forms with cuspidal shadows, the bound on the congruence prime is uniform in the auxiliary factor $m$ of the step $m\ell$.

\begin{corollary}\label{corollary_half_composite_canonical}
Let $\Lambda$ be as in Theorem~\ref{theorem_half_canonical}. There is a computable bound $L=L(M,\Lambda)$ with the following property. Take a prime $\ell>L$, a prime ideal $\mathfrak l\mid\ell$, a positive integer $m$ coprime to $6M\ell$, and $F\in\Lambda$. If
\[
a_F(m\ell n)\equiv0\pmod{\mathfrak l}\quad n\in\Z,
\]
then $F\in\mathfrak l\Lambda$.
\end{corollary}
\begin{proof}
Fix a prime $s\equiv1\pmod{4M}$. As in the proof of Theorem~\ref{theorem_half_canonical}, choose a nonzero polynomial $P_s\in\Z[X]$ such that $P_s(T_{3/2}(s^2))=0$ on $S_{3/2}(\Gamma_1(M))$. Set $P=P_s(A_s)$ and $d=\deg P_s$. Both $I=P\Lambda$ and $J=\Lambda\cap\ker P$ consist of weakly holomorphic forms. Choose $L$ larger than $6Ms$ and the bounds in that theorem for $I$ and $J$. Let $\mathcal L=I$ or $J$, and suppose $(u,6M\ell)=1$. If $G\in\mathcal L$ satisfies $S_{u\ell,0}G\equiv0\pmod{\mathfrak l}$, then by Theorem~\ref{theorem_composite_descent}\textup{(iii)} we have $U_\ell G\equiv0\pmod{\mathfrak l}$. Hence, by Theorem~\ref{theorem_half_canonical}, $G\in\mathfrak l\mathcal L$.

Suppose $S_{m\ell,0}F^+\equiv0\pmod{\mathfrak l}$. By \eqref{equation_half_hecke_action}, the coefficient of $PF$ at $m\ell s^{2d}n$ involves only coefficients of $F^+$ at $m\ell s^{2(d+i)}n$ with $-d\le i\le d$. Thus $S_{m\ell s^{2d},0}(PF)\equiv0\pmod{\mathfrak l}$. Apply this conclusion to $PF\in I$ with $u=ms^{2d}$. Then $PF\in\mathfrak l I=P(\mathfrak l\Lambda)$, so some $F_0\in J$ is congruent to $F$ modulo $\mathfrak l\Lambda$. In particular, $S_{m\ell,0}F_0\equiv0\pmod{\mathfrak l}$. Applying the same conclusion to $F_0\in J$ with $u=m$ gives $F_0\in\mathfrak l J$, hence $F\in\mathfrak l\Lambda$.
\end{proof} 

When the nonzero indices of the nonholomorphic part lie in finitely many negative square classes, a sieve can remove that part while retaining the coefficient at any prescribed positive index. This extends descent to arbitrary residue classes.

\begin{lemma}\label{lemma_composite_positive_coefficient}
Let $F\in H^!_w(\Gamma_1(M))$, where $w\in\{1/2,3/2\}$. Assume that $F^+$ has $\mathfrak l$-integral coefficients, and that the nonzero Fourier indices of $F^-$ lie in
$\bigcup_{i=1}^{h}(-t_i\Z^2)$ for positive integers $t_i$. Let $\ell\ge5$ be prime, $\mathfrak l\mid\ell$, and suppose $(m,6M\ell)=(\ell,6M)=1$. For $b\in\Z$ define $d$ by \eqref{equation_composite_reduced_step}. Then
\[
a_F(n)\equiv0\pmod{\mathfrak l}
\text{  for all }n>0\text{ with }n\equiv b\pmod{m\ell}
\]
if and only if
\[
a_F(n)\equiv0\pmod{\mathfrak l}
\text{  for all }n>0\text{ with }n\equiv b\pmod{d\ell}.
\]
\end{lemma}

\begin{proof}
Since $d\mid m$, the reverse implication is immediate. For the forward implication, assume the first congruence and fix $u>0$ with $u\equiv b\pmod{d\ell}$. Let $-H\le0$ be a lower bound for the indices of $F^+$ at infinity. Choose a prime $q>u+H$ with $q\equiv-1\pmod{8Mm\ell u\prod_i t_i}$. By quadratic reciprocity,
\[
\leg{u}{q}=1,\qquad \leg{-t_i}{q}=-1\quad(1\le i\le h).
\]
By Lemma~\ref{lemma_sieve}\textup{(i)}, $G=S_{q,u}F$ is weakly holomorphic on $\Gamma_1(Mq^2)$. The choice of $q$ excludes every index in $[-H,0]$ from $u\bmod q$,
so $G$ has only positive indices at infinity and vanishes modulo
$\mathfrak l$ on $b\bmod m\ell$. By
Theorem~\ref{theorem_composite_descent}\textup{(iii)}, $G$ also vanishes
modulo $\mathfrak l$ on $b\bmod d\ell$. In particular,
$a_F(u)=a_G(u)\equiv0\pmod{\mathfrak l}$.
\end{proof}

In weight $3/2$, we can apply Lemma~\ref{lemma_composite_positive_coefficient} in the canonical class. Let $\Lambda$ be as in Theorem~\ref{theorem_harmonic_main} and write $\alpha=u/v$ in lowest terms. For every prime $\ell$ above a computable bound depending only on $N$, $g$, and $\Lambda$, every $\mathfrak l\mid\ell$, every $m$
coprime to $6N\ell$, and every $F\in\Lambda$, the congruence
\[
a_F(j+\alpha)\equiv0\pmod{\mathfrak l}\qquad(j\in\Z,\ m\ell\mid vj+u)
\]
holds if and only if $U_\ell F^+\equiv0\pmod{\mathfrak l}$.
Indeed, for $G=V_{24}F$, the displayed congruence is vanishing at all indices divisible by $m\ell$. By the Serre--Stark basis theorem, the positive Fourier indices of the shadow of $G$ lie in finitely many square classes. The lemma with $b=0$ therefore gives vanishing at every positive multiple of $\ell$. The hypothesis also covers the constant term. Choose the bound on $\ell$ larger than the pole orders at infinity of the holomorphic parts of the generators of $V_{24}\Lambda$. Then $G^+$ has no term at a negative multiple of $\ell$, which proves the forward implication. By Theorem~\ref{theorem_harmonic_main}, either condition implies $F\in(\Lambda\cap W)+\mathfrak l\Lambda$.

\section{Applications}\label{section_examples}

Both examples require the Fourier expansions of Hecke transforms at the two cusps of $\Gamma_0(2)$. To work at the original level, we use the following specialization of \cite[Theorem~18]{wang2026ladic}. Let $F$ be a weakly holomorphic modular form or a harmonic weak Maass form of weight $k+1/2$, with $k\in\{0,1\}$, on $\Gamma_0(2)$. In both examples the multiplier is induced by an eta quotient $\eta(\tau)^{r_1}\eta(2\tau)^{r_2}$ with $r_2$ even. At either cusp $\mathfrak a\in\{\infty,0\}$, write $x=m/24$ for the Fourier index, so that $a_{F_{\mathfrak a}}(x)$ is the coefficient of $q^{m/24}$ in the holomorphic part. For every prime $p\ge5$,
\begin{equation}\label{equation_level_two_cusp_hecke}
\begin{aligned}
a_{(T_{k+1/2}(p^2)F)_{\mathfrak a}}(x)={}& a_{F_{\mathfrak a}}(p^2x)
+p^{k-1}\leg{(-1)^k3m}{p}\,a_{F_{\mathfrak a}}(x)\\
&+p^{2k-1}a_{F_{\mathfrak a}}(x/p^2).
\end{aligned}
\end{equation}

\subsection{Third-order mock theta functions}\label{subsection_ramanujan}

Theorems~\ref{theorem_half_canonical} and~\ref{theorem_half_noncanonical} exclude simple congruences for $f_{\mathrm R}$ and $\omega$ at all sufficiently large primes. The level-two calculation in the proof of Corollary~\ref{corollary_ramanujan} excludes every $\ell\ge13$.

Let $\mathbf H=(H_0,H_1,H_2)^t$ be the vector-valued harmonic weak Maass form of weight $1/2$ constructed by Zwegers \cite[Theorem~3.6]{zwegers2001mock}. Its holomorphic part is
\[
\mathbf H^+(\tau)=\bigl(q^{-1/24}f_{\mathrm R}(q),\,2q^{1/3}\omega(q^{1/2}),\,2q^{1/3}\omega(-q^{1/2})\bigr)^t.
\]
The transformation law of $\mathbf H$ is given by
\begin{equation}\label{equation_ramanujan_fricke}
\begin{aligned}
\mathbf H(-1/\tau)&=\sqrt{-i\tau}\,(H_1,H_0,-H_2)^t,\\
\mathbf H(\tau+1)&=(\zeta_{24}^{-1}H_0,\zeta_3H_2,\zeta_3H_1)^t.
\end{aligned}
\end{equation}
Here $\zeta_m=e^{2\pi i/m}$. Since $S$ interchanges the first two components, the coefficients of $f_{\mathrm R}$ and $\omega$ occur in the expansions of $H_0$ at $\infty$ and $0$, respectively. 

Write $\eta_d=\eta(d\tau)$. The transformations under $T$ and $ST^2S^{-1}$ show that $H_0$ has a scalar multiplier on $\Gamma_0(2)$. Its shadow is a nonzero multiple of $h_f=\eta_1^5/\eta_2^2$, so this multiplier is $\nu_{h_f}^{-1}$. The $q$-expansion of $h_f$ is given by
\begin{equation}\label{equation_ramanujan_shadow}
S_f:=V_{24}h_f=\sum_{\substack{r\in\Z\\r\equiv1\pmod6}}r q^{r^2}.
\end{equation}
At infinity the coefficient relation below agrees up to normalization with \cite[Theorem~1.10]{garvan2025congruences}. The case $p=5$ will give the bound for the canonical class.

\begin{lemma}\label{lemma_ramanujan_transfer}
Let $p\ge5$ be prime and set $\epsilon_p=\leg{-3}{p}$. There is a form $G_p\in M^!_{1/2}(\Gamma_0(2),\nu_{h_f}^{-1})$ with
\[
\PP((G_p)_\infty)=-\epsilon_p q^{-p^2/24}+p q^{-1/24},
\qquad \PP((G_p)_0)=0 .
\]
At either cusp $\mathfrak a\in\{\infty,0\}$, for $x=m/24$ with $m\in\Z$,
\begin{equation}\label{equation_ramanujan_hecke}
\begin{aligned}
a_{(G_p)_{\mathfrak a}}(x)={}-\epsilon_p p\,a_{(H_0)_{\mathfrak a}}(p^2x)
+\bigl(p+1-\leg{-m}{p}\bigr)a_{(H_0)_{\mathfrak a}}(x)-\epsilon_p a_{(H_0)_{\mathfrak a}}(x/p^2).
\end{aligned}
\end{equation}
In particular, for $E=2E_2(2\tau)-E_2(\tau)\in M_2(\Gamma_0(2))$,
\[
G_5=E\,\frac{\eta_1^{19}}{\eta_2^{22}}.
\]
\end{lemma}

\begin{proof}
Set $G_p=(p+1)H_0-\epsilon_p\,p T_{1/2}(p^2)H_0$. By \eqref{equation_level_two_cusp_hecke}, its Fourier coefficients at both cusps satisfy \eqref{equation_ramanujan_hecke}. From the unary theta expansion \eqref{equation_ramanujan_shadow}, we have
\[
T_{3/2}(p^2)h_f=\epsilon_p(p+1)h_f.
\] 
Since $\xi_{1/2}(pT_{1/2}(p^2)H_0)=T_{3/2}(p^2)\xi_{1/2}H_0$, $G_p$ is weakly holomorphic on $\Gamma_0(2)$ and has the same multiplier as $H_0$.

By the expansions of $H_0$ and $H_1$, we see that the only polar term of $H_0$ at the two cusps is $q^{-1/24}$ at $\infty$. Thus $G_p$ is holomorphic at $0$ and at $\infty$ has principal part
\[
-\epsilon_p q^{-p^2/24}+p q^{-1/24}.
\]

For $p=5$, the weight-two forms $h_fG_5$ and $(\eta_1/\eta_2)^{24}E$ both have expansion $q^{-1}+O(q)$ at $\infty$ and vanish at $0$. Their difference therefore lies in $S_2(\Gamma_0(2))=0$, which gives the desired result.
\end{proof}

\begin{proof}[Proof of Corollary~\ref{corollary_ramanujan}]
Suppose $\ell\ge13$ and that $f_{\mathrm R}$ or $\omega$ has a simple congruence on $n\equiv b\pmod\ell$. Write the Fourier exponents as $m/24$. By the expansions of $H_0^+$ and $H_1^+$ and the transformation under $S$, the corresponding coefficients of the holomorphic part of $H_0$ vanish modulo $\ell$ on $m\equiv c\pmod\ell$, where
\[
c\equiv
\begin{cases}
24b-1 & \text{at $\infty$ for $f_{\mathrm R}$},\\
12b+8 & \text{at $0$ for $\omega$}
\end{cases}
\pmod\ell.
\]

By the eta transformation law, $\nu_{h_f}^{-1}=\nu_\theta$ on $\Gamma(48)$, so $G_p^2\in M_1^!(\Gamma(48))$ for every prime $p\ge5$. Suppose $c\ne0$. Choose a prime $p\equiv1\pmod\ell$. Since $p^2\equiv1\pmod\ell$, by \eqref{equation_ramanujan_hecke} , the coefficients of $G_p$ at the chosen cusp vanish modulo $\ell$ on $m\equiv c\pmod\ell$. At infinity, however, the coefficient of $q^{-1/24}$ in $G_p$ is $p\not\equiv0\pmod\ell$, so Lemma~\ref{lemma_half_square_orbit} implies $\leg{c}{\ell}\ne\leg{-1}{\ell}$, or equivalently $\leg{-c}{\ell}=-1$. For $\ell\nmid m$, \eqref{equation_ramanujan_hecke} with $p=\ell$ reduces at the chosen cusp $\mathfrak a$ to
\[
 a_{(G_\ell)_{\mathfrak a}}(m/24)
 \equiv\left(1-\leg{-m}{\ell}\right)a_{(H_0)_{\mathfrak a}}(m/24)\pmod\ell.
\]
The right-hand side vanishes when $\leg{-m}{\ell}=1$ and when $m\equiv c\pmod\ell$. By Lemma~\ref{lemma_half_square_orbit} the latter vanishing extends to every $m$ with $\leg{-m}{\ell}=-1$. It follows that $\Theta(\bar G_\ell^2)=0$. By Lemma~\ref{lemma_ramanujan_transfer}, the principal parts of $\bar G_\ell$ at $\infty$ and $0$ are
$-\epsilon_\ell q^{-\ell^2/24}$ and $0$, respectively. The determinant estimate \eqref{equation_half_noncanonical_prime_bound} with $h=1/24$ and $r=2$ now gives the bound
\[
\ell\le\frac{2r(2r-1)}{r-24h}=\frac{4\cdot3}{2-1}=12.
\]

It remains to exclude $c=0$. Taking $p=5$ in \eqref{equation_ramanujan_hecke}, we see that at the chosen cusp the coefficient of $q^{m/24}$ in $G_5$ vanishes modulo $\ell$ whenever $\ell\mid m$. By Lemma~\ref{lemma_half_square_orbit} this holds at infinity, so $U_\ell G_5\equiv0\pmod\ell$. Write $G_5=Eu$ with $u=\eta_1^{19}/\eta_2^{22}$. The eta quotient $\eta_2^\ell u$ is holomorphic at $0$ and has order $(2\ell-25)/24$ at infinity. For $\ell\ge13$, $\eta_2^\ell G_5$ is therefore holomorphic and Lemma~\ref{lemma_half_companion} applies on $\Gamma(48)$.

Multiply the companion form of Lemma~\ref{lemma_half_companion} by $24^{v+1}$ and denote the result by $H$. Taking $D=24$ in \eqref{equation_half_companion}, we obtain
\[
a_H(m/24)=m\leg{m}{\ell}a_{G_5}(m/24) \quad\text{in }\overline{\F}_\ell .
\]
The quotient $H/u$ has weight four and trivial character. At each cusp its order is at least that of $G_5/u=E$, so $H/u$ is holomorphic. We also have
\[
M_4(\Gamma_0(2);\overline{\mathbb F}_\ell)= \overline{\mathbb F}_\ell\,E^2
\oplus \overline{\mathbb F}_\ell\,\frac{\eta_2^{16}}{\eta_1^8}.
\] 
Comparing the coefficients of $q^{-25/24}$ and $q^{-1/24}$ in
\eqref{equation_half_companion}, with the above scaling of $H$, we obtain
\[
H=\leg{-1}{\ell}\,u\bigl(-25E^2+720 \frac{\eta_2^{16}}{\eta_1^8} \bigr)\qquad\text{over }\overline{\mathbb F}_\ell.
\]
Comparing the coefficient of $q^{23/24}$ above, we have
\[
989\leg{-23}{\ell}\equiv845\pmod\ell.
\]
For $\ell=23$ the left-hand side vanishes and $23\nmid845$. Otherwise $\ell$ divides either $989-845=144$ or $989+845=2\cdot7\cdot131$. The only remaining candidate is $131$, for which $\leg{-23}{131}=\leg{16}{23}=1$ and $131\nmid144$. This excludes the canonical class for every $\ell\ge13$.

For $\ell=2,3,5,7,11$, the expansions of $f_{\mathrm R}$ and $\omega$
in \eqref{equation_ramanujan_series} through $q^{20}$ rule out every case except the odd class for $\omega$ modulo $2$. Since $(1-q^{2j+1})^2\equiv1-q^{4j+2}\pmod2$, each summand of $\omega(q)$ reduces to an element of $\F_2[[q^2]]$, so $a_\omega(2n+1)\equiv0\pmod2$ for all $n\ge0$.

Finally, it follows from the identity recorded by Watson \cite[p.~63]{watson1936final}
\[
\nu(q)+q\omega(q^2)=\frac{(q^4;q^4)_\infty^3}{(q^2;q^2)_\infty^2}
\]
that $a_\nu(2n+1)=-a_\omega(n)$. For every odd prime $\ell$, the map $n\mapsto2n+1$ permutes the residue classes modulo $\ell$, so a simple congruence for $\nu$ would give one for $\omega$. Since $\nu(q)=1-q+O(q^2)$, $\nu$ has no simple congruence modulo $2$.
\end{proof}

Garthwaite and Penniston \cite{garthwaite2008p} proved that the coefficients of $\omega$ vanish modulo $\ell$ on infinitely many non-nested arithmetic progressions. Waldherr \cite{waldherr2011certain} obtained the explicit congruences 
\[
a_\omega(40n+27)\equiv a_\omega(40n+35)\equiv0\pmod5 \quad \text{ for all }n\ge0.
\]
Let $\ell\ge5$ be prime. Andersen showed that any such congruence on $An+B$ requires $\ell\mid A$ and $\leg{-3B-2}{\ell}\ne1$ \cite[Theorem~1.3]{andersen2014classification}. For $A=m\ell$ with $(m,6\ell)=1$, our classification in Corollary~\ref{corollary_ramanujan} further restricts $B$ modulo $m$. For $0\le B<m\ell$, a congruence
\[
a_\omega(m\ell n+B)\equiv0\pmod\ell \qquad(n\ge0)
\]
can hold only if $m\nmid 3B+2$. Indeed, if $m\mid 3B+2$, then Lemma~\ref{lemma_composite_positive_coefficient}, applied to the shifted index $8(3B+2)$, would give a simple congruence on $B\bmod\ell$, contrary to the corollary.

Such congruences do occur with $m=5Q^4$ and $Q^3\parallel(3B+2)$ for infinitely many primes $\ell>5$ and suitable primes $Q\nmid30\ell$. This follows by applying Treneer's theorem \cite[Theorem~1.2]{treneer2008quadratic} to the weakly holomorphic projection of $q^2\omega(q^3)$ onto the exponents $s$ with $\leg{s}{5}=-1$ \cite[Corollary~4.2]{garthwaite2008p}. For $f_{\mathrm R}$ the corresponding necessary condition is $m\nmid24B-1$, by the same descent argument when $\ell\nmid B$ and by \cite{andersen2014classification} when $\ell\mid B$.

\subsection{The smallest parts function \texorpdfstring{$\spt_\omega$}{spt-omega}}\label{subsection_spt_omega}

To prove Corollary~\ref{corollary_spt_omega}, we use Wang's identity
\cite[(4.3)]{wang2017new} for the odd arguments,
\[
F_\omega(\tau)=\sum_{n\ge0}\spt_\omega(2n+1)q^{2n+11/12}=\frac{\eta_4^8}{\eta_2^5}.
\]
Here $g=\eta_2$ is the complementary factor and $\{\pm I\}\Gamma_1(4)=\Gamma_0(4)$. The orders of $F_\omega$ at $\infty,0,1/2$ on $X_0(4)$ are $11/12,-1/12,-1/12$, respectively. Since the leading coefficient is $1$, Theorem~\ref{theorem_weak_main} leaves only finitely many congruence primes. In this subsection, we make the bound explicit and check the remaining primes to determine all simple congruences for $\spt_\omega$. 

For the calculation at the two cusps of $\Gamma_0(2)$, write $F_\omega=V_2G$ with $G=\eta_2^8/\eta_1^5$. We first test the canonical class by making the specialization argument of Proposition~\ref{proposition_cm_nonvanishing} explicit on $X_0(12)$. 

\begin{proposition}\label{proposition_spt_cm_test}
Let $\ell\ge5$ be prime and let $d\equiv23\pmod{24}$ be positive and
squarefree, with $\leg{-d}{\ell}=-1$. If
\begin{equation}\label{equation_omega_conditions}
\ell>(d+1)^2/24,\qquad 12h(-d)<\ell,
\end{equation}
where $h(-d)$ is the class number of discriminant $-d$, then
$U_\ell F_\omega\not\equiv0\pmod\ell$.
\end{proposition}

\begin{proof}
Suppose $U_\ell F_\omega\equiv0\pmod\ell$. Here $gF_\omega=\eta_4^8/\eta_2^4\in M_2(\Gamma_0(4))$, and $X_1(4)$ has genus zero. For $g=\eta_2$, we have $t=1/12$ in \eqref{equation_theta}. Since $K_\ell(F_\omega)\equiv0\pmod\ell$, $F_\omega$ has sign $+1$ at every cusp in the sense of Definition~\ref{definition_sign}.

Recall $E=2E_2(2\tau)-E_2(\tau)$ and define $\mathcal E=E/\eta\in M^!_{3/2}(\Gamma_0(2),\nu_\eta^{-1})$. Write $G_S=((\eta G)|_2S)/\eta$, where $S\tau=-1/\tau$. At $\infty$ and $0$, the expansions of $F_\omega$ are $G(2\tau)$ and an $\ell$-adic unit times $G_S(\tau/2)$, respectively. For a term $q^{r/24}$ in $G$ or $G_S$, the corresponding value of $-tx$ is $-r/12^2$ or $-r/24^2$, respectively. In either case, $\leg{-tx}{\ell}=\leg{-r}{\ell}$. Comparing the constant terms and the coefficients of $q^{1/2}$ in $M_2(\Gamma(2))$, we obtain
\[
24\eta G=E(\tau/2)-E(\tau).
\]
Since $E|_2S=-E(\tau/2)/2$, we get $\mathcal E=8G-16G_S$ and hence
\begin{equation}\label{equation_transfer}
a_{\mathcal E}(r/24)\equiv0\pmod\ell\qquad\text{whenever }\leg{-r}{\ell}\ne1 .
\end{equation}

Write $d=24n-1$ and recall $t_2=(\eta_1/\eta_2)^{24}=q^{-1}-24+O(q)$. Cancelling the negative powers successively, we can find a monic polynomial $P_n\in\Z[X]$ of degree $n$ with $P_n(0)=0$ such that $H_d=\eta P_n(t_2)$ has principal part $q^{-d/24}$ at $\infty$. At $0$ its normalized expansion
\[
H_d^{(0)}=\nu_\eta(S)^{-1}(H_d|_{1/2}S)=\eta(\tau)P_n\!\left(2^{12}/t_2(\tau/2)\right)
\]
is holomorphic and integral. For $(m,6)=1$, write $c_m=a_{H_d}(m^2/24)$ and $c_m^{(0)}=a_{H_d^{(0)}}(m^2/24)$.

The principal parts of $\mathcal E$ at $\infty$ and $0$, in the dual normalizations, are $q^{-1/24}$ and $-q^{-1/24}/2$. For
$m\ge1$ with $(m,6\ell)=1$, set
\[
J_m=\prod_{p^a\parallel m}\left(T_{3/2}(p^{2a})-\leg{3}{p}T_{3/2}(p^{2a-2})\right)\mathcal E,\qquad T_{3/2}(1)=I.
\]
Since $\nu_\eta^{-1}\!\left(\begin{smallmatrix}1&0\\24&1\end{smallmatrix}\right)=1$, the cusp formula applies to the $S$-expansion, as in Lemma~\ref{lemma_ramanujan_transfer}. Applying \cite[Lemma~22]{wang2026ladic} at the two cusps, we obtain
\[
\PP((J_m)_\infty)=m q^{-m^2/24},
\qquad
\PP((J_m)_0)=-\frac{m}{2}q^{-m^2/24}.
\]
Each factor scales indices by squares of $\ell$-adic units, so $J_m$ still satisfies \eqref{equation_transfer}. Apply \eqref{equation_residue_pairing} to $J_m$ and $H_d$ on $X_0(2)$. The cusp $0$ has width two, which gives
\[
a_{J_m}(d/24)+m\bigl(c_m-c_m^{(0)}\bigr)=0.
\]
As $\leg{-d}{\ell}=-1$, the first term vanishes modulo $\ell$. We can divide by the unit $m$ to conclude
\begin{equation}\label{equation_omega_squares}
c_m\equiv c_m^{(0)}\pmod\ell \qquad ((m,6\ell)=1).
\end{equation}

We now realize $c_m-c_m^{(0)}$ in a Borcherds differential. Let
\[
L=\langle12\rangle\oplus U(2) \quad\text{ and } v_\eta=e_1-e_5-e_7+e_{11}
\]
in the rank-one factor. Write $(A,B,j)$ for a class in $L'/L\cong(\Z/2\Z)^2\oplus\Z/12\Z$. Its norm is $AB/2+j^2/24$ modulo $\Z$. We construct two forms of weight $1/2$ and type $\rho_L$, with Borcherds products $\Psi_d$ and $\Phi_d$, respectively. For $\Psi_d$ we induce $H_d$ as in \eqref{equation_source_weil}. Its product expansion at the chosen cusp involves the coefficients $c_m$. To bring the coefficients $c_m^{(0)}$ into the expansion at the same cusp, we take
\[
\eta\,\operatorname{Tr}_{\Gamma_0(2)}^{\mathrm{SL}_2(\Z)}(H_d/\eta).
\]
At $q^{m^2/24}$ the identity coset contributes $c_m$, while $S$ and $ST$ each contribute $c_m^{(0)}$, since $m^2\equiv1\pmod{24}$ for $(m,6)=1$. For $\Phi_d$ we multiply this scalar form by $v_\eta$ and lift it from $\langle12\rangle\oplus U$ along the isotropic subgroup generated by $(1,0)$ in the hyperbolic factor of $L'/L$. With the rank-one factor first, their principal parts are respectively
\[
q^{-d/24}v_\eta\otimes(e_{0,0}-e_{0,1}),\qquad
q^{-d/24}v_\eta\otimes(e_{0,0}+e_{1,0}).
\]
The first hyperbolic factor is the Fourier basis vector $F_{0,1}$. The second is the sum of the basis vectors indexed by the two elements of this subgroup. The two translates at $0$ in the trace have equal phase at $m^2/24$, since $m^2\equiv1\pmod{24}$ for $(m,6)=1$. Both forms have zero constant term.

In the coordinate $\tau=6t$, the group $\Gamma_0(12)$ becomes $\Gamma(2)\cap\Gamma^0(3)$. For a matrix $\left(\begin{smallmatrix}a&b\\c&e\end{smallmatrix}\right)$ in this group, $6\mid b$ and $2\mid c$. Substitution of $(aX+bY,cX+eY)$ in the quadratic form $AX^2-jXY-3BY^2$ preserves $A,B\bmod2$ and $j\bmod12$, since $ae+bc=1+2bc\equiv1\pmod{12}$. Thus $\Gamma_0(12)$ acts trivially on $L'/L$ in the $t$-coordinate. By Theorem~\ref{theorem_borcherds_product}, their products on $X_0(12)$ have expansions, up to constants and the initial Weyl powers,
\[
\begin{aligned}
\Psi_d&=\prod_{\substack{m\ge1\\(m,6)=1}}\left(\frac{1-u^m}{1+u^m}\right)^{\chi_{12}(m)c_m},\\\Phi_d&=\prod_{\substack{m\ge1\\(m,6)=1}}(1-u^m)^{\chi_{12}(m)(c_m+2c_m^{(0)})},
\end{aligned}
\]
where $\chi_{12}=\leg{12}{\,\cdot\,}$ and $u=e^{2\pi it}$. For odd $k$, the $m$th factors of $\Psi_d$ and $\Phi_d$ contribute respectively $2c_m$ and $c_m+2c_m^{(0)}$ times $-m\chi_{12}(m)u^{mk}\,du/u$ to their logarithmic differentials. To extract $c_m-c_m^{(0)}$, set $R(t)=t+1/2$ and
\[
\Omega_d=\tfrac12(1-R^*)\!\left(\tfrac34\,d\log\Psi_d-\tfrac12\,d\log\Phi_d\right).
\]
Since $R$ sends $u$ to $-u$, the projection removes the Weyl terms
and retains the odd powers. Consequently
\[
 \Omega_d=-\sum_{\substack{m,k\ge1\\(m,6)=1,\ k\ {\rm odd}}}
 m\chi_{12}(m)(c_m-c_m^{(0)})u^{mk}\frac{du}{u}.
\]
If $\ell\nmid m$, the summand vanishes modulo $\ell$ by \eqref{equation_omega_squares}. If $\ell\mid m$, the factor $m$ gives the same vanishing. The differential has at most simple poles, and any interior pole is at a CM point. Lemma~\ref{lemma_integral}\textup{(iii)} now implies $\bar\Omega_d=0$.

To compute a residue of $\bar\Omega_d$, choose the sign of a CM vector with integer coordinates $A,B,j$ so that the first coordinate is positive. Reducing these coordinates modulo $2,2,12$, respectively, gives the corresponding class in $L'/L$. In the $\tau$-coordinate, the corresponding CM point satisfies
\[
 A\tau^2-j\tau-3B=0,\qquad j^2+12AB=-d,\qquad A>0.
\]
By the two principal parts, the multiplicity at $(A,B,j)$ is $\chi_{12}(j)\mathbf1_{2\mid A}(-1)^B$ for $\Psi_d$ and $\chi_{12}(j)\mathbf1_{2\mid B}$ for $\Phi_d$. Translation by three takes the coordinates to $(A,B-j-3A,j+6A)$. Since $(j,6)=1$ and $AB$ is even, the difference of the multiplicities in the formula for $\Omega_d$ simplifies to
\begin{equation}\label{equation_omega_res}
\Res_{A,B,j}\Omega_d=\frac{\chi_{12}(j)}2
\begin{cases}
1,& A,B\text{ both even},\\
-1,& A\not\equiv B\pmod2 .
\end{cases}
\end{equation}
In particular, the point $(1,-(d+1)/12,1)$ has residue $-1/2$.

A noncuspidal point for $\Gamma(2)\cap\Gamma^0(3)$ represents the elliptic curve $E_\tau=\mathbb C/(\mathbb Z\tau+\mathbb Z)$ together with the ordered basis $(\tau/2,1/2)$ of $E_\tau[2]$ and the cyclic subgroup $C_3=\langle\tau/3\rangle$ of $E_\tau[3]$. In the basis $(\tau,1)$ the endomorphism $\beta=(1+\sqrt{-d})/2$ has matrix
\[
\begin{pmatrix}(1+j)/2&A\\3B&(1-j)/2\end{pmatrix}.
\]
From the action of $\beta$ on the two-torsion we recover $A,B\bmod2$ and $j\bmod4$. From its action on $C_3$ we recover $(1+j)/2\bmod3$. These data determine the residue in \eqref{equation_omega_res}. Replacing $\beta$ by $1-\beta$ sends $(A,B,j)$ to $(-A,-B,-j)$ and leaves that residue unchanged.

Since $\ell$ is inert in $\Q(\sqrt{-d})$, the reduction is supersingular. If two marked CM points have the same reduction, their endomorphisms $\beta_1,\beta_2$ both preserve $C_3$. On $E[2]$ their characteristic polynomial is $X(X-1)$, since $d\equiv23\pmod{24}$. Each preserves two of the three lines in $E[2]$, so they preserve a common line $C_2$. If they did not commute, the level-six form of Lemma~\ref{lemma_goren_lauter} applied to $C_2\oplus C_3$ (\cite[Lemma~5.2]{rolen2026class}) would imply
\[
6\ell\le4\Nm(\beta_1)\Nm(\beta_2)=(d+1)^2/4,
\]
contrary to \eqref{equation_omega_conditions}. Thus $\beta_1$ and $\beta_2$ lie in the same quadratic field. They have the same characteristic polynomial, so $\beta_2\in\{\beta_1,1-\beta_1\}$. With the same ordered basis of the $2$-torsion and the same subgroup $C_3$ after reduction, either choice of $\beta_2$ gives the same residue as $\beta_1$ in \eqref{equation_omega_res}.

Since $-d$ is fundamental, the elliptic curves with CM by $\mathcal O_{\Q(\sqrt{-d})}$ form $h(-d)$ isomorphism classes. Each has six ordered bases of $E[2]$ and, since $3$ splits in $\Q(\sqrt{-d})$, two CM-stable cyclic subgroups of order three. Hence there are at most $12h(-d)$ marked points. Let $P_0$ be the reduction of the point given by $(1,-(d+1)/12,1)$. The residues at the points above $P_0$ add under specialization, as in the proof of Proposition~\ref{proposition_cm_nonvanishing}. If $e$ is the number of poles above $P_0$, then
\[
1\le e\le12h(-d)<\ell,\qquad\Res_{P_0}\bar\Omega_d=-e/2\ne0 .
\]
This contradicts $\bar\Omega_d=0$.
\end{proof}

\begin{proof}[Proof of Corollary~\ref{corollary_spt_omega}]
Let $\ell\ge7$ be prime, and suppose that $\spt_\omega(N)\equiv0\pmod\ell$ for every positive odd $N\equiv b\pmod\ell$. The corresponding Fourier class for $F_\omega$ is $b-1/12$. If this class is zero, the congruence is canonical. Otherwise, the argument of Proposition~\ref{proposition_noncanonical} applies, since $h=V_{24}g=\eta_{48}$ and $g^\ell F_\omega$ is holomorphic. In either case we obtain
\[
U_\ell F_\omega\equiv0\pmod\ell.
\]

Suppose $\ell\ge10^{11}$. Following the argument of \cite[Lemma~6.1]{rolen2026class}, set $H=\lfloor3.38\,\ell^{1/4}\log\ell\rfloor+1$. Then
\[
24H\le24(3.38\,\ell^{1/4}\log\ell+1)<\sqrt{24\ell}.
\]
After division by $\sqrt{24\ell}$, the middle expression is less than $1$ at $10^{11}$ and decreases thereafter. For $1\le j\le H$, none of the integers $1-24j$ is divisible by $\ell$.  Modulo $\ell$ they form a translated interval multiplied by $-24$,
so by Theorem~\ref{theorem_trevino} we may choose $1\le j\le H$ with $\leg{1-24j}{\ell}=-1$.

Write $24j-1=du^2$ with $d$ squarefree. Since $(u,6\ell)=1$, we have $u^2\equiv1\pmod{24}$, so $d\equiv23\pmod{24}$. Moreover, $\leg{-d}{\ell}=-1$ and $d+1\le24H$. Counting reduced forms of discriminant $-d$, we obtain
\[
h(-d)\le\sum_{1\le a\le\sqrt{d/3}}(2a+1)<d, \qquad 12h(-d)<12\sqrt{24\ell}<\ell.
\]
Proposition~\ref{proposition_spt_cm_test} now excludes the canonical congruence.

For $181656<\ell<10^{11}$, we follow Rolen's character computation in \cite[\S5.2, (5.2)]{rolen2026ramanujan}. Since $\ell$ is a nonsquare coprime to $6$ and to every prime $d\le2087$ with $d\equiv23\pmod{24}$, we can choose such a prime $d$ with $\leg{\ell}{d}=-1$. By quadratic reciprocity and $d\equiv3\pmod4$, we have
$\leg{-d}{\ell}=\leg{\ell}{d}=-1$. Moreover, $d\le2087$ gives
\[
 \frac{(d+1)^2}{24}\le\frac{2088^2}{24}=181656<\ell,
 \qquad 12h(-d)\le12d\le25044<\ell.
\]
Thus Proposition~\ref{proposition_spt_cm_test} implies
$U_\ell F_\omega\not\equiv0\pmod\ell$ throughout this range.

If $7\le\ell\le181656$ and $U_\ell F_\omega\equiv0\pmod\ell$, the sign condition at infinity in the proof of Proposition~\ref{proposition_spt_cm_test}, with $x=2j+1-1/12$ and $t=1/12$, requires
\begin{equation}\label{equation_spt_omega_finite_sign}
 \leg{-24j-11}{\ell}=1 \qquad\text{whenever}\qquad \ell\nmid\spt_\omega(2j+1).
\end{equation}
For each prime in this range, at least one of the first fifteen
coefficients violates \eqref{equation_spt_omega_finite_sign}, as one checks
from the finite expansion
\[
\sum_{j=0}^{14}\spt_\omega(2j+1) X^j\equiv
\prod_{r=1}^{14}\frac{(1-X^{2r})^8}{(1-X^r)^5}\pmod{X^{15}}.
\]
This proves the assertion about odd indices. For $\ell=2,3,5$ the values of $\spt_\omega(N)$ for $1\le N\le8$ exclude every class except $3\bmod5$. The congruence in this class was proved by Andrews, Dixit and Yee \cite{andrews2015partitions}.
\end{proof}

\begin{corollary}\label{corollary_composite_spt_omega}
Let $\ell\ge5$ be prime, let $m\ge1$ with $(m,6\ell)=1$, and let $B\in\Z$.
Infinitely many odd $N\ge1$ with $N\equiv B\pmod m$ satisfy $\spt_\omega(N)\not\equiv0\pmod\ell$.
In each of the following cases, at least one such $N$ satisfies $N\equiv B\pmod{m\ell}$.
\begin{enumerate}[label=\textup{(\roman*)},beginpenalty=10000,midpenalty=10000]
\item $\leg{1-12B}{\ell}=1$.
\item $\ell\ge7$ and $m\mid12B-1$.
\end{enumerate}
\end{corollary}

\begin{proof}
By Lemma~\ref{lemma_eta_transfer}, $F=V_{24}F_\omega=\eta(96\tau)^8/\eta(48\tau)^5$ has the standard multiplier on $\Gamma_1(2304)$, so $F^2$ has trivial multiplier on $\Gamma(2304)$. Since $\ell\nmid96$, the eta transformation law shows that all cusp expansions of $F$ are $\ell$-integral. At $0$ its $S$-transform is an $\ell$-adic unit times $\eta(\tau/96)^8/\eta(\tau/48)^5$, with leading exponent $-1/1152=-2/48^2$. At infinity the only possible nonzero coefficients are $a_F(24N-2)=\spt_\omega(N)$ for odd $N\ge1$. Since $(24,m)=1$, Proposition~\ref{proposition_step_divisibility}
with $D=1$ and $r\equiv24B-2\pmod m$ proves the first assertion.

In \textup{(i)}, $\leg{24B-2}{\ell}=\leg{-2}{\ell}$, so Proposition~\ref{proposition_composite_pole} excludes a congruence in $(24B-2)\bmod m\ell$. In \textup{(ii)}, $m\mid (24B-2)$. By Theorem~\ref{theorem_composite_descent}\textup{(iii)} a congruence in $(24B-2)\bmod m\ell$ would descend to $(24B-2)\bmod\ell$, contrary to assertion of Corollary~\ref{corollary_spt_omega}.
\end{proof}

\section*{AI declaration}
The author led the research and wrote the manuscript with the help of AI tools. The author used Astra 6.0 and Astra 6.2 as a research assistant for mathematical discussions, the exploration of proofs, and computations for examples. The tools also reviewed the manuscript, suggested revisions, and helped polish the English. The author carefully checked all AI-generated material used in it, and takes full responsibility for its contents.

\textsc{.\\ Department of Mathematics, Shaoxing University, Shaoxing 312000, China.}\\
E-mail: \texttt{weiwang\_math@163.com}

\end{document}